\documentclass[english]{article}
\usepackage[T1]{fontenc}
\usepackage{amsmath,amsthm} 
\usepackage{graphicx}
\usepackage{amssymb}
\usepackage{enumitem}
\usepackage{natbib}
\usepackage{xcolor} 
\setcitestyle{round}
\usepackage{bussproofs}
\usepackage[letterpaper]{geometry} 
\usepackage[toc]{appendix}
\usepackage{thmtools,thm-restate}
\usepackage{tikz}
\usepackage{pgf} 
\usetikzlibrary{patterns,automata,arrows,shapes,decorations,topaths,trees,backgrounds,positioning,through,calc}
\usepackage{setspace}
\usepackage{multicol}
\usepackage{stmaryrd}  
\SetSymbolFont{stmry}{bold}{U}{stmry}{m}{n}
\usepackage{comment}
\usepackage{hyperref}
\hypersetup{colorlinks=true, citecolor=blue, linkcolor=blue}  

\theoremstyle{definition}
\newtheorem{theorem}{Theorem}[section]

\newtheorem{proposition}[theorem]{Proposition}
\newtheorem{corollary}[theorem]{Corollary}
\newtheorem{example}[theorem]{Example}
\newtheorem{definition}[theorem]{Definition}
\newtheorem{lemma}[theorem]{Lemma}
  
\newtheorem{remark}[theorem]{Remark} 

\usepackage{mathrsfs}

\newcommand{\dar}{\mathord{\downarrow}}
\newcommand{\RO}{\mathop{\mathsf{RO}}}

\newcommand{\PROP}{\mathsf{PROP}}

\newcommand{\dep}{\mathsf{dp}}

\newcommand{\LUB}{\mathbin{\mathsf{LUB}}}
\newcommand{\tset}[1]{\llbracket #1 \rrbracket}

\newcommand{\VW}{\mathsf{VW}}
\newcommand{\Mod}{\mathsf{Mod}}

\newcommand{\mfa}{\mathfrak{A}}
\newcommand{\mfb}{\mathfrak{B}}
\newcommand{\mfc}{\mathfrak{C}}
\newcommand{\mfd}{\mathfrak{D}}
\newcommand{\mff}{\mathfrak{f}}
\newcommand{\mfg}{\mathfrak{g}}
\newcommand{\lpiba}{\mathcal{L}_\Pi^{\Box\mathsf{A}}}
\newcommand{\lpib}{\mathcal{L}_\Pi^{\Box}}
\newcommand{\LOGDATL}{\mathsf{LOGDATL}}
\newcommand{\LOGRA}{\mathsf{LOGRA}}
\newcommand{\sff}{\mathsf{f}}
\newcommand{\free}{\operatorname{\mathsf{Fv}}}
\newcommand{\incompat}{\mathbin{\bot}}
\newcommand{\set}{\mathord{\mathrm{set}}}
\newcommand{\LOGCONT}{\mathsf{LOGCONT}}
\newcommand{\cp}{\mathcal{P}}
\newcommand{\cq}{\mathcal{Q}}
\newcommand{\len}{\operatorname{len}}
\newcommand{\lst}{\operatorname{lst}}
\newcommand{\fst}{\operatorname{fst}}
\newcommand{\Dom}{\operatorname{Dom}}
\newcommand{\worldvar}{\mathit{Nom}}
\newcommand{\neform}{\mathit{Form}}
\newcommand{\lppbo}{\mathcal{L}_{\Pi pl}^{\Box O}}
\newcommand{\PLUR}{\mathsf{PLUR}}

\begin{document} 

 \title{Possibilities and Actuality}

\author{Yifeng Ding$^\dagger$ and Wesley H. Holliday$^\ddagger$ \\
{\small $\dagger$ Peking University and $\ddagger$ University of California, Berkeley} }

\date{December 23, 2026 \\ {\small Forthcoming in an \textit{Outstanding Contributions to Logic} volume in honor of Lloyd Humberstone}}

\maketitle

\begin{abstract}
Humberstone's classic paper, ``From Worlds to Possibilities,'' proposes a  possibility semantics for classical modal logic that allows models in which every possibility can be further refined, so there are no possible worlds. In this paper, we consider an argument due to Fine for what has been called the Fundamental Theorem of World Theory: if $\Diamond p$ is true, then there is a possible world at which $p$ is true, contrary to Humberstone's worldless picture. Fine's argument makes use of an actuality operator and propositional quantification. From $\Diamond p$ it derives the existence of a world proposition $w$ entailing $p$. In this paper, we introduce possibility semantics for modal logic with actuality and propositional quantification, which facilitates discussion of the ways in which Fine's argument for worlds may be rejected. 
\end{abstract}

\tableofcontents

\section{Introduction}\label{Intro}

In his classic paper on possibility semantics for modal logic, Humberstone \citeyearpar{Humberstone1981} motivated models based on partial possibilities, instead of complete possible worlds, as follows:
\begin{quote}Our entr\'{e}e into the realm of the possible, one might say, is through imagining and storytelling about how things might be, considering what might happen under hypothetical circumstances, entertaining a counterfactual supposition, and so on; but each such introduction into that realm presents us what I called above a region of logical space, and not with a point thereof. These points, however, are usually quite easy to sell, once the `regions' idea has been got across, because one accepts as an idealization the concept of a fully specified possibility, determinate in every respect. But one might, on the other hand, not like this idealization, since one might hold the position that a possibility
can always be further specified, just as a temporal interval can
always be further subdivided. On such a view of the matter---which I have, of course, 
merely outlined and not attempted to argue for---the idea of a world becomes, in general, inadmissible in purporting to be the descriptum of a fully specific description of how things might be while there can actually be no `fully specific' description, every characterization of a possibility being capable of being further specified. (p.~315)
\end{quote}
In line with this picture, possibility semantics uses a partially ordered set of possibilities, rather than a flat set of worlds, and allows models in which every possibility can be further refined.

This picture contradicts what Menzel and Zalta \citeyearpar{Menzel2014} call The Fundamental Theorem of World Theory (FTWT): if $\Diamond p$ is true, then there is a \textit{possible world} at which $p$ is true; or as we will also put it, if $\Diamond p$ is true, then there is a \textit{world proposition} that entails $p$. In a modal language with propositional quantifiers, one can express the latter version of the FTWT in the object language. First, we express that $q$ is a \textit{world proposition} by
\[W(q):= \Diamond q\wedge \forall p \big(\Box(q\to p)\vee\Box (q\to\neg p)\big)\]
and then define
\[FTWT :=\Diamond r \leftrightarrow \exists q\big( W(q)\wedge \Box(q\to r)\big).\]
As we shall see in Section~\ref{Possibilities}, it is easy to construct possibility frames in which the FTWT is false.

On the other hand, as we shall see in Section~\ref{Fine}, an argument due to Kit Fine (which we learned from Fine at the 6th CSLI Workshop on Logic, Rationality, and Intelligent Interaction in 2017) \textit{proves} the FTWT as a theorem of a modal logic with propositional quantification extended with an actuality operator $\mathsf{A}$. Therefore, if Fine's logic of propositional quantification and actuality should be accepted, then Humberstone's worldless picture should not. This is the fundamental tension we will explore in this paper.

To do so, we introduce possibility semantics for modal logic with   propositional quantification and the actuality operator. This facilitates discussion of ways in which Fine's argument for worlds may be rejected. First, we consider rejecting the notion of the \textit{actual world} and consequently rejecting the principle $\Diamond \mathsf{A}p\to\mathsf{A}p$ of logics of worldly actuality (Section~\ref{DenyActualWorld}). Even if one grants the existence of the actual world, one can block the argument at a later stage, denying that the existence of the actual world implies that of non-actual worlds and therefore denying the associated inference from the validity of $\mathsf{A}\varphi$, where $\varphi$ does not contain $\mathsf{A}$, to the validity of $\Box\varphi$  (Section~\ref{DenyNonactualWorlds}). Finally, one can concede that if $\Diamond p$ is true, then there could have existed a possible world at which $p$ is true; but it does not follow that there does exist a possible world at which $p$ is true, as propositional contingentism leads to the rejection of the Barcan principle $\Diamond \exists w\varphi\to \exists w\Diamond\varphi$ (Section~\ref{PropContingent}). For each of these routes to rejecting Fine's argument, we completely axiomatize the logics with necessity, actuality, and propositional quantification determined by the relevant classes of possibility frames.

\section{Possibilities}\label{Possibilities}

In this section, we give possibility semantics for the language $\lpib$ of necessity and propositional quantification.
Formally, $\lpib$ is generated by the grammar \[\varphi ::= p \mid \lnot\varphi \mid (\varphi \land \varphi) \mid \Box\varphi \mid \forall p \varphi\] where $p$ is any propositional variable, the countably infinite set of which we denote by $\PROP$. The other Boolean connectives, $\vee$, $\to$, and $\leftrightarrow$, are defined from $\neg$ and $\wedge$ as usual, and $\Diamond$ is the dual $\lnot\Box\lnot$ of $\Box$. The notions of free and bound variables from first-order languages easily transfer to $\lpib$ and our later languages with propositional quantifiers; let $\free(\varphi)$ be the set of free propositional variables in $\varphi$.

The starting point of possibility semantics is a set of possibilities  partially ordered by refinement.

\begin{definition}
    A \textit{possibility frame} is a nonempty partially ordered set $\mathcal{F}=(S,\sqsubseteq)$. When $x\sqsubseteq y$, we say that $x$ \textit{refines}~$y$. We say that $x$ and $y$ are \textit{compatible}, denoted $x\between y$, if there is a $z\in S$ such that $z\sqsubseteq x$ and $z\sqsubseteq y$; otherwise $x$ and $y$ are \textit{incompatible}, denoted $x\incompat y$. A possibility frame is \textit{separative} if whenever $x\not\sqsubseteq y$, there is an $x'\sqsubseteq x$ such that $x' \incompat y$. Separativity will be assumed throughout this paper.
\end{definition}

\begin{remark} Note that Humberstone \citeyearpar{Humberstone1981} wrote `$x\geqslant y$' to indicate that $x$ refines $y$, whereas we write `$x\sqsubseteq y$', following \citealt{Holliday2021-HOLPS-4, Holliday2025}.
\end{remark}

\begin{figure}[ht]
\begin{center}
\begin{tikzpicture}[->,>=stealth',shorten >=1pt,shorten <=1pt, auto,node
distance=2cm,thick,every loop/.style={<-,shorten <=1pt}]
\tikzstyle{every state}=[fill=gray!20,draw=none,text=black]
\node[circle,draw=black!100,fill=black!100, label=right:$$,inner sep=0pt,minimum size=.175cm] (0) at (0,0) {{}};
\node[circle,draw=black!100,fill=black!100, label=right:$$,inner sep=0pt,minimum size=.175cm] (00) at (-2,-1) {{}};
\node[circle,draw=black!100,fill=black!100, label=right:$$,inner sep=0pt,minimum size=.175cm] (01) at (2,-1) {{}};
\node[circle,draw=black!100,fill=black!100, label=right:$$,inner sep=0pt,minimum size=.175cm] (000) at (-3,-2) {{}};
\node[circle,draw=black!100,fill=black!100, label=right:$$,inner sep=0pt,minimum size=.175cm] (001) at (-1,-2) {{}};
\node[circle,draw=black!100,fill=black!100, label=right:$$,inner sep=0pt,minimum size=.175cm] (010) at (1,-2) {{}};
\node[circle,draw=black!100,fill=black!100, label=right:,inner sep=0pt,minimum size=.175cm] (011) at (3,-2) {{}};
\path (0) edge[->] node {{}} (00);
\path (0) edge[->] node {{}} (01);
\path (00) edge[->] node {{}} (000);
\path (00) edge[->] node {{}} (001);
\path (01) edge[->] node {{}} (010);
\path (01) edge[->] node {{}} (011);

\node at (-3.3,-2.3) {{$ \rotatebox{45}{\dots}$}};
\node at (-2.66,-2.34) {{$ \rotatebox{-45}{\dots}$}};

\node at (-1.3,-2.3) {{$ \rotatebox{45}{\dots}$}};
\node at (-0.66,-2.34) {{$ \rotatebox{-45}{\dots}$}};

\node at (3.34,-2.34) {{$ \rotatebox{-45}{\dots}$}};
\node at (2.7,-2.3) {{$ \rotatebox{45}{\dots}$}};

\node at (1.34,-2.34) {{$ \rotatebox{-45}{\dots}$}};
\node at (0.7,-2.3) {{$ \rotatebox{45}{\dots}$}};

\end{tikzpicture}
\end{center}
\caption{A possibility frame with no possible worlds.}\label{BTframe}
\end{figure}
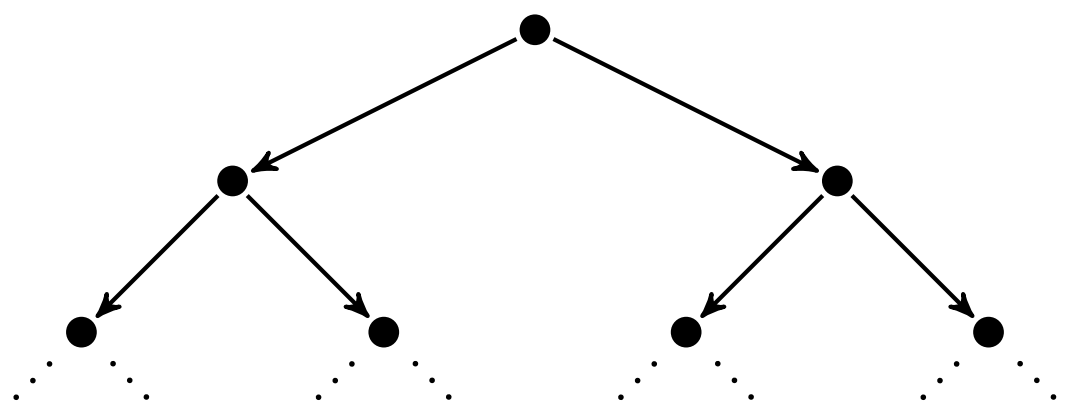

A simple example of a possibility frame is the infinite binary tree, depicted in Figure~\ref{BTframe}. Note that in this possibility frame, every possibility can be further refined, so there are no maximally specific possibilities or ``possible worlds.''

In possibility semantics, only special sets of possibilities are eligible to count as propositions.

\begin{definition} Given a possibility frame $\mathcal{F}=(S,\sqsubseteq)$, a subset $X\subseteq S$ is \textit{regular open} if it satisfies the following conditions:
\begin{itemize}
\item \textit{persistence}: if $x\in X$ and $x'\sqsubseteq x$, then $x'\in X$;
\item \textit{refinability}: if $x\not\in X$, then $\exists x'\sqsubseteq x$ $\forall x''\sqsubseteq x'$, $x''\not\in X$.
\end{itemize}
We denote the collection of all regular open sets by $\mathsf{RO}(\mathcal{F})$.
\end{definition}
\begin{remark} The collection of sets satisfying persistence forms a topology on $S$, the \textit{downset topology}, and the sets satisfying both persistence and refinability are exactly the regular open sets in that topology, which explains our choice of terminology. Separativity can be equivalently defined as the condition that every $\dar s := \{s' \in S \mid s' \sqsubseteq s\}$ is a regular open. See \citealt{Holliday2021-HOLPS-4} for further explanation.
\end{remark}

To interpret the language $\lpib$, we first interpret propositional variables as propositions---and hence as regular open sets of possibilities---using a valuation function.

\begin{definition}A \textit{valuation} for a possibility frame $\mathcal{F}$ is a function $\nu: \PROP\to\mathsf{RO}(\mathcal{F})$.  Given valuations $\nu$ and $\nu'$ and a propositional variable $p$, let $\nu\sim_p \nu'$ iff for all propositional variables $q\neq p$, $\nu(q)=\nu'(q)$.
\end{definition}

Now we can interpret the full language using the following recursive definition of when a possibility forces a formula to be true.

\begin{definition}\label{def:possibility-semantics}
Given a possibility frame $\mathcal{F}$, possibility $x\in S$, and valuation $\nu$ for $\mathcal{F}$, we define the forcing relation $\mathcal{F},x\Vdash_\nu\varphi$ as follows:
\begin{align*}
\begin{array}{lll}
\mathcal{F},x\Vdash_\nu p & \iff & x\in \nu(p)\\
     \mathcal{F},x\Vdash_\nu \neg\varphi & \iff & \forall x'\sqsubseteq x, \mathcal{F},x'\nVdash_\nu \varphi\\
     \mathcal{F},x\Vdash_\nu \varphi\wedge\psi & \iff & \mathcal{F},x\Vdash_\nu \varphi\mbox{ and } \mathcal{F},x\Vdash_\nu \psi\\
     \mathcal{F},x\Vdash_\nu\Box\varphi & \iff & \forall x'\in S,  \mathcal{F},x'\Vdash_\nu\varphi\\
     \mathcal{F},x\Vdash_\nu\forall p\varphi & \iff & \forall \nu'\sim_p \nu,  \mathcal{F},x\Vdash_{\nu'}\varphi.
     \end{array}
\end{align*}
A formula $\varphi$ is \textit{valid} if $\mathcal{F},x\Vdash_\nu\varphi$ for every possibility frame $\mathcal{F}=(S,\sqsubseteq)$, $x\in S$, and valuation $\nu$ for $\mathcal{F}$.
\end{definition}

As a consequence of the main theorem in \citealt{Holliday2019}, we have the following completeness theorem (see \citealt[\S~5.1]{Holliday2021-HOLPS-4}).

\begin{theorem}\label{S5Pi}
The set of formulas valid according to the possibility semantics above is axiomatized by the logic $\mathsf{S5}\Pi$ of Bull \citeyearpar{Bull1969} and Fine \citeyearpar{Fine1970}, which adds to the modal logic $\mathsf{S5}$ the following axioms and rule for the propositional quantifiers:
\begin{itemize}
\item Instantiation (INS): $\forall p\varphi \to \varphi[\psi/p]$ where $\psi$ is free for $p$ in $\varphi$;
\item Universal generalization (UG): If $\varphi \to \psi$ is a theorem and $p \not\in \free(\varphi)$, then $\varphi \to \forall p \psi$ is a theorem.\footnote{In \citealt{Holliday2019}, a different but equivalent axiomatization is given using universal distribution and vacuous quantification axioms, plus a more limited form of universal generalization.}
\end{itemize}
\end{theorem}

Thus, a simple possibility semantics for $\lpib$ admits an elegant axiomatization. Axiomatizing a possible world semantics for $\lpib$ requires adding an axiom that asserts the existence of a true world proposition (see \citealt{Fine1970}): $\exists q(q\wedge W(q))$, using the definition of $W(q)$ in Section~\ref{Intro}. Such an axiom is of course invalid in possibility semantics, as shown by the infinite binary tree in Figure~\ref{BTframe}.

\section{Fine's argument for worlds}\label{Fine}

Although in the previous section we saw a possibility frame in which every possibility can be further refined, we will now consider an argument to the effect that once we add an \textit{actuality} operator to our language, then every possibility must be refined by a possible world. As noted in Section~\ref{Intro}, we first learned of this argument from Kit Fine in 2017. Below is a sketch of Fine's syntactic proof, using the axioms and rules in Table~\ref{table:Fine}. The principles for $\mathsf{A}$ are drawn from \citealt{Crossley1977}. The $\mathsf{A}$-to-$\Box$ rule is not an explicit rule in their logic of actuality and necessity, but by an obvious semantic argument plus Crossley and Humberstone's soundness and completeness theorems, the rule is admissible in their logic.

\begin{table}[h]
    \begin{center}
    \begin{tabular}{cl}
        \hline
        \multicolumn{2}{l}{\textbf{Logic $\mathsf{S5}\Pi$ for $\Box$}} \\
        & All instances of tautologies \\
        & $\mathsf{S5}$ axiom schemas for $\Box$ \\
        (MP) & From $\varphi$ and $\varphi \to \psi$ derive $\psi$ \\
        (NEC) & From $\varphi$ derive $\Box\varphi$ \\
        (INS) & $\forall p \varphi \to \varphi[\psi/p]$ when $\psi$ is free for $p$ in $\varphi$ \\
        (UG) & From $\varphi \to \psi$ derive $\varphi \to \forall p \psi$ if $p \not\in \free(\varphi)$ \\ \\
        \multicolumn{2}{l}{\textbf{Axioms and rules for $\mathsf{A}$}} \\
        & $\mathsf{K}$ axiom schema for $\mathsf{A}$ \\
        (BA) & $\Box \varphi \to \mathsf{A} \varphi$ \\
        (NA) & $\mathsf{A}\lnot\varphi \leftrightarrow \lnot\mathsf{A} \varphi$ \\
        (SR) & $\mathsf{A}(\mathsf{A}p \to p)$ \\
        (BCA) & $\forall p \mathsf{A}\varphi \to \mathsf{A}\forall p \varphi$ \\
        (RA) & $\mathsf{A}\varphi \to \Box\mathsf{A}\varphi$ \\
        ($\mathsf{A}$-to-$\Box$) & From $\mathsf{A}\varphi$ derive $\Box\varphi$, provided $\mathsf{A}$ does not occur in $\varphi$ \\
        \hline
    \end{tabular}
    \end{center}
    \caption{Axioms and rules used in Fine's argument}
    \label{table:Fine}
\end{table}
 \begin{enumerate}
 \item To derive: $\exists q \mathsf{A}(q\wedge W(q))$;
 \item Given the definition of $W(q)$, it suffices to derive $\exists q \mathsf{A}(q\wedge \forall p(p\to \Box (q\to p)))$;
 \item Then it suffices to derive $\mathsf{A}\varphi$ and $\mathsf{A}\forall p(p\to \Box (\varphi\to p))$ for some $\varphi$;
 \item Fine's strategy: set $\varphi:=\forall p(\mathsf{A}p\to p)$;
 \item Since $\mathsf{A}\varphi$ is derivable using (SR), (UG), and (BCA), we need only derive $\mathsf{A}\forall p(p\to \Box (\varphi\to p))$;
 \item By (BCA), it suffices to derive $\forall p \mathsf{A}(p\to \Box (\varphi\to p))$;
 \item By (UG), it suffices to derive $\mathsf{A}(p\to \Box (\varphi\to p))$;
 \item Given (NA), it suffices to refute $\mathsf{A}\neg(p\to \Box (\varphi\to p))$, i.e., $\mathsf{A}(p\wedge \Diamond (\varphi\wedge\neg p))$;
 \item $\mathsf{A}(p\wedge \Diamond (\varphi\wedge\neg p))\to \mathsf{A}(\mathsf{A}p\wedge \Diamond (\varphi\wedge\neg p))$, as an easy theorem using (SR) and (NA);
 \item\label{AtoBoxA} $\mathsf{A}(\mathsf{A}p\wedge \Diamond (\varphi\wedge\neg p))\to\mathsf{A}(\Box\mathsf{A}p\wedge \Diamond (\varphi\wedge\neg p))$, using   (RA);
 \item $\mathsf{A}(\Box\mathsf{A}p\wedge \Diamond (\varphi\wedge\neg p))\to \mathsf{A}\Diamond(\mathsf{A}p\wedge \varphi\wedge\neg p)$, by normal modal reasoning;
 \item $\mathsf{A}\Diamond(\mathsf{A}p\wedge \varphi\wedge\neg p)\to\bot$, because of what $\varphi$ is!
 \item\label{ExistsActual} Therefore, we obtain $\exists q\mathsf{A}(q\wedge W(q))$.
 \end{enumerate}
In addition, using the well-known fact that the converse Barcan axiom $\exists q \mathsf{A}\psi \to \mathsf{A}\exists q\psi$ is derivable in the logic of Table \ref{table:Fine},\footnote{Note that we have necessitation for $\mathsf{A}$ since we have (NEC) and (BA). Then the derivation follows the well-known pattern of $\forall q \psi \to \psi$, $\mathsf{A}\forall q \psi \to \mathsf{A}\psi$, $\mathsf{A}\forall q \psi \to \forall q \mathsf{A}\psi$, and finally after dualization with (NA), $\exists q\mathsf{A}\psi \to \mathsf{A}\exists q\psi$.} from \ref{ExistsActual} we can further derive
\begin{enumerate}
\setcounter{enumi}{13}
\item\label{ActualExists} $\mathsf{A}\exists q(q\wedge W(q))$. 
\end{enumerate}

It is now instructive to consider a later argument of Fine's~\citeyearpar{Fine2018}, which is not the same as the 2017 argument (as the later argument reasons about states rather than propositions) but suggests a way to continue beyond step \ref{ActualExists}:
\begin{quote}It may now be argued that @ [the fusion of all actual states] is a world state in the sense of its not being a proper part of any other state in the state space \dots. 

This gives us the existence of at least one world state relative to the given state space. But the argument generalizes and applies as a matter of necessity to whichever states might be actual; and so we arrive at the conclusion that each possible state of the state space will be part of a world state. The assumption that each of these world states already belongs to the state space would therefore appear to be relatively harmless. (p. 9)\end{quote}

\noindent The formal analogue of Fine's claim that ``the argument generalizes and applies as a matter of necessity to whichever states might be actual'' is the following step:
 \begin{enumerate}
 \setcounter{enumi}{14}
\item\label{AtoBox} $\Box\exists q(q \wedge W(q))$ from \ref{ActualExists} by the $\mathsf{A}$-to-$\Box$ rule, since $\mathsf{A}$ does not occur in $\exists q (q\wedge W(q))$.
\end{enumerate}

\noindent Now given the necessary existence of true world propositions, one can derive the FTWT as follows:
\begin{enumerate}
 \setcounter{enumi}{15}
\item $\Diamond r\to \Diamond (r\wedge \exists q(q\wedge W(q)))$ from \ref{AtoBox} by normal modal reasoning;
\item $\Diamond r\to \Diamond \exists q(r\wedge q\wedge W(q))$ from the previous step;
\item $\Diamond r\to \Diamond \exists q(q\wedge W(q)\wedge \Box (q\to r))$ from the previous step by (INS) applied to $W(q)$;
\item\label{BarcanDiamond} $\Diamond r\to \exists q\Diamond (q\wedge W(q)\wedge \Box (q\to r))$ from the previous step using Barcan for $\Diamond$, derivable in $\mathsf{S5}\Pi$;
\item $\Diamond r\to \exists q(\Diamond q\wedge W(q)\wedge \Box (q\to r))$ from the previous step using $\mathsf{S5}$ for $\Diamond$.
\end{enumerate}

In the rest of this paper, we will consider three ways of rejecting Fine's argument:

\begin{itemize}
\item[I.] Due to the partiality of actuality, there is a mistake in step~\ref{AtoBoxA} with the use of $\mathsf{A}p\to\Box\mathsf{A}p$.
\item[] But even if one grants the punctiformity of actuality, there are still problems:
\item[II.] If $\exists$ ranges only over actually existing propositions,  there is a mistake in step~\ref{AtoBox} with the use of the $\mathsf{A}$-to-$\Box$ rule.
\item[III.] Even if $\exists$ ranges over actual and possible propositions, there is a mistake in step~\ref{BarcanDiamond} with the use of the Barcan principle for $\Diamond$, due to propositional contingentism.
\end{itemize}
\noindent Another response is to question the use of a propositional actuality operator (cf.~\citealt{Wehmeier2012,Yalcin2015}), but this is not a response we will discuss in this paper.

\section{Denial of the actual world}\label{DenyActualWorld}

Humberstone \citeyearpar{Humberstone1981} briefly addresses the question of whether the \textit{actual world} must exist as follows:
\begin{quote}I say that the idea of a possible world is \textit{in general} inadmissible in anticipation of the response: but surely you acknowledge that the actual world, at least, is a fully determinate possibility: \textit{its} punctiformity is not open to question. Fortunately we do
not need to decide on the question of whether or not this response is correct
before looking at the semantic repercussions of replacing worlds by less
specific possibilities, since the notion of a model with which we shall be
operating does not especially distinguish any one such possibility as `actual'. (p.~315).
\end{quote}
In this section, we will question the punctiformity of actuality. In Section \ref{Aoperator}, we give a possibility semantics for the actuality operator $\mathsf{A}$ that invalidates a key step in Fine's argument for the existence of the actual world. Then in Section \ref{PluralQuant}, we will consider a related argument using \textit{plural quantification} (from \citealt{fritzFoundationsModalityPropositions2023}) instead of an actuality operator, and we will show how possibility models invalidate a key step in that argument as~well.

\subsection{Actuality operator}\label{Aoperator}

In this section, we focus on the use of $\mathsf{A}p\to\Box\mathsf{A}p$, or equivalently using (NA), $\Diamond\mathsf{A}p\to\mathsf{A}p$, in step \ref{AtoBoxA} of Fine's argument. The dubiousness of this principle can be seen by considering the openness of the future in a metaphysical rather than epistemic sense (also see \citealt{Glazier2024} and \citealt{Glazier2025} for arguments against the principle). If Aristotle's famous example of the sea battle is a case of genuine openness, then it is metaphysically possible that actually there will be a sea battle in the future and it is metaphysically possible that actually there will not be a sea battle in the future: $\Diamond \mathsf{A}Fs\wedge \Diamond \mathsf{A}\neg Fs$. In a logic of actuality with $\Diamond \mathsf{A}p\to \mathsf{A}p$, this would entail $\mathsf{A} Fs\wedge \mathsf{A} \neg Fs$, which is absurd. Thus, accepting genuine openness, we reject $\Diamond\mathsf{A}p\to\mathsf{A}p$. Below we provide a formal semantics that invalidates this principle while retaining the other two key principles of actuality: $\mathsf{A} \lnot p \leftrightarrow \lnot \mathsf{A} p$ and $\mathsf{A}(\mathsf{A}p \to p)$. Our formal semantics also easily validates the Barcan scheme $\forall p \mathsf{A} \varphi \to \mathsf{A}\forall p \varphi$, so the more intuitive $\mathsf{A}\forall p (\mathsf{A}p \to p)$ is also validated.

In possibility semantics, normal modal operators like $\mathsf{A}$ can be given a semantics using accessibility relations, as in \citealt{Humberstone1981}, or using accessibility functions, as in \citealt{Holliday2014}. Here we take the latter approach, since anyway we want $\mathsf{A}$ to be a functional modality satisfying $\mathsf{A} \lnot p \leftrightarrow \lnot \mathsf{A} p$. 

\begin{definition}\label{PFA-alt}
    A \textit{possibility frame with actuality} is a tuple $\mathcal{F} = (S,\sqsubseteq, f)$ where $(S,\sqsubseteq)$ is a separative possibility frame and $f:S\to S$ satisfies the following conditions:
    \begin{enumerate}
        \item (Monotonicity) for all $x\in S$ and $x'\sqsubseteq x$, $f(x')\sqsubseteq f(x)$;
        \item\label{PFA-alt2} (Density) for all $x \in S$ and $y \sqsubseteq f(x)$, there is an $x' \sqsubseteq x$ such that $f(x') \sqsubseteq y$;
        \item (Idempotence) for all $x\in S$, $f(f(x)) = f(x)$.
    \end{enumerate}
\end{definition}

Let $\lpiba$ be the language that extends $\lpib$ with the operator $\mathsf{A}$.
Its semantics on possibility frames with actuality is defined by extending Definition \ref{def:possibility-semantics} with the following clause for $\mathsf{A}$:
\begin{itemize}
\item $\mathcal{F},x\Vdash_\nu \mathsf{A}\varphi$ iff $\mathcal{F},f(x)\Vdash_\nu\varphi$.
\end{itemize}

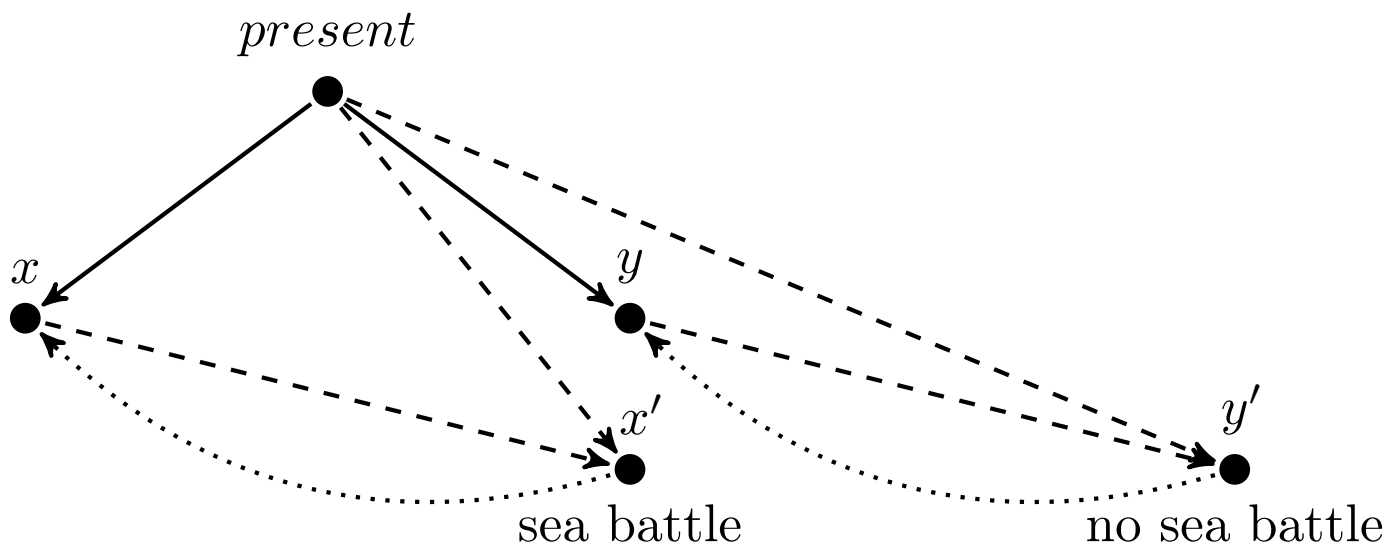
\begin{figure}[ht]
\begin{center}
\begin{tikzpicture}[->,>=stealth',shorten >=1pt,shorten <=1pt, auto,node
distance=2cm,thick,every loop/.style={<-,shorten <=1pt}]
\tikzstyle{every state}=[fill=gray!20,draw=none,text=black]

\node[circle,draw=black!100,fill=black!100, label=above:$present$,inner sep=0pt,minimum size=.175cm] (t) at (2,1.5) {{}};

\node[circle,draw=black!100,fill=black!100, label=above:$x$,inner sep=0pt,minimum size=.175cm] (x) at (0,0) {{}};
\node[circle,draw=black!100,fill=black!100, label=above:$y$,inner sep=0pt,minimum size=.175cm] (y) at (4,0) {{}};

\node[circle,draw=black!100,fill=black!100, label=above:\;\,$x'$,label=below:sea battle,inner sep=0pt,minimum size=.175cm] (x') at (4,-1) {{}};
\node[circle,draw=black!100,fill=black!100, label=above:\;$y'$,label=below:no sea battle,inner sep=0pt,minimum size=.175cm] (y') at (8,-1) {{}};

\path (t) edge[->] node {{}} (x);
\path (t) edge[->] node {{}} (y);

\path (t) edge[dashed,->] node {{}} (x');
\path (t) edge[dashed,->] node {{}} (y');

\path (x) edge[dashed,->] node {{}} (x');
\path (y) edge[dashed,->] node {{}} (y');

\path (x') edge[dotted,bend left,->] node {{}} (x);
\path (y') edge[dotted,bend left,->] node {{}} (y);

\end{tikzpicture}
\end{center}
\caption{A possibility frame with temporal relations for Aristotle's sea battle from \citealt{Holliday2021-HOLPS-4} (Example~5.3.9). Solid arrows represent the refinement relation, dashed arrows represent the future accessibility relation, and dotted arrows represent the past accessibility relation.}\label{SeaBattleFig}
\end{figure}

Crucially, $f(x)$ can be a partial possibility rather than a complete world. For example, consider the possibility frame with additional temporal accessibility relations shown in Figure~\ref{SeaBattleFig}. We will not formally introduce temporal accessibility relations in this paper, but suffice it to say that $x'$ is a future possibility in which there is a sea battle, while $y'$ is a future possibility in which there is no sea battle. To turn this temporal frame into a possibility frame with actuality, let $f(z)=z$ for each possibility $z$. Then $f(present)=present$, so actuality from the perspective of the \textit{present} is partial rather than punctiform: it has two proper refinements, namely $x$---in which $Fs$ is true in the temporal frame---and $y$---in which $Fs$ is false in the temporal frame. We could also add to the frame a counterfactual present, named $counterpresent$, in which some detail differs from the actual present, and then set $f(counterpresent)=present$ (adding refinements $x_c$ and $y_c$ of $counterpresent$ with $f(x_c)=x$ and $f(y_c)=y$). For our purposes here, the key point is that if $x$ settles $Fs$ as true, while $y$ settles $Fs$ as false, then  $\Diamond \mathsf{A}Fs$ is settled as true at the $present$, but $\mathsf{A}Fs$ is not, so this frame refutes the axiom $\Diamond \mathsf{A}p\to \mathsf{A}p$.

\begin{proposition}\label{prop:sfivepia-soundness}
    $\mathsf{S5}\Pi$ and the axioms for $\mathsf{A}$ shown in Table \ref{table:LOGDATL} (not including (ATL) and (ATLF)) below are valid on possibility frames with actuality.
\end{proposition}

\begin{table}[t]
    \begin{center}
    \begin{tabular}{cl}
        \hline
        \multicolumn{2}{l}{\textbf{Logic $\mathsf{S5}\Pi$ for $\Box$}} \\
        & All instances of tautologies \\
        & $\mathsf{S5}$ axiom schemas for $\Box$ \\
        (MP) & From $\varphi$ and $\varphi \to \psi$ derive $\psi$ \\
        (NEC) & From $\varphi$ derive $\Box\varphi$ \\
        (INS) & $\forall p \varphi \to \varphi[\psi/p]$ when $\psi$ is free for $p$ in $\varphi$ \\
        (UG) & From $\varphi \to \psi$ derive $\varphi \to \forall p \psi$ if $p \not\in \free(\varphi)$ \\ \\
        \multicolumn{2}{l}{\textbf{Axioms for $\mathsf{A}$}} \\
        & $\mathsf{K}$ axiom schema for $\mathsf{A}$ \\
        (BA) & $\Box \varphi \to \mathsf{A} \varphi$ \\
        (NA) & $\mathsf{A}\lnot\varphi \leftrightarrow \lnot\mathsf{A} \varphi$ \\
        (SR) & $\mathsf{A}(\mathsf{A}p \to p)$ \\
        (BCA) & $\forall p \mathsf{A}\varphi \to \mathsf{A}\forall p \varphi$ \\ \\
        \multicolumn{2}{l}{\textbf{Doubly atomless}} \\
        & $(\varphi \approx \psi) := \Box(\varphi \leftrightarrow \psi)$ \\
        & $\sff(\varphi) := \forall q(\Box(\varphi \to \mathsf{A}q) \to q)$, where $q\notin\free(\varphi)$ \\
        (ATL) & $\forall p (\Diamond p \to \exists q (\Diamond(p \land q) \land \Diamond(p \land \lnot q)))$ \\
        (ATLF) & $\forall p \big((\Diamond p \land \lnot\Diamond(p \land \sff(p)) )\to \exists q((\sff(p) \approx \sff(p \land q)) \land (\sff(p)\approx \sff(p \land \lnot q)))\big)$ \\
        \hline
    \end{tabular}
    \end{center}
    \caption{The system $\LOGDATL$}
    \label{table:LOGDATL}
\end{table}

\begin{proof}
    Let $\mathcal{F} = (S, \sqsubseteq, f)$ be a possibility frame with actuality.
    To show the validity of (INS), where now every formula in $\lpiba$ can be used to instantiate a universally quantified formula, we claim that $\tset{\varphi}^\nu := {\{s \in S \mid \mathcal{F}, s \Vdash_\nu \varphi\}}$ is always a regular open.
    This can be shown by a routine induction once we show that for any regular open $X$, $f^{-1}[X]$ is also a regular open, since $\tset{\mathsf{A}\varphi}^\nu = f^{-1}\big[\tset{\varphi}^\nu\big]$.
    The persistence of $f^{-1}[X]$ follows from the persistence of $X$ and the monotonicity of $f$.
    Now suppose $x \not\in f^{-1}[X]$, i.e., $f(x) \not\in X$.
    By the refinability of $X$, we have a $y \sqsubseteq f(x)$ such that no $y' \sqsubseteq y$ is in $X$.
    By the density and monotonicity of $f$, there must be an $x' \sqsubseteq x$ such that $f(x') \sqsubseteq y$, and moreover every $x'' \sqsubseteq x'$ is such that $f(x'') \sqsubseteq f(x') \sqsubseteq y$.
    Then every $x'' \sqsubseteq x'$ is such that $f(x'') \not\in X$, i.e., $x'' \not\in f^{-1}[X]$.
    So $x'$ witnesses the refinability of $f^{-1}[X]$ for $x$.
    The other $\mathsf{S5}\Pi$ axioms and rules do not use $\mathsf{A}$, and their soundness is easy to verify.

    Now we check the axioms for $\mathsf{A}$. The $\mathsf{K}$ schema for $\mathsf{A}$, (BA), and (BCA) are easy and omitted.
    For (NA), it is enough to show that for any $s \in S$ and valuation $\nu$, we have $\mathcal{F}, s \Vdash_\nu \mathsf{A}\lnot\varphi$ iff $\mathcal{F}, s \Vdash_\nu \lnot\mathsf{A}\varphi$.
    We omit reference to $\mathcal{F}$ in the following.
    \begin{itemize}
        \item Suppose $s \Vdash_\nu \mathsf{A}\lnot\varphi$. Then $f(s) \Vdash_\nu \lnot\varphi$, meaning that for every $ x\sqsubseteq f(s)$, $x \not\Vdash_\nu \varphi$.
            Now consider an arbitrary $s' \sqsubseteq s$.
            By the monotonicity of $f$, $f(s') \sqsubseteq f(s)$.
            Then $f(s') \not\Vdash_\nu\varphi$ and thus $s' \not\Vdash_\nu \mathsf{A}\varphi$.
            This shows that $s \Vdash_\nu \lnot\mathsf{A}\varphi$.
        \item Suppose $s \Vdash_\nu \lnot\mathsf{A}\varphi$.
        Our goal is to show that $s \Vdash_\nu \mathsf{A}\lnot\varphi$, i.e., for every $x \sqsubseteq f(s)$, $x \not\Vdash_\nu \varphi$.
        Take an arbitrary $x \sqsubseteq f(s)$.
        By the density of $f$, we have an $s' \sqsubseteq s$ such that $f(s') \sqsubseteq x$.
        Using $s \Vdash_\nu \lnot\mathsf{A}\varphi$, $f(s') \not\Vdash_\nu \varphi$, and this implies $x \not\Vdash_\nu \varphi$ since $\tset{\varphi}^\nu$ must be a regular open and in particular persistent.
    \end{itemize}
    For (SR), we only need to verify that if $f(s) = s$ and $x \sqsubseteq s$, then $f(x) = x$ as well.
    Suppose $f(s) = s$.
    Then by the density of $f$, for every $x \sqsubseteq s$, there is an $s' \sqsubseteq s$ such that $f(s') \sqsubseteq x$.
    By the idempotence of $f$, $f(f(s')) = f(s')$.
    Setting $x'=f(s')$, this shows that $(*)$ for every $x \sqsubseteq s$, there is an $x' \sqsubseteq x$ such that $f(x') = x'$.
    In other words, reflexive possibilities are dense under $s$. Now take any $x \sqsubseteq s$.
    We show $f(x) = x$ by deriving a contradiction from both $f(x) \not\sqsubseteq x$ and $x \not\sqsubseteq f(x)$.
    \begin{itemize}
        \item Suppose $f(x) \not\sqsubseteq x$.
            By separativity, we have a $y \sqsubseteq f(x)$ such that $y \incompat x$.
            By the density of $f$, we have a $z \sqsubseteq x$ such that $f(z) \sqsubseteq y$.
            By downward preservation of $\incompat$ and the monotonicity of $f$, it is clear that for every $z' \sqsubseteq z$, $f(z') \incompat z'$, which means $f(z') \not= z'$.
            This violates $(*)$ applied to $z$, which refines $s$ by way of $x$.
        \item Suppose $x \not\sqsubseteq f(x)$.
        By separativity, we have a $y \sqsubseteq x$ such that $y \incompat f(x)$.
        Again, by downward preservation of $\incompat$ and the monotonicity of $f$, for every $y' \sqsubseteq y$, we have $f(y') \incompat y'$ and thus $f(y') \not= y'$.
        This violates $(*)$ applied to $y$.
    \end{itemize}
    The validity of (SR) now follows by simply unpacking the semantics.
\end{proof}

In fact, the conditions in Definition \ref{PFA-alt} are necessary for the validity of the axioms.
\begin{proposition}\label{PFA-correspondence}
    For any triple $(S, \sqsubseteq, f)$ where $(S, \sqsubseteq)$ is a separative possibility frame, the following are equivalent:
    \begin{itemize}
        \item $(S, \sqsubseteq, f)$ is a possibility frame with actuality under Definition \ref{PFA-alt};
        \item $f^{-1}$ maps regular opens to regular opens and $(S, \sqsubseteq, f)$ validates (NA) and (SR), or equivalently, for any regular open $X$,
            \begin{align*}
                f^{-1}[\lnot X] = \lnot f^{-1}[X] \text{ and } f^{-1}[f^{-1}[X] \to X] = S.
            \end{align*}
    \end{itemize}
\end{proposition}
\begin{proof}
    The forward direction is just Proposition \ref{prop:sfivepia-soundness}.
    We now show the converse.
    Assume $f^{-1}$ maps regular opens to regular opens and satisfies both equations.

    \textit{Monotonicity.}
    Suppose $x' \sqsubseteq x$ and, for contradiction, $f(x') \not\sqsubseteq f(x)$.
    By separativity, there is a $z \sqsubseteq f(x')$ with $z \incompat f(x)$.
    Then $f(x) \in \lnot(\dar z)$, so $x \in f^{-1}[\lnot(\dar z)]$.
    Since $f^{-1}[\lnot(\dar z)]$ is a regular open and in particular persistent, $x' \in f^{-1}[\lnot(\dar z)]$, so $f(x') \incompat z$.
    But $z \sqsubseteq f(x')$, a contradiction.

    \textit{Density.}
    Suppose $y \sqsubseteq f(x)$ and, for contradiction, that no $x' \sqsubseteq x$ satisfies $f(x') \sqsubseteq y$, i.e., $\dar x \cap f^{-1}[\dar y] = \varnothing$.
    Then $x \in \lnot f^{-1}[\dar y]$.
    By the functionality equation, $\lnot f^{-1}[\dar y] = f^{-1}[\lnot\dar y]$, so $f(x) \in \lnot\dar y$, meaning $f(x) \incompat y$.
    But $y \sqsubseteq f(x)$, contradicting $f(x) \incompat y$.

    \textit{Idempotence.}
    The shift-reflexivity equation gives: for all $s$ and all $t \sqsubseteq f(s)$, if $f(t) \in X$ then $t \in X$, for every regular open $X$.
    Since the regular opens of a separative frame separate points, this yields $t \sqsubseteq f(t)$ for all $t \sqsubseteq f(s)$.
    In particular, taking $t = f(x)$ (which satisfies $f(x) \sqsubseteq f(x)$), we obtain $f(x) \sqsubseteq f(f(x))$ for every $x$.
    Suppose for contradiction that $f(f(x)) \neq f(x)$, i.e., $f(f(x)) \not\sqsubseteq f(x)$.
    By separativity, there is $z \sqsubseteq f(f(x))$ with $z \incompat f(x)$.
    Since $z \sqsubseteq f(f(x))$, the shift-reflexivity condition (applied to $s = f(x)$) gives $z \sqsubseteq f(z)$.
    By density (already established), there is an $s' \sqsubseteq f(x)$ with $f(s') \sqsubseteq z$.
    Then $s' \sqsubseteq f(s') \sqsubseteq z$, so $s'$ is a common refinement of $f(x)$ and $z$, contradicting $z \incompat f(x)$.
\end{proof}

To starkly contrast with the possible world picture, consider the following class of possibility frames with actuality.

\begin{definition}\label{def:doubly-atomless}
    A possibility frame with actuality $\mathcal{F}=(S,\sqsubseteq, f)$ is \emph{doubly atomless} iff:
    \begin{enumerate}
        \item for all $x\in S$, there are $y, z \sqsubseteq x$ such that $y \incompat z$;
        \item for all $x\in S$ such that $x \incompat f(x)$, there are $y, z \sqsubseteq x$ such that $y \incompat z$ and $f(x)=f(y)=f(z)$.
    \end{enumerate}
\end{definition}

\noindent According to the first condition, for any possibility $x$, there are incompatible refinements $y$ and $z$ of $x$. Imagine not just one sea battle but an infinite sequence of future coin flips, none of which are now determined; this yields a full binary tree of refinements of the present state $x$. Concerning the second condition, note that if $x\incompat f(x)$, then the formula $p\wedge\neg \mathsf{A}p$ is satisfiable at $x$; hence we call such an $x$ a ``counterfactual possibility.'' The second condition says that every counterfactual possibility $x$ can be refined to two incompatible possibilities $y$ and $z$, where their incompatibility concerns how things are at $y$ and $z$, not what is actually true.

\begin{example}
    The full binary tree with $f$ being the identity function is a possibility frame with actuality, and it has no worlds.
    It is also clear that it is doubly atomless; note that the second atomlessness condition is satisfied trivially.
\end{example}

\begin{example}\label{T4ex}
    For a less trivial example, consider a possibility frame with a full binary tree $T^2$ and a disjoint full quaternary tree $T^4$.
    Let $f$ be the identity on $T^2$, and let $f$ of the root of $T^4$ be the root of $T^2$.
    Then recursively define $f$ on the other nodes of $T^4$ as follows: suppose $f(s)$ is defined, and let $t_1, t_2, t_3, t_4$ be the four children of $s$; let $f(t_1) = f(t_2) = f(s)$, and let $f(t_3)$ and $f(t_4)$ be the two children of $f(s)$, respectively.
    This is a doubly atomless possibility frame with actuality.
    Monotonicity and idempotence are easy to see.
    Density on $T^2$ is trivial, while on $T^4$, it is guaranteed by the third and fourth children of the nodes.
    The first condition for double atomlessness is easy since both trees branch at every node.
    The second condition is met using the first and the second children of each node in $T^4$.
\end{example}
\begin{figure}[ht]
\begin{center}
\begin{tikzpicture}[->,>=stealth',shorten >=1pt,shorten <=1pt, auto,node
distance=2cm,thick,every loop/.style={<-,shorten <=1pt}]
\tikzstyle{every state}=[fill=gray!20,draw=none,text=black]

\node[] (0) at (0,0) {{$\epsilon$}};
\node[circle,inner sep=0pt,minimum size=.175cm] (00) at (-0.5,-1) {{0}};
\node[circle,inner sep=0pt,minimum size=.175cm] (01) at (0.5,-1) {{1}};
\node[circle,inner sep=0pt,minimum size=.175cm] (000) at (-0.75,-2) {{00}};
\node[circle,inner sep=0pt,minimum size=.175cm] (001) at (-0.25,-2) {{01}};
\node[circle,inner sep=0pt,minimum size=.175cm] (010) at (0.25,-2) {{10}};
\node[circle,inner sep=0pt,minimum size=.175cm] (011) at (0.75,-2) {{11}};

\path (0) edge[->] node {{}} (00);
\path (0) edge[->] node {{}} (01);
\path (00) edge[->] node {{}} (000);
\path (00) edge[->] node {{}} (001);
\path (01) edge[->] node {{}} (010);
\path (01) edge[->] node {{}} (011);

\node[] (r) at (6.75,0) {{$\epsilon$}};

\node[circle,inner sep=0pt,minimum size=.175cm] (r0) at (3.75,-1) {{$\epsilon$}};
\node[circle,inner sep=0pt,minimum size=.175cm] (r1) at (5.75,-1) {{$\epsilon$}};
\node[circle,inner sep=0pt,minimum size=.175cm] (r2) at (7.75,-1) {{0}};
\node[circle,inner sep=0pt,minimum size=.175cm] (r3) at (9.75,-1) {{1}};

\path (r) edge[->] node {{}} (r0);
\path (r) edge[->] node {{}} (r1);
\path (r) edge[->] node {{}} (r2);
\path (r) edge[->] node {{}} (r3);

\node[circle,inner sep=0pt,minimum size=.175cm] (r00) at (3,-2) {{$\epsilon$}};
\node[circle,inner sep=0pt,minimum size=.175cm] (r01) at (3.5,-2) {{$\epsilon$}};
\node[circle,inner sep=0pt,minimum size=.175cm] (r02) at (4,-2) {{0}};
\node[circle,inner sep=0pt,minimum size=.175cm] (r03) at (4.5,-2) {{1}};

\path (r0) edge[->] node {{}} (r00);
\path (r0) edge[->] node {{}} (r01);
\path (r0) edge[->] node {{}} (r02);
\path (r0) edge[->] node {{}} (r03);

\node[circle,inner sep=0pt,minimum size=.175cm] (r10) at (5,-2) {{$\epsilon$}};
\node[circle,inner sep=0pt,minimum size=.175cm] (r11) at (5.5,-2) {{$\epsilon$}};
\node[circle,inner sep=0pt,minimum size=.175cm] (r12) at (6,-2) {{0}};
\node[circle,inner sep=0pt,minimum size=.175cm] (r13) at (6.5,-2) {{1}};

\path (r1) edge[->] node {{}} (r10);
\path (r1) edge[->] node {{}} (r11);
\path (r1) edge[->] node {{}} (r12);
\path (r1) edge[->] node {{}} (r13);

\node[circle,inner sep=0pt,minimum size=.175cm] (r20) at (7,-2) {{0}};
\node[circle,inner sep=0pt,minimum size=.175cm] (r21) at (7.5,-2) {{0}};
\node[circle,inner sep=0pt,minimum size=.175cm] (r22) at (8,-2) {{00}};
\node[circle,inner sep=0pt,minimum size=.175cm] (r23) at (8.5,-2) {{01}};

\path (r2) edge[->] node {{}} (r20);
\path (r2) edge[->] node {{}} (r21);
\path (r2) edge[->] node {{}} (r22);
\path (r2) edge[->] node {{}} (r23);

\node[circle,inner sep=0pt,minimum size=.175cm] (r30) at (9,-2) {{1}};
\node[circle,inner sep=0pt,minimum size=.175cm] (r31) at (9.5,-2) {{1}};
\node[circle,inner sep=0pt,minimum size=.175cm] (r32) at (10,-2) {{10}};
\node[circle,inner sep=0pt,minimum size=.175cm] (r33) at (10.5,-2) {{11}};

\path (r3) edge[->] node {{}} (r30);
\path (r3) edge[->] node {{}} (r31);
\path (r3) edge[->] node {{}} (r32);
\path (r3) edge[->] node {{}} (r33);

\node at (0,-2.5) {{${\vdots}$}};
\node at (6.75,-2.5) {{${\vdots}$}};

\end{tikzpicture}
\end{center}
\caption{The possibility frame with actuality from Example~\ref{T4ex}. For each node in $T^4$ on the right, its label indicates its $f$-image in $T^2$ on the left.}\label{T4frame}
\end{figure}
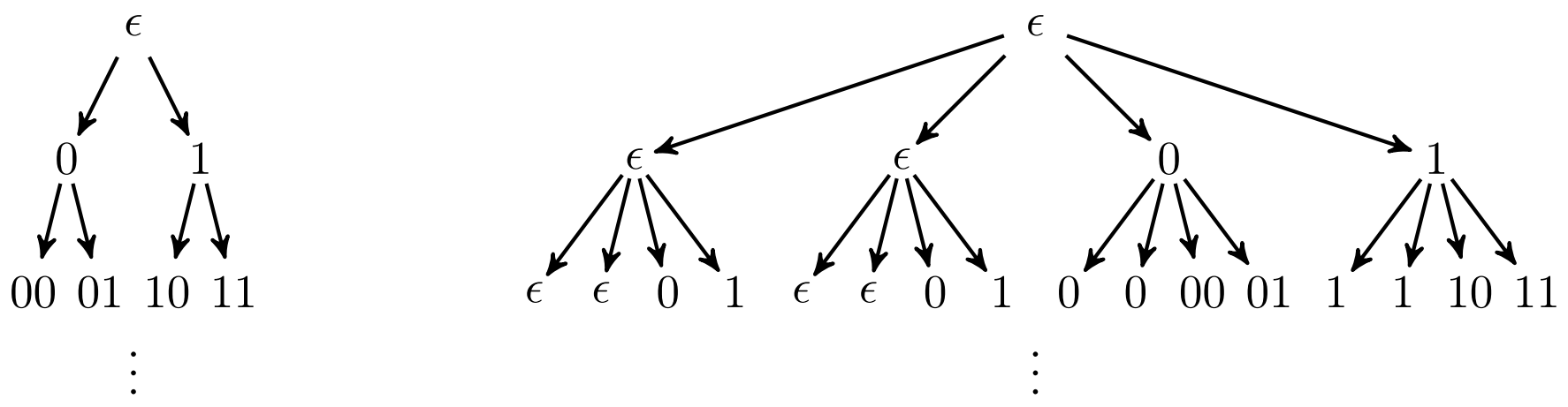

We now come to the main theorem of this section.

\begin{theorem} 
    The logic of doubly atomless possibility frames with actuality in $\lpiba$ is axiomatized by the system $\LOGDATL$ defined in Table \ref{table:LOGDATL}.
\end{theorem}
\noindent We prove this theorem in Appendix \ref{sec:LOGDATL-axiomatization}.
Axioms (ATL) and (ATLF) essentially correspond to the two conditions for double atomlessness, respectively. This is easy to see for (ATL) and the first atomlessness condition. For (ATLF), observe that $\tset{\mathsf{f}(\varphi)}^\nu$ is the smallest regular open extending $f[\tset{\varphi}^\nu]$, and this operator mapping $X$ to the smallest regular open extending $f[X]$ is clearly monotone.
More needs to be said to show the validity of (ATLF) in full (Lemma \ref{lem:atomlessness-preserved}), but the case when $\nu(p)$ is of the form $\dar x$ should be clear.
The completeness direction uses the well-known concept of existentially closed algebras and model completions.
We show that the first-order counterparts of (ATL) and (ATLF) ensure existential closure for actuality algebras, which are tense modal algebras satisfying (NA) and (SR), and use model completeness for the class of existentially closed actuality algebras.
Our direct inspiration is the thesis of \citealt{Landi-Thesis-2019}, in which the author axiomatizes the model completion of $\mathsf{S5}$ algebras and contact algebras.
Axiomatizations of the model completions of other varieties of algebras arising from logics include \citealt{Albert-Burris-FAECPS-1986} (semilattices in addition to posets), \citealt{Darniere-ModelcompletionVarietiesCoHeyting2018} (co-Heyting algebras), and \citealt{CaraiECBS2019} (Brouwerian semilattices).

\subsection{Plural quantification}\label{PluralQuant}

Building on earlier ideas such as those by \citet{Fine1977Postscript,finePropertiesPropositionsSets1977}, \citet[Chapter 8]{fritzFoundationsModalityPropositions2023} gave an argument for the existence of world propositions using pluralities of propositions.
The idea is simple: we take the plurality $pp$ of the true propositions.
Whether a proposition $p$ is in $pp$ is a matter of necessity, and from this, we can show that $\forall p (p \prec pp \to p)$ is a world proposition: it is possible since it is actually true, and for every proposition $q$, either $q$ is true, in which case $\forall p (p \prec pp \to p)$ entails $q$, or $\lnot q$ is true, in which case $\forall p (p \prec pp \to p)$ entails $\lnot q$.
Formally speaking, $p \prec pp$ plays exactly the role of $\mathsf{A}p$ in Fine's argument: they both rigidify.
By the way pluralities are conceived, we agree that being a member of a plurality is a rigid matter.
However, this leads us to question what can be used to ``comprehend'' a plurality.
For the sake of argument, we admit that it is a matter of necessity what propositions there are and that pluralities of them come ``free of metaphysical charge''.
However, to comprehend a plurality of propositions, a boundary between propositions must be drawn, even if this boundary does not contribute at all to ontology.
Given the fundamentally nondeterministic view we are considering in this paper, there are always propositions whose truth values remain unsettled---even objective reality (``the world'' if the phrase does not carry the connotation of totality and completion) itself must wait and see, and wait and see \emph{ad infinitum}.
Based on this, we contend that the phrase `the true propositions' cannot be used to comprehend a plurality of propositions.

In Section 8.6 of \citealt{fritzFoundationsModalityPropositions2023}, it is shown that the principle of plural comprehension for `the true propositions' is indeed false in an atomless Boolean algebra.
In the following, we slightly generalize his results in the setting of possibility semantics and give a characterization of when a predicate of propositions can be used in plural comprehension.
The characterization shows that comprehension is successful at a possibility precisely when every refinement has a further refinement at which, for every proposition $p$, it is settled whether $p$ falls under the predicate used in comprehension.

The formal language we use extends $\lpiba$ with plural variables and quantifiers for them and replaces $\mathsf{A}$ with $O$, which stands for an arbitrary propositional operator. 
Type-theoretically, $O$ is a predicate of propositions.
\begin{definition}
    Let $\lppbo$ be the language generated by the following grammar:
    \begin{align*}
        \varphi ::= p \mid \lnot \varphi \mid (\varphi \land \varphi) \mid \Box \varphi \mid O\varphi \mid \varphi \prec pp \mid \forall p \varphi \mid \forall pp \varphi 
    \end{align*}
    for $p \in \PROP$ and $pp \in \PLUR$, where $\PLUR$ is a nonempty set of plural variables disjoint from $\PROP$.
\end{definition}
The principle of plural comprehension for $O$ is then
\begin{align*}
    \text{(PLRC)} \qquad \exists pp \forall p (p \prec pp \leftrightarrow O p).
\end{align*}
We largely follow the semantics given by \citet[Section 8.6]{fritzFoundationsModalityPropositions2023}, translating to the setting of possibility semantics.
In particular, plural variables are interpreted directly as sets of regular opens.
The extra operator $O$ is interpreted as a propositional operator without any constraints.
\begin{definition}
    A \textit{possibility frame expansion} is a triple $\mathcal{F} = (S, \sqsubseteq, g)$ where $(S, \sqsubseteq)$ is a possibility frame and $g$ is a function from $\mathsf{RO}(S, \sqsubseteq)$ to $\mathsf{RO}(S, \sqsubseteq)$.
    A \textit{plural valuation} on $\mathcal{F}$ is a function $\nu$ that assigns to each propositional variable $p$ an element of $\mathsf{RO}(S, \sqsubseteq)$ and to each plural variable $pp$ a set of elements of $\mathsf{RO}(S, \sqsubseteq)$.
    The semantics of $\lppbo$ on $\mathcal{F}$ under $\nu$ is given by:
    \begin{align*}
        \begin{array}{lll}
            \mathcal{F},x \Vdash_\nu p & \iff & x \in \nu(p) \\
            \mathcal{F},x \Vdash_\nu \varphi \prec pp & \iff & \tset{\varphi}^\nu \in \nu(pp) \\
            \mathcal{F},x \Vdash_\nu O\varphi & \iff & x \in g(\tset{\varphi}^\nu) \\
            \mathcal{F},x \Vdash_\nu \lnot\varphi & \iff & \forall x' \sqsubseteq x, \mathcal{F},x' \nVdash_\nu \varphi \\
            \mathcal{F},x \Vdash_\nu \varphi\land\psi & \iff & \mathcal{F},x \Vdash_\nu \varphi \text{ and } \mathcal{F},x \Vdash_\nu \psi \\
            \mathcal{F},x \Vdash_\nu \Box\varphi & \iff & \forall x' \in S, \mathcal{F},x' \Vdash_\nu \varphi \\
            \mathcal{F},x \Vdash_\nu \forall p \varphi & \iff & \forall \nu' \sim_p \nu, \mathcal{F},x \Vdash_{\nu'} \varphi \\
            \mathcal{F},x \Vdash_\nu \forall pp \varphi & \iff & \forall \nu' \sim_{pp} \nu, \mathcal{F},x \Vdash_{\nu'} \varphi  \\
        \end{array}
    \end{align*}
    where $\tset{\varphi}^\nu = \{x \in S \mid \mathcal{F},x \Vdash_\nu \varphi\}$, and $\nu' \sim_* \nu$ iff $\nu'(\dagger) = \nu(\dagger)$ for all $\dagger \in (\PROP \cup \PLUR) \setminus \{*\}$. 
\end{definition}
We now characterize when (PLRC) is settled as true at a possibility.
\begin{definition}
    Let $\mathcal{F} = (S, \sqsubseteq, g)$ be a possibility frame expansion.
    \begin{itemize}
        \item For any $x \in S$ and $X \subseteq S$, we say that \emph{$X$ is dense under $x$} if for any $y \sqsubseteq x$, there is some $z \in X$ such that $z \sqsubseteq y$.
        \item For any $x \in S$, we say that \emph{$g$ is settled at $x$} if for any $X \in \mathsf{RO}(S, \sqsubseteq)$, either $\dar x \subseteq g(X)$ or $\dar x \cap g(X) = \varnothing$, i.e., $x$ settles whether $g(X)$.
    \end{itemize}
\end{definition}
\begin{theorem}\label{PLRCThm}
    Let $\mathcal{F} = (S, \sqsubseteq, g)$ be a possibility frame expansion and $x \in S$.
    Then $\mathcal{F}, x \Vdash \text{(PLRC)}$ iff the set of possibilities at which $g$ is settled is dense under $x$.
\end{theorem}
\begin{proof}
    By unpacking the semantics of $\exists pp$, which abbreviates $\lnot\forall pp\lnot$, we have that $\mathcal{F}, x \Vdash \exists pp \varphi$ iff the set of $y$ for which there is a $\nu' \sim_{pp} \nu$ with $\mathcal{F}, y \Vdash_{\nu'} \varphi$ is dense under $x$.
    Now we show that $g$ is settled at $y$ iff there is a $\nu' \sim_{pp} \nu$ such that $\mathcal{F}, y \Vdash_{\nu'} \forall p (p \prec pp \leftrightarrow O p)$.
    But this essentially follows from unpacking the semantics of $\forall p (p \prec pp \leftrightarrow Op)$.
    Note that the semantics of the biconditional under possibility semantics quantifies over all refinements.
    So $\mathcal{F}, y \Vdash_{\nu'} \forall p (p \prec pp \leftrightarrow O p)$ iff 
    \begin{align*}
    \text{for every $X \in \mathsf{RO}(S, \sqsubseteq)$ and every $z \sqsubseteq y$, we have $X \in \nu'(pp)$ iff $z \in g(X)$.}
    \end{align*}
    Note that the condition `$X \in \nu'(pp)$' does not involve `$z$'.
    So this is so iff for every $X \in \mathsf{RO}(S, \sqsubseteq)$,
    \begin{align*}
    \text{if $X \in \nu'(pp)$ then $\dar y \subseteq g(X)$, and if $X \notin \nu'(pp)$ then $\dar y \cap g(X) = \varnothing$.}
    \end{align*}
    If this is true, then $g$ is settled at $y$.
    Conversely, if $g$ is settled at $y$, then we can define $\nu'(pp)$ to be the set of $X$ such that $\dar y \subseteq g(X)$, and the above becomes true.
\end{proof}
As a simple observation, note that if $x$ is a minimal element, then $g$ is settled at $x$ for any $g$, since in this case, $\dar x$ is a singleton and trivially settles whether $g(X)$ for any $X$.
On the other hand, suppose $g$ is the identity function, which corresponds to $Op$ being simply $p$.
In this case, as soon as $x$ is not a minimal element, there is some proper refinement $y$ of $x$, and $g$ is not settled at $x$ since neither $\dar x \subseteq \dar y$ nor $\dar x \cap \dar y = \varnothing$.
\begin{corollary}
    A possibility $x$ settles $\exists pp \forall p (p \prec pp \leftrightarrow p)$ as true iff the set of minimal possibilities is dense under $x$.
\end{corollary}
An intuitive result is that plural comprehension is always successful when $g$ has only finitely many nontrivial values, which means that $g$ carries only finitary distinctions among propositions.
A special case of this is that there is a fixed finite number of propositions $X$ for which $g(X)$ is not $\varnothing$: plural comprehension among these finitely many \textit{ex ante} chosen propositions is always successful.
\begin{proposition}
    Let $\mathcal{F} = (S, \sqsubseteq, g)$ be a possibility frame expansion and suppose $g$ has only finitely many values other than $\varnothing$ and $S$.
    Then (PLRC) is settled as true at every possibility.
\end{proposition}
\begin{proof}
    Let $Y_1, \dots, Y_n$ list all the nontrivial values of $g$, i.e., all $Y \in \mathsf{RO}(S, \sqsubseteq)$ such that $Y = g(X)$ for some $X \in \mathsf{RO}(S, \sqsubseteq)$ and $Y \notin \{\varnothing, S\}$.
    It is enough, by the previous theorem, to show that for every $x \in S$, the possibilities at which $g$ is settled are dense under $x$.

    So fix $x \in S$, and let $y_0 \sqsubseteq x$.
    We construct a chain $y_n \sqsubseteq \cdots \sqsubseteq y_0$ such that each $Y_k$ is decided at $y_n$.
    Suppose $y_{k-1}$ is given.
    If $y_{k-1} \in Y_k$, let $y_k = y_{k-1}$.
    Otherwise, since $Y_k$ is regular open and $y_{k-1} \notin Y_k$, there is $y_k \sqsubseteq y_{k-1}$ such that $\dar y_k \cap Y_k = \varnothing$.
    In either case, either $\dar y_k \subseteq Y_k$ or $\dar y_k \cap Y_k = \varnothing$.
    Since each step is a refinement, decisions made at earlier steps are preserved.
    Hence, at $y_n$, every $Y_k$ is decided.

    For every $X \in \mathsf{RO}(S, \sqsubseteq)$, $g(X)$ is one of the $Y_k$, $\varnothing$, or $S$, and hence is decided at $y_n$.
    Therefore $g$ is settled at $y_n$.
    As $y_0 \sqsubseteq x$ was arbitrary, possibilities at which $g$ is settled are dense under $x$.
    By the theorem, $\mathcal{F}, x \Vdash \text{(PLRC)}$.
    Since $x$ was arbitrary, (PLRC) is settled as true at every possibility.
\end{proof}
We can also apply this characterization to possibility frames with actuality.
\begin{proposition}
    Let $\mathcal{F} = (S, \sqsubseteq, f)$ be a possibility frame with actuality and $x \in S$.
    Define the propositional operator $g$ corresponding to $f$ by $g(X) = \{y \in S \mid f(y) \in X\}$.
    Then $g$ is settled at $x$ iff $f(x)$ is a minimal possibility.
    Thus, (PLRC) is settled as true at $x$ iff the set of $y$ such that $f(y)$ is minimal is dense under $x$.
\end{proposition}
\begin{proof}
    First, assume $g$ is settled at $x$.
    Suppose for contradiction that $f(x)$ is not minimal, and pick $a \sqsubseteq f(x)$ with $a \not= f(x)$.
    Let $X = \dar a$, which is regular open.
    By clause \ref{PFA-alt2} of the definition of possibility frames with actuality (Definition~\ref{PFA-alt}), there is $x' \sqsubseteq x$ such that $f(x') \sqsubseteq a$, so $x' \in g(X)$.
    Hence $\dar x \cap g(X) \not= \varnothing$.
    But $x \notin g(X)$, since $f(x) \not\sqsubseteq a$.
    So $\dar x \not\subseteq g(X)$.
    Therefore $g(X)$ is not decided at $x$, contradicting that $g$ is settled at $x$.
    So $f(x)$ is minimal.

    Conversely, assume $f(x)$ is minimal.
    Take any $X \in \mathsf{RO}(S, \sqsubseteq)$ and any $u \sqsubseteq x$.
    By monotonicity of $f$, we have $f(u) \sqsubseteq f(x)$.
    Since $f(x)$ is minimal, $f(u)=f(x)$.
    Hence
    \[
        u \in g(X) \iff f(u) \in X \iff f(x) \in X.
    \]
    So either every $u \sqsubseteq x$ is in $g(X)$, or no such $u$ is in $g(X)$.
    Equivalently, either $\dar x \subseteq g(X)$ or $\dar x \cap g(X)=\varnothing$.
    Thus $g$ is settled at $x$.

    The final claim follows immediately from Theorem \ref{PLRCThm}.
\end{proof}

Thus, plural comprehension may hold at some possibilities but not at others, which blocks Fritz's argument for worlds. However, it is worth mentioning that our semantics above validates the following variant of the FTWT:
\begin{align*}
    \forall p (\Diamond p \to \exists pp (p \prec pp \land MCS(pp))),
\end{align*}
where $MCS(pp)$ (for `maximally consistent set') abbreviates
\begin{align*}
    \forall p \forall q \bigl(((p \prec pp) \land (q \prec pp)) \to ((p \land q) \prec pp)\bigr) \land \forall p \bigl((p \prec pp) \leftrightarrow \lnot (\lnot p \prec pp)\bigr) \land \forall p (p \prec pp \to \Diamond p).
\end{align*}
On the other hand, there is no guarantee that $MCS(pp) \to \Diamond\forall p (p \prec pp \to p)$ is true. That is, there is no guarantee that there is a single possibility where all members of the maximally consistent set are~true.

\section{Denial of non-actual worlds}\label{DenyNonactualWorlds}

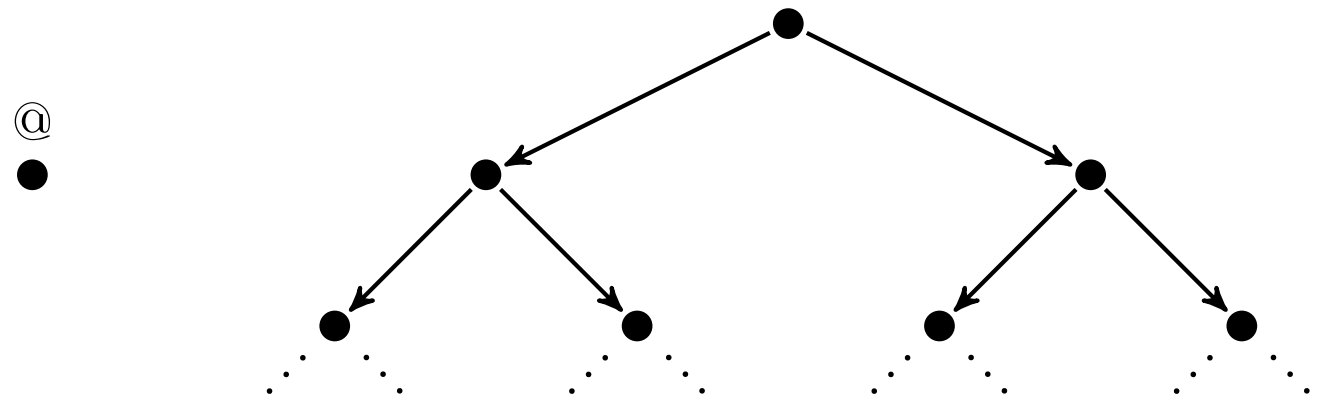
\begin{figure}[ht]
\begin{center}
\begin{tikzpicture}[->,>=stealth',shorten >=1pt,shorten <=1pt, auto,node
distance=2cm,thick,every loop/.style={<-,shorten <=1pt}]
\tikzstyle{every state}=[fill=gray!20,draw=none,text=black]
\node[circle,draw=black!100,fill=black!100, label=above:$@$,inner sep=0pt,minimum size=.175cm] (@) at (-5,-1) {{}};
\node[circle,draw=black!100,fill=black!100, label=right:,inner sep=0pt,minimum size=.175cm] (0) at (0,0) {{}};
\node[circle,draw=black!100,fill=black!100, label=right:,inner sep=0pt,minimum size=.175cm] (00) at (-2,-1) {{}};
\node[circle,draw=black!100,fill=black!100, label=right:,inner sep=0pt,minimum size=.175cm] (01) at (2,-1) {{}};
\node[circle,draw=black!100,fill=black!100, label=right:,inner sep=0pt,minimum size=.175cm] (000) at (-3,-2) {{}};
\node[circle,draw=black!100,fill=black!100, label=right:,inner sep=0pt,minimum size=.175cm] (001) at (-1,-2) {{}};
\node[circle,draw=black!100,fill=black!100, label=right:,inner sep=0pt,minimum size=.175cm] (010) at (1,-2) {{}};
\node[circle,draw=black!100,fill=black!100, label=right:,inner sep=0pt,minimum size=.175cm] (011) at (3,-2) {{}};
\path (0) edge[->] node {{}} (00);
\path (0) edge[->] node {{}} (01);
\path (00) edge[->] node {{}} (000);
\path (00) edge[->] node {{}} (001);
\path (01) edge[->] node {{}} (010);
\path (01) edge[->] node {{}} (011);

\node at (-3.3,-2.3) {{$ \rotatebox{45}{\dots}$}};
\node at (-2.66,-2.34) {{$ \rotatebox{-45}{\dots}$}};

\node at (-1.3,-2.3) {{$ \rotatebox{45}{\dots}$}};
\node at (-0.66,-2.34) {{$ \rotatebox{-45}{\dots}$}};

\node at (3.34,-2.34) {{$ \rotatebox{-45}{\dots}$}};
\node at (2.7,-2.3) {{$ \rotatebox{45}{\dots}$}};

\node at (1.34,-2.34) {{$ \rotatebox{-45}{\dots}$}};
\node at (0.7,-2.3) {{$ \rotatebox{45}{\dots}$}};

\end{tikzpicture}
\end{center}
\caption{A possibility frame with actuality in which $@$ is the only fully determinate possibility.}\label{DUframe}
\end{figure}

Let us now suppose that we do not question the punctiformity of the actual world, as we did in the previous section. Still, there is a dubious step in Fine's argument in the move from $\mathsf{A}\exists q(q\wedge W(q))$ to $\Box\exists q (q\wedge W(q))$. After all, it may be that the only world is the actual world, whereas no non-actual possibility is fully determinate. Compare the following description from \citealt{Adams1974}:
\begin{quote} According to Charles Hartshorne, the actuality of the actual world consists precisely in its complete determinateness, and there are strictly speaking, no other possible worlds but only other possible kinds of world. The admission `that a possible world is as definite and complex as the corresponding actual one\dots reduces the distinction between possible and actual to nullity\dots. [D]efiniteness is ``the soul of actuality.'' Were possibility equally definite it would be redundant to actualize it' ([4]:~189f). (p.~212)
\end{quote}
In a similar spirit, consider the possibility frame with actuality in Figure \ref{DUframe} consisting of the disjoint union of a single point $@$ and the full infinite binary tree, where $f(x)=@$ for all possibilities $x$. In this frame,  $\exists q(q\wedge W(q))$ is true at $@$, so $\mathsf{A}\exists q(q\wedge W(q))$ is true everywhere. However, $\exists q(q\wedge W(q))$ is not true at any $x\neq @$, since every such possibility can be further refined. Thus, $\Box \exists q(q\wedge W(q))$ is not true at any possibility. As a result, the frame invalidates the $\mathsf{A}$-to-$\Box$ rule, blocking Fine's argument at step~\ref{AtoBox}.

We can in fact axiomatize the logic of such possibility frames.
\begin{definition}
    A \textit{possibility frame with atomic actuality} is a possibility frame with actuality $(S, \sqsubseteq, f)$ such that there is an $@ \in S$ with $f(s) = @$ for all $s \in S$.
\end{definition}
While this definition does not say that $@$ must be a minimal possibility without proper refinements, it in fact must be.
When verifying the validity of (SR) in Proposition \ref{prop:sfivepia-soundness}, we showed that the set of reflexive possibilities has persistence.
If $x \sqsubseteq @$, then $f(x) = x$, and thus $x = f(x) = @$.
Syntactically, this fact is shown by the first part of Fine's argument: the extra condition corresponds to the validity of $\mathsf{A}p \to \Box\mathsf{A}p$, and the worldliness of $\textsf{@}:=\forall p (\mathsf{A}p \to p)$ follows.
\begin{table}[h]
    \begin{center}
    \begin{tabular}{cl}
        \hline
        \multicolumn{2}{l}{\textbf{Logic $\mathsf{S5}\Pi$ for $\Box$}} \\
        & All instances of tautologies \\
        & $\mathsf{S5}$ axiom schemas for $\Box$ \\
        (MP) & From $\varphi$ and $\varphi \to \psi$ derive $\psi$ \\
        (NEC) & From $\varphi$ derive $\Box\varphi$ \\
        (INS) & $\forall p \varphi \to \varphi[\psi/p]$ when $\psi$ is free for $p$ in $\varphi$ \\
        (UG) & From $\varphi \to \psi$ derive $\varphi \to \forall p \psi$ if $p \not\in \free(\varphi)$ \\ \\
        \multicolumn{2}{l}{\textbf{Axioms for $\mathsf{A}$}} \\
        & $\mathsf{K}$ axiom schema for $\mathsf{A}$ \\
        (BA) & $\Box \varphi \to \mathsf{A} \varphi$ \\
        (NA) & $\mathsf{A}\lnot\varphi \leftrightarrow \lnot\mathsf{A} \varphi$ \\
        (SR) & $\mathsf{A}(\mathsf{A}p \to p)$ \\
        (BCA) & $\forall p \mathsf{A}\varphi \to \mathsf{A}\forall p \varphi$ \\
        (RA) & $\mathsf{A}\varphi \to \Box\mathsf{A}\varphi$ \\
        \hline
    \end{tabular}
    \end{center}
    \caption{System $\LOGRA$}
    \label{table:LOGRA}
\end{table}
\begin{theorem}
    The logic of possibility frames with atomic actuality in $\lpiba$ is axiomatized by the system $\LOGRA$ defined in Table \ref{table:LOGRA}.
\end{theorem}
A sketch of the proof of this theorem is given in Appendix \ref{sec:LOGRA-axiomatization}.
In the following, we note that there are several equivalent ways to axiomatize the logic of possibility frames with atomic actuality.
\begin{proposition}
    Let $\mathsf{LOGA1}$ be the system obtained by removing (RA) in $\LOGRA$.
    Then (RA) and the following (ATA) are inter-derivable in $\mathsf{LOGA1}$:
    \begin{align*}
        & \textsf{@}:= \forall p (\mathsf{A}p \to p) \\
        \text{(ATA)}\quad & \forall p (\Box(\textsf{@} \to p) \lor \Box(\textsf{@} \to \lnot p)).
    \end{align*}
\end{proposition}
\begin{proof}
    The first part of Fine's argument derives (ATA) from (RA).
    For the other direction, from (SR) and (BCA) we derive $\mathsf{A}\textsf{@}$, which with $\mathsf{A}\varphi$ gives us $\mathsf{A}(\textsf{@} \land \varphi)$ and thus $\Diamond(\textsf{@} \land \varphi)$.
    Then we derive $\Box(\textsf{@} \to \varphi)$ by (ATA) and hence $\Box\Box(\textsf{@} \to \varphi)$, so $\mathsf{A}\varphi \to \Box\Box(\textsf{@} \to \varphi)$ is derivable. On the other hand, from $\lnot\mathsf{A}\varphi$ we obtain $\mathsf{A}\lnot\varphi$, and then by the above proof, $\Box(\textsf{@} \to \lnot\varphi)$, which yields $\lnot\Box(\textsf{@} \to \varphi)$ using $\Diamond\textsf{@}$; contraposing, this gives us $\Box(\textsf{@} \to \varphi) \to \mathsf{A}\varphi$ and hence $\Box(\Box(\textsf{@}\to\varphi) \to \mathsf{A}\varphi)$. Thus, we can derive $\mathsf{A}\varphi \to \Box\Box(\textsf{@} \to \varphi)$ and $\Box(\Box(\textsf{@}\to\varphi) \to \mathsf{A}\varphi)$.
    By normal modal reasoning with $\Box$, we obtain $\mathsf{A}\varphi \to \Box\mathsf{A}\varphi$.
\end{proof}
\begin{proposition}\label{prop:BC-RAforall-equivalent}
    Let $\mathsf{LOGA2}$ be the system obtained by removing (BCA) from $\LOGRA$ and possibly replacing (RA) with (ATA).
    Then (BCA) and the axiom $\mathsf{A}\textsf{@}$, which we call (SR$\forall$), are inter-derivable in $\mathsf{LOGA2}$.
\end{proposition}
\begin{proof}
    Deriving (SR$\forall$) from (BCA) is trivial: simply universalize (SR) and apply (BCA).
    So suppose (SR$\forall$), i.e., $\mathsf{A}\textsf{@}$.
    Note first that if we can derive $(*)$ $\mathsf{A}\varphi \leftrightarrow \Box(\textsf{@} \to \varphi)$, then we can derive (BCA): $\forall p\mathsf{A}\varphi$ would be equivalent to $\forall p \Box(\textsf{@} \to \varphi)$, and we can use Barcan for $\Box$, which is derivable in $\mathsf{S5}\Pi$, to obtain $\Box\forall p (\textsf{@} \to \varphi)$.
    Since $\textsf{@}$ has no free variables, we have $\Box(\textsf{@} \to  \forall p\varphi)$, which is then equivalent to $\mathsf{A}\forall p \varphi$.
    The right-to-left direction of $(*)$ is also easy: suppose $\Box(\textsf{@} \to \varphi)$.
    Then $\mathsf{A}(\textsf{@} \to \varphi)$ by (BA), and since we have $\mathsf{A}\textsf{@}$, $\mathsf{A}\varphi$ follows by the normality of $\mathsf{A}$.
    Now we focus on the other direction of $(*)$.
    \begin{itemize}
        \item Suppose we have (RA) in $\mathsf{LOGA2}$.
        Note that $\mathsf{A}\varphi \to (\textsf{@} \to \varphi)$ by instantiation with $\varphi$.
        This is a theorem, so $\Box\mathsf{A}\varphi \to \Box(\textsf{@} \to \varphi)$.
        But (RA) precisely says that $\mathsf{A}\varphi \to \Box\mathsf{A}\varphi$.
        So we have $\mathsf{A}\varphi \to \Box(\textsf{@}\to\varphi)$.
        \item Suppose we have (ATA) in $\mathsf{LOGA2}$.
        We can then repeat the reasoning in the previous proposition: if $\mathsf{A}\varphi$, then $\mathsf{A}(\textsf{@} \land \varphi)$ since $\mathsf{A}\textsf{@}$, which implies $\Diamond(\textsf{@} \land \varphi)$ by (BA) and then $\Box(\textsf{@} \to \varphi)$ by (ATA).\qedhere
    \end{itemize}
\end{proof}
The above two propositions show that when axiomatizing possibility frames with atomic actuality, (ATA) and (RA) are interchangeable, and (SR)$+$(BCA) and (SR$\forall$) are also interchangeable.

\section{Propositional contingentism}\label{PropContingent}

Let us now consider an even more concessive position: perhaps, however history had gone differently, e.g., so as to make $r$ true, there \textit{would have existed} a true world proposition, expressible using `actually', that entails~$r$. Even with this concession, however, it need not follow that \textit{there does exist} a possible world proposition that entails $r$. For if \textit{propositional contingentism} (see, e.g., \citealt{Fritz2016}) is correct, then we cannot accept the Barcan principle $\Diamond \exists r\varphi\to \exists r\Diamond\varphi$ for propositional quantifiers.

In the following, we present a model theory for propositional contingentism and show how it separates `if possibly $p$, then there is a world proposition entailing $p$' from `if possibly $p$, then there could have been a world proposition entailing $p$'.
While there can be many ways to do this, part of our goal is to see how propositional contingentism can be uniquely defined from a possibility frame in a canonical way.
An alternative approach to invalidate the reasoning step from `there could have been a proposition' to `there is a proposition' could be based on the coherent equivalence systems in \citealt{Fritz2016}; but there are many ways to satisfy the coherence requirements on a given set of possible worlds.
The generation view formalized in \citealt{fritz2016higher} is closer to our ideal, but it still assumes much more structure than we wish to assume here.

Starting with a possibility frame, we assume that for each maximal chain of possibilities, had all the possibilities in the chain obtained, there would have existed a world extending the chain. Worlds should of course decide the truth value of all propositions consistently, so they should induce ultrafilters of the Boolean algebra of regular opens of the original possibility frame.
It seems gratuitous to introduce more worlds than required by these two ideas.
Thus, we have the following definition where we use ``implied ultrafilters'' to represent the worlds that could have existed.
The definition also includes a collection of those sets of ``virtual worlds'' that correspond to propositions in the original possibility frame.
\begin{definition}\label{def:virtual-world-frame}
    Let $\mathcal{F} = (S, \sqsubseteq)$ be a possibility frame. Define $\VW(\mathcal{F}) = (U, \cp)$ as follows:
    \begin{itemize}
        \item We say that an ultrafilter $u$ of the Boolean algebra $\mathsf{RO}(\mathcal{F})$ of regular open sets of $\mathcal{F}$ is \emph{implied by $\mathcal{F}$} if there is a maximal chain $C$ of $\mathcal{F}$ such that for every $c \in C$, $\dar c$ is in $u$.
        \item $U$ is the set of ultrafilters of $\mathsf{RO}(\mathcal{F})$ that are implied by $\mathcal{F}$.
        \item $\cp = \{\widehat{X} \mid X \in \mathsf{RO}(\mathcal{F})\}$ where $\widehat{X} = \{u \in U \mid X \in u\}$.
    \end{itemize}
\end{definition}
Before we define propositional contingentism for $\VW(\mathcal{F})$, note that $\VW(\mathcal{F})$ is a field of sets, and the Boolean lattice structure of $\mathsf{RO}(\mathcal{F})$ is isomorphic to that of $\cp$.
\begin{definition}
    A \emph{field of sets} is a pair $(U, \cp)$ where $U$ is a nonempty set, $\varnothing\neq\cp \subseteq \wp(U)$, and $\cp$ is closed under the Boolean operations: if $X \in \cp$, then $U \setminus X \in \cp$, and if $X, Y \in \cp$, then $X \cap Y \in \cp$.
\end{definition}
\begin{proposition}
    For any possibility frame $(S, \sqsubseteq)$, $(U, \cp) = \VW(S, \sqsubseteq)$ is a field of sets, and $(\cp, \subseteq)$ is isomorphic to $(\mathsf{RO}(S, \sqsubseteq), \subseteq)$ under $\widehat{\,\cdot\,}$.
\end{proposition}
\begin{proof}
    Let $\mathsf{RO} = \mathsf{RO}(S, \sqsubseteq)$.
    For any $X, Y \in \mathsf{RO}$, trivially, $\widehat{X} \cap \widehat{Y} = \widehat{X \cap Y}$ using the properties of ultrafilters. Also, for any $X \in \mathsf{RO}$, let $\lnot X$ be the largest open of $(S, \sqsubseteq)$ disjoint from $X$, and it is well known that $X$ and $\lnot X$ are complements of each other in the Boolean lattice $(\mathsf{RO}, \subseteq)$. Thus every $u \in U$ contains exactly one of $X$ and $\lnot X$, and thus $\widehat{X} = U \setminus \widehat{\lnot X}$. So $(U, \cp)$ is a field of sets.

    For the isomorphism, the direction from $X \subseteq Y$ to $\widehat{X} \subseteq \widehat{Y}$ is trivial. For the other direction, assume that $X, Y \in \mathsf{RO}$ and $X \not\subseteq Y$. Then take $x \in X \setminus Y$ and $x' \sqsubseteq x$ such that $x' \in \lnot Y$. Extend $\{x, x'\}$ to a maximal chain $C$, and extend $\{\dar c \mid c \in C\}$ to an ultrafilter $u$. This $u$ is clearly in $U$ and contains $X$ and $\lnot Y$, so it does not contain $Y$. Hence $u \in \widehat{X} \setminus \widehat{Y}$ and $\widehat{X}\not\subseteq\widehat{Y}$.
\end{proof}
We define fields of sets in general since our semantics for $\lpiba$ with propositional contingentism works for all of them, and much of our technical work in Appendix~\ref{sec:p-c-completeness} is to show when $\lpiba$ cannot distinguish fields of sets generated by possibility frames using $\VW$ from fields of sets not generated in that way.
Instead of defining $\VW(S, \sqsubseteq)$ as a field of sets, an alternative is to define it as a new possibility frame with a distinguished set of regular opens (a so-called general possibility frame) by adding worlds below those maximal chains without a minimal possibility and then distinguishing the regular opens of this new possibility frame that correspond to the regular opens of the old possibility frame.
This approach is equivalent to the field-of-sets approach, only notationally much more cumbersome.

It is useful to show that the field of sets generated from a possibility frame by $\VW$ is \emph{differentiated}.
\begin{definition}
    We call a field of sets $(U, \cp)$ \emph{differentiated} if for any $u \not= u' \in U$, there is $P \in \cp$ such that $u \in P$ while $u' \not\in P$.
    Equivalently, for every $u \in U$, $\{u\} = \bigcap\{P \in \cp \mid u \in P\}$.
\end{definition}
\begin{lemma}
    For every possibility frame $(S, \sqsubseteq)$, $\VW(S, \sqsubseteq)$ is differentiated.
\end{lemma}
\begin{proof}
    Let $(U, \cp) = \VW(S, \sqsubseteq)$.
    For any $u \not= u' \in U$, since they are ultrafilters on $\mathsf{RO}(S, \sqsubseteq)$, there is $X \in \mathsf{RO}(S, \sqsubseteq)$ such that $X \in u$ and $X \not\in u'$.
    Then $\widehat{X} \in \cp$, $u \in \widehat{X}$ and $u' \not\in \widehat{X}$.
\end{proof}
\begin{remark}
    If $(U, \cp)$ is differentiated, then every two disjoint finite subsets of $U$ can be separated by a $P \in \cp$, by repeated use of differentiation.
    Thus, one can separate a $u \in U$ from finitely many other worlds by one $P \in \cp$.
    However, this does not mean that $u$ can be separated from all other worlds by one $P \in \cp$.
\end{remark}

Let us now give three examples, which are also useful for the completeness proof of the logic to be proposed.
\begin{example}\label{ex:kappa-antichain}
    Consider the possibility frame $\mathbf{D}_\kappa = (\kappa, \mathrm{Id})$ where $\kappa$ is a non-zero cardinal and $\mathrm{Id}$ is the identity relation on $\kappa$.
    This is essentially a set of worlds, and every set of worlds is a regular open.
    Note that the maximal chains of $\mathbf{D}_\kappa$ are just the worlds themselves.
    Thus, the implied ultrafilters are just those generated by the worlds.
    So, in the end, $\VW(\mathbf{D}_\kappa)$ is isomorphic to $(\kappa, \wp(\kappa))$.
    This is intuitive since we clearly do not see an opportunity to add more worlds.
\end{example}
\begin{example}\label{ex:beth-comb}
    Consider the ``Beth comb'' $\mathbf{B} = (\mathbb{N} \times \{0, 1\}, \sqsubseteq)$ shown in Figure~\ref{BC}, where $(i, j) \sqsubseteq (i', j')$ iff (i) $i = i'$ and $j \ge j'$ or (ii) $i \ge i'$ and $j' = 0$.
    The possibilities $(i, 1)$ on the ``teeth'' are worlds, while the ``spine'' $(0, 0) \sqsupseteq (1, 0) \sqsupseteq \cdots$ forms the only maximal chain without a minimal possibility.

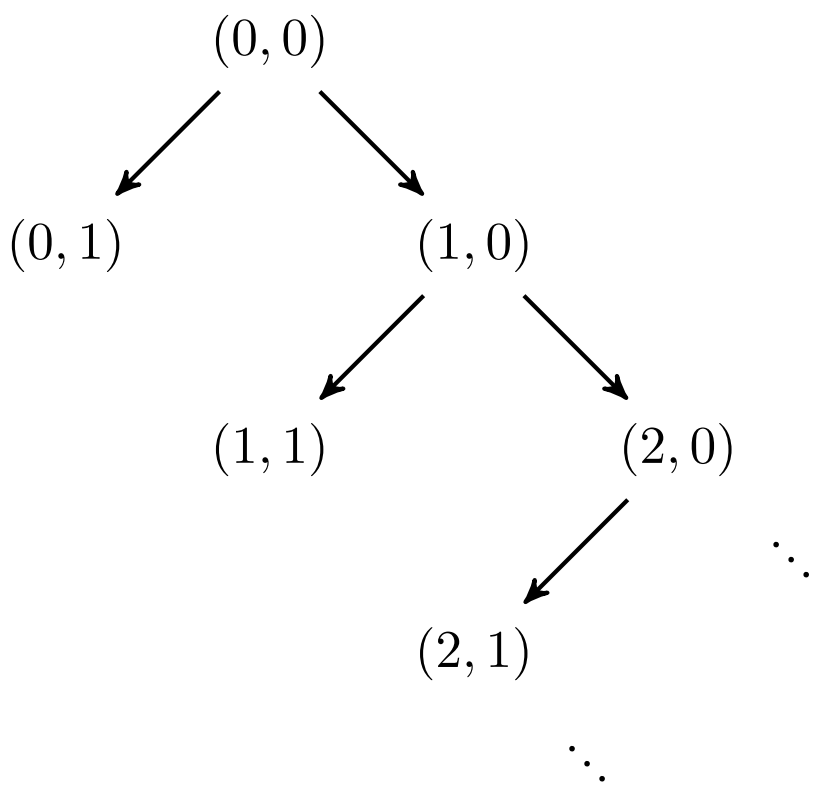
\begin{figure}[ht]
\begin{center}
\begin{tikzpicture}[-,>=stealth',shorten >=1pt,shorten <=1pt, auto,node
distance=2cm,thick,every loop/.style={<-,shorten <=1pt}, scale=.9]
\tikzstyle{every state}=[fill=gray!20,draw=none,text=black]

\node (x_0) at (0,0) {{$(0,0)$}};
\node (w_0) at (-1.5,-1.5) {{$(0,1)$}};
\node (x_1) at (1.5,-1.5) {{$(1,0)$}};
\node (w_1) at (0,-3) {{$(1,1)$}};
\node (x_2) at (3,-3) {{$(2,0)$}};
\node (w_2) at (1.5,-4.5) {{$(2,1)$}};

\node (dots) at (3.75,-3.75) {{\rotatebox[origin=c]{45}{$\boldsymbol{\vdots}$}}};

\node (dots) at (2.25,-5.25) {{\rotatebox[origin=c]{45}{$\boldsymbol{\vdots}$}}};

\path (x_0) edge[->] node {{}} (w_0);
\path (x_0) edge[->] node {{}} (x_1);
\path (x_1) edge[->] node {{}} (w_1);
\path (x_1) edge[->] node {{}} (x_2);
\path (x_2) edge[->] node {{}} (w_2);
\end{tikzpicture}
\end{center}
\caption{The Beth comb}\label{BC}
\end{figure}

    The regular opens of $\mathbf{B}$ are in one-to-one correspondence with subsets of the teeth, with the only caveat that if a regular open includes a tail of the teeth starting from $(i, 1)$, then it must also include the corresponding spine starting from $(i, 0)$.
    All ultrafilters of $\RO(\mathbf{B})$ are implied, either using a tooth or the spine.
    The non-principal ultrafilters extend every $\dar (i, 0)$, while the principal ultrafilters extend some $\dar (i, 1)$.
    Let $(U, \cp) = \VW(\mathbf{B})$, with $A$ the set of principal ultrafilters.
    Then $A = \{u \in U \mid \{u\} \in \cp\}$.
    However, $A$ itself is not in $\cp$.
    In fact, the only $X \in \cp$ with $A \subseteq X$ is $U$ itself: 
    $X$ must come from a regular open $Y$ of $\mathbf{B}$, and if $A \subseteq X$, then $Y$ must include all of the teeth and hence  also the whole spine, and thus $X = U$.
    $(U, \cp)$ as a Stone space is (isomorphic to) the well-known Stone-\^Cech compactification of $\mathbb{N}$ as a discrete space.
\end{example}
\begin{example}\label{ex:tree}
    Consider the full binary tree $\mathbf{T} = (2^{< \omega}, \sqsubseteq)$ where $2^{< \omega}$ is the set of all finite binary strings and $s \sqsubseteq t$ iff $s$ extends $t$ (possibly trivially).
    The regular opens $\RO(\mathbf{T})$ of $\mathbf{T}$ form a complete atomless Boolean algebra.
    In fact, it is the MacNeille completion of the free Boolean algebra on countably many generators.
    Every ultrafilter of $\RO(\mathbf{T})$ is implied by $\mathbf{T}$.
    To see this, suppose $u$ is an ultrafilter of $\RO(\mathbf{T})$.
    Then we construct a maximal chain $C$ as follows: start with the root $\epsilon$ of $\mathbf{T}$, and at each step, if $s \in C$ is already constructed, which means $\dar s \in u$, then since $u$ is an ultrafilter, either $\dar (s0)$ or $\dar (s1)$ is in $u$, and we add the corresponding successor to $C$.
    Since $\mathbf{T}$ has no minimal possibility, $\RO(\mathbf{T})$ has no atoms (minimally nonempty regular opens).
    This means that $(U, \cp) = \VW(\mathbf{T})$ is atomless in the sense that there are also no minimally nonempty sets in $\cp$.
    In particular, no singleton $\{u\}$ is in $\cp$. ($(U, \cp)$ is still differentiated, though.)
\end{example}

Now comes our proposal for propositional contingentism.
Given $(U, \cp) = \VW(S, \sqsubseteq)$ and $u \in U$, the singleton $\{u\}$ represents the true world proposition at $u$, and it should exist at $u$.
On the other hand, we regard $\{u\}$ as the only contribution of $u$'s obtaining to the expressive resources of $u$; all the other expressive resources $u$ can use are those that come from the original possibility frame, those in $\cp$.
One might believe in the possibility of a more drastic change of expressive resources, especially if one probes the internal structures and objects of the worlds.
However, our worlds $u$ are constructed from ultrafilters of $\mathsf{RO}(S, \sqsubseteq)$.
In a sense, $u$ is a `mere conglomeration' of some propositions of $\mathsf{RO}(S, \sqsubseteq)$.
It is thus plausible that all individuated and piecemeal expressive resources within $u$ have been represented by those propositions, and the only new resource that would have been available had $u$ obtained is the totality proposition $\{u\}$ (recall that $\{u\} = \bigcap\{P \in \cp \mid u \in P\}$).
Of course, the propositions that exist at a world $u$ should be closed under Boolean operations.
Thus, we introduce the following definition.
\begin{definition}
    Let $(U, \cp)$ be a field of sets. For any $u \in U$, define $\cp_{+u}$ as the smallest field of sets on $U$ that extends $\cp$ and contains $\{u\}$.
    We may call this the \emph{local domain} at $u$.
\end{definition}
\noindent In the following semantics, the local domain $\cp_{+u}$ is what the quantifiers range over when used at $u$.

If $\{u\}$ is already in $\cp$, then of course $\cp_{+u} = \cp$.
For the non-trivial case, the next lemma shows that it is obtained by adding or removing $u$ from sets in $\cp$.
This characterization is crucial for our axiomatization.
\begin{lemma}\label{lem:+u-char}
    Let $(U, \cp)$ be a field of sets and $u \in U$.
    \begin{align*}
    \cp_{+u} = \{X \cup \{u\}, X \setminus \{u\} \mid X \in \cp\} = \{X, X \triangle \{u\} \mid X \in \cp\},
    \end{align*}
    where $\triangle$ is the symmetric difference operation.
\end{lemma}

\begin{example}\label{ex:beth-comb-contingentism}
    Consider $(U, \cp) = \VW(\mathbf{B})$ from Example~\ref{ex:beth-comb}.
    As we have said, there is a discrete part $A$ of $U$ and a non-discrete part $U \setminus A$.
    In the discrete part, for any $u \in A$, $\cp_{+u}$ is the same as $\cp$ since $\{u\} \in \cp$.
    In the non-discrete part, $\cp_{+u}$ properly adds $\{u\}$ to $\cp$, thus allowing it to separate itself from all other worlds by a single proposition.
    However, $\cp_{+u}$ does not make any other world discrete.
    For any $v \in U \setminus A$ such that $v \not= u$, $\{v\} \not\in \cp_{+u}$.
    To see this, observe that for any $X \in \cp$ such that $X \setminus A$ is non-empty, $X \setminus A$ must be infinite: let $X = \widehat{Y}$ for $Y \in \RO(\mathbf{B})$; then $Y$ must contain infinitely many teeth as there is a non-principal ultrafilter containing $Y$, and then $Y$ includes infinitely many disjoint infinite sets of teeth, each extending to a non-principal ultrafilter, since every infinite set of teeth intersects every regular open $\dar s$ for $s$ on the spine.
    Then $(X \cup \{u\}) \setminus A$ and $(X \setminus \{u\}) \setminus A$ are also infinite and thus cannot be singletons.
    Thus, $\cp_{+u}$ can at best single $u$ out from a gunky part of $U$.
\end{example}
\begin{example}\label{ex:tree-contingentism}
    Consider $(U, \cp) = \VW(\mathbf{T})$ from Example~\ref{ex:tree}.
    Since $\cp$ is atomless, for any $u \in U$, $\cp_{+u}$ properly adds $\{u\}$ to $\cp$.
    Moreover, $\{u\}$ is the only singleton in $\cp_{+u}$.
    To see this, note that atomlessness means that all nonempty $X \in \cp$ are infinite.
    If $v \not= u$ and $\{v\} \in \cp_{+u}$, then, by our characterization of $\cp_{+u}$ in Lemma~\ref{lem:+u-char}, either $\{v\} \in \cp$ or $\{v, u\} \in \cp$, which is impossible since both are nonempty and finite.
\end{example}

It is now time to introduce the semantics based on $(U, \cp)$ and the operation $\cp_{+u}$ (for the semantics of $\mathsf{A}$, cf.~\citealt{Crossley1977} and \citealt{Davies1980}).

\begin{definition}
    We interpret $\lpiba$ on fields of sets as follows.
    Given a field of sets $(U, \cp)$, a \emph{valuation} for $(U, \cp)$ is a function $\sigma$ from $\PROP$ to $\wp(U)$.
    Then the truth of a formula $\varphi \in \lpiba$ on $(U, \cp)$ at world $u$ relative to valuation $\sigma$ with $@ \in U$ being the actual world is defined as follows:
    \begin{align*}
        \begin{array}{lll}
        (U, \cp), @, u, \sigma \vDash p &\iff& u \in \sigma(p) \\
        (U, \cp), @, u, \sigma \vDash \lnot\varphi &\iff& (U, \cp), @, u, \sigma \nvDash \varphi \\
        (U, \cp), @, u, \sigma \vDash \varphi \land \psi &\iff& (U, \cp), @, u, \sigma \vDash \varphi \text{ and } (U, \cp), @, u, \sigma \vDash \psi \\
        (U, \cp), @, u, \sigma \vDash \forall p\varphi &\iff& \forall \sigma' \sim_p \sigma, \text{ if } \sigma'(p) \in \cp_{+u}, \text{ then } (U, \cp), @, u, \sigma' \vDash \varphi \\
        (U, \cp), @, u, \sigma \vDash \Box\varphi &\iff& \forall v \in U, (U, \cp), @, v, \sigma \vDash \varphi \\
        (U, \cp), @, u, \sigma \vDash \mathsf{A}\varphi &\iff& (U, \cp), @, @, \sigma \vDash \varphi.
        \end{array}
    \end{align*}
    Let $\tset{\varphi}^{(U, \cp), @, \sigma} := \{u \in U \mid (U, \cp), @, u, \sigma \vDash \varphi\}$.
    Superscripts will be omitted when they are not needed or are clear from context.

    For validity, we restrict valuations to those that map $\PROP$ to the \emph{outer domain} $\bigcup_{u \in U}\cp_{+u}$. Thus quantifiers range over local domains, whereas free variables may denote any proposition in the outer domain.
    A formula $\varphi$ is \emph{valid} on $(U, \cp)$ if for all $@, u \in U$, and all valuations $\sigma$ from $\PROP$ to $\bigcup_{u \in U}\cp_{+u}$, we have $(U, \cp), @, u, \sigma \vDash \varphi$.
    Satisfiability at $(U, \cp)$ is defined dually: there are $@, u \in U$, and a valuation $\sigma$ using only sets in the outer domain such that $(U, \cp), @, u, \sigma \vDash \varphi$.
    The formula $\varphi$ is valid (resp. satisfiable) on a possibility frame $(S, \sqsubseteq)$ \emph{under the semantics with propositional contingentism} if $\varphi$ is valid (resp. satisfiable) on $\VW(S, \sqsubseteq)$.
\end{definition}
\begin{remark}
    One might worry that our notions of validity and satisfiability for possibility frames are no longer about those possibility frames, since we have moved to fields of sets.
    This is mainly a notational issue.
    Let $(U, \cp) = \VW(S, \sqsubseteq)$.
    Since we have the isomorphism $\widehat{\,\cdot\,}$, we can identify every $s \in S$ with $\widehat{\dar s}$.
    Then $\mathcal{F}^+ := (\{\widehat{\dar s}\mid s\in S\}\cup \{\{u\} \mid u \in U\}, \subseteq)$ is, up to isomorphism, the possibility frame with missing worlds added.
    However, since this is a possibility frame with every possibility refined by a minimal one, and $\{\{u\} \mid u \in U\}$ is the set of minimal possibilities, doing possibility semantics based on this possibility frame is equivalent to doing the usual possible world semantics on $U$: $\RO(\mathcal{F}^+)$ is isomorphic to $\wp(U)$.
    To more strongly link truth on $(U, \cp)$ with truth on $(S, \sqsubseteq)$, we could say that a formula $\varphi$ is settled as true at $s \in S$ iff for every $u \in \widehat{\dar s}$, $\varphi$ is true at $u$.
\end{remark}
\begin{remark}
    The semantics does not assume that the actual world must come from a minimal possibility in the original frame; it could be an implied non-principal ultrafilter.
    We chose this mainly for the generality of the framework.
\end{remark}
According to the above semantics with propositional contingentism, we can now separate `if possibly $p$, then there is a world proposition entailing $p$' from `if possibly $p$, then there could have been a world proposition entailing $p$'.
\begin{proposition}\label{prop:pc-counterexample}
    Under the semantics with propositional contingentism, the formula \[\forall p (\Diamond p \to \Diamond \exists i (i\land W(i) \land \Box(i \to p)))\] is valid on the full binary tree $\mathbf{T}$, while the formula $\forall p (\Diamond p \to \exists i ( W(i) \land \Box(i \to p)))$ is not.
\end{proposition}
\begin{proof}
    Let $(U, \cp) = \VW(\mathbf{T})$.
    We will pay no attention to the actual world since the two formulas do not use~$\mathsf{A}$.
    Thus, we write $u, \sigma \vDash \varphi$ instead of the full $(U, \cp), @, u, \sigma \vDash \varphi$.

    Since $(U, \cp)$ is differentiated, for any $u\in U$, we have $u, \sigma \vDash i\wedge W(i)$ iff $\sigma(i)=\{u\}$.
    Then to see that \[u, \sigma \vDash \forall p (\Diamond p \to \Diamond \exists i (i\wedge W(i) \land \Box(i \to p))),\] take any $X \in \cp_{+u}$ that is nonempty, and pick $v \in X$. Then $\{v\} \in \cp_{+v}$ and $\{v\} \subseteq X$, so \[v, \sigma \vDash \exists i (i\wedge W(i) \land \Box(i \to p))\] using $\{v\}$ as the witness for $i$.
    This shows that $\Diamond \exists i (i\wedge W(i) \land \Box(i \to p))$ is true at $u$ whenever $\Diamond p$ is true at~$u$.

    On the other hand, by differentiation, take $u \in U$, a non-empty $X \in \cp$ such that $u \not\in X$, and a valuation $\sigma$ with $\sigma(p) = X$.
    Then $u, \sigma \nvDash \exists i( W(i) \land \Box(i \to p))$, since the only singleton in $\cp_{+u}$ is $\{u\}$, which is not a subset of $X$.
    But $u, \sigma \vDash \Diamond p$ since $X$ is non-empty.
    Thus, $\forall p (\Diamond p \to \exists i (W(i) \land \Box(i \to p)))$ is not valid on $(U, \cp)$.
\end{proof}
The binary tree is interesting in that it validates the principle `the only world proposition is the true one', since, as we have observed, the only singleton in $\cp_{+u}$ is $\{u\}$ for any $u \in U$.
\begin{proposition}
    The sentence $\exists i(i \land W(i) \land \forall j ((\Diamond j\wedge W(j)) \to \Box(i \leftrightarrow j)))$ is valid on $\mathbf{T}$ under the semantics with propositional contingentism.
\end{proposition}

To better understand the semantics, we now present an axiomatization of the validities according to this semantics.
To formulate the axioms, we need some abbreviations.
\begin{definition}
    Define the following abbreviations in $\lpiba$:
    \begin{center}
    \begin{tabular}{ll}
        $\varphi \setminus \psi$ & $\varphi \land \lnot \psi$ \\
        $(\varphi \approx \psi)$ & $\Box(\varphi \leftrightarrow \psi)$ \\
        $\mathsf{E}\varphi$ & $\exists p (p \approx \varphi)$ (where $p$ is fresh) \\
        $\forall^{\Box\mathsf{E}}p\varphi$ & $\forall p (\Box\mathsf{E}p \to \varphi)$ \\
        $\exists^{\Box\mathsf{E}}p\varphi$ & $\exists p (\Box\mathsf{E}p \land \varphi)$ \\
        $\mathsf{W}\varphi$ & $\Diamond\varphi \land \forall^{\Box\mathsf{E}} p \big(\Box(\varphi \to p) \lor \Box(\varphi \to \lnot p)\big)$ (where $p$ is fresh) \\
        $\mathsf{LUB}(\varphi, \psi)$ & $\Box(\psi \to \varphi) \land \forall^{\Box\mathsf{E}}p\big(\Box(\psi \to p) \to \Box(\varphi \to p)\big)$ (where $p$ is fresh) \\
        $\mathsf{UAT}$ & $\exists^{\Box\mathsf{E}}i(i \land \mathsf{W}i)$. \\
    \end{tabular}
    \end{center}
\end{definition}
The first abbreviation is only for convenience, but the others are more substantial.
To explain them, we compute their semantics.
The next two are fairly obvious: $(\varphi \approx \psi)$ means that $\tset{\varphi} = \tset{\psi}$, and $\mathsf{E}\varphi$ means that $\tset{\varphi}$ is in the local domain.
For the rest, we must explain what $\Box\mathsf{E}$ means.
Taken literally, $\Box\mathsf{E}p$ means that the valuation of $p$ is in the local domain at every world.
We use this as a proxy to quantify over $\cp$.
This is justified by the following lemma.
\begin{lemma}\label{lem:common-local-domain}
    Let $(U, \cp)$ be a differentiated field of sets. Then $\cp = \bigcap_{u \in U} \cp_{+u}$.
\end{lemma}
\begin{proof}
    For the non-trivial direction, let $X \in \bigcap_{u \in U} \cp_{+u}$.
    By the characterization of $\cp_{+u}$, for every $u \in U$, there is $Y_u \in \cp$ such that $X = Y_u$ or $X = Y_u \triangle \{u\}$.
    If $X = Y_u$ for some $u$, then we are done since $Y_u \in \cp$.
    Thus, suppose $X = Y_u \triangle \{u\}$ for every $u \in U$.
    Then $X\triangle \{u\} = Y_u \in \cp$ for every $u \in U$.
    Suppose $X$ contains two distinct $u, v$.
    Then $X = (X \triangle \{u\}) \cup (X \triangle \{v\})$ is in $\cp$ since $\cp$ is closed under unions.
    Hence we may suppose $X$ is a singleton (if $X$ is empty, then $X \in \cp$ too).
    Suppose $U \setminus X$ contains two distinct $u, v$.
    Then $X = (X \triangle \{u\}) \cap (X \triangle \{v\})$ is in $\cp$ since $\cp$ is closed under intersections.
    Hence we may suppose $U \setminus X$ is a singleton (again, if $X = U$, then $X \in \cp$).
    Then we can write $U = \{u, v\}$ with $X = \{u\}$.
    We assumed that $(U, \cp)$ is differentiated.
    So $X$ must be in $\cp$.
\end{proof}
\begin{remark}
    The above proof of course shows something stronger: the assumption of differentiation can be replaced by $|U| > 2$.
\end{remark}
Having clarified the meaning of $\Box\mathsf{E}$, the rest of the abbreviations are easy to understand:
\begin{itemize}
    \item $\forall^{\Box\mathsf{E}}$ and $\exists^{\Box\mathsf{E}}$ are universal and existential quantification in the domain $\cp$.\footnote{Quantification over the outer domain $\bigcup_{u \in U} \cp_{+u}$ can also be simulated, though not by $\forall p (\Diamond\mathsf{E}p \to \varphi)$. To do this, we have to fix the current world using a variable $i$ fresh for $\varphi$, go to other worlds to access only contingently existing propositions, and later go back to world $i$. Formally, $\exists i (i \land \mathsf{W}i \land \Box\forall p (\Box (i \to \varphi)))$ says that every proposition in the outer domain is such that $\varphi$. This idea is implicitly used in later proofs.}
    \item $\mathsf{W}\varphi$ means that the set $\tset{\varphi}$ of worlds where $\varphi$ is true is nonempty and for every $X \in \cp$, either $\tset{\varphi} \subseteq X$ or $\tset{\varphi} \subseteq U \setminus X$.
        Thus, intuitively, $\mathsf{W}\varphi$ means that $\varphi$ decides all propositions in $\cp$.
        This differs from $W(\varphi)$ defined at the beginning of the paper by restricting quantification to the common domain. On differentiated fields, however, both characterize singleton truth sets.
    \item $\LUB(\varphi, \psi)$ means that $\tset{\varphi}$ is a superset of $\tset{\psi}$, and for any $X \in \cp$, if $X$ is a superset of $\tset{\psi}$, then it is a superset of $\tset{\varphi}$.
        Intuitively, this says that $\tset{\varphi}$ is an upper bound of $\tset{\psi}$ that is below every upper bound of $\tset{\psi}$ in $\cp$.
        When $\tset{\varphi}$ is itself in $\cp$, it is the least upper bound of $\tset{\psi}$ in $\cp$.
    \item Recall that an atom of $\cp$ is a minimal nonempty set in $\cp$.
        When $\sigma(i) \in \cp$ and $\mathsf{W}i$ is true, $\sigma(i)$ is clearly an atom of $\cp$.
        Thus, $\mathsf{UAT}$ is true iff there is a true atom of $\cp$, and $\tset{\mathsf{UAT}}$ is the union of the atoms of $\cp$.
\end{itemize}

\begin{table}[ht]
    \begin{center}
    \begin{tabular}{cl}
        \hline
        \multicolumn{2}{l}{\textbf{Modal axioms and rules}} \\
        & All instances of tautologies \\
        & $\mathsf{S5}$ axiom schemas for $\Box$ \\
        & $\mathsf{K}$ axiom schema for $\mathsf{A}$ \\
        (BA) & $\Box \varphi \to \mathsf{A} \varphi$ \\
        (AB) & $\mathsf{A}\varphi \to \Box\mathsf{A}\varphi$ \\
        (NA) & $\mathsf{A}\lnot\varphi \leftrightarrow \lnot\mathsf{A} \varphi$ \\
        (SR$\forall$) & $\mathsf{A}\forall p (\mathsf{A}p \to p)$ \\
        (MP) & From $\varphi$ and $\varphi \to \psi$ derive $\psi$ \\
        (NEC) & From $\varphi$ derive $\Box\varphi$ \\
        \\
        \multicolumn{2}{l}{\textbf{Quantificational axioms and rules}} \\
        (FINS) & $\forall p \varphi \to (\mathsf{E}\psi \to \varphi[\psi/p])$ when $\psi$ is free for $p$ in $\varphi$ \\
        (FUG) & From $\varphi \to (\mathsf{E}p \to \psi)$ derive $\varphi \to \forall p \psi$ if $p$ does not occur free in $\varphi$ \\
        (NUG) & From $\varphi \to \Box\psi$ derive $\varphi \to \Box\forall p\psi$ if $p$ does not occur free in $\varphi$ \\
        \\
        \multicolumn{2}{l}{\textbf{Domain and world axioms}} \\
        (VPE) & $\Diamond\mathsf{E}p$ \\
        (DOMC) & $(\mathsf{E} \varphi \land \mathsf{E}\psi) \to (\mathsf{E} \lnot \varphi \land \mathsf{E}(\varphi \land \psi))$ \\
        (VW) & $\exists i (i \land \mathsf{W}i)$ \\
        (ATOM) & $\mathsf{W}\varphi \to (\Diamond(\varphi \land \psi) \leftrightarrow \Box(\varphi \to \psi))$ \\
        (PDOM) & $(i \land \mathsf{W}i) \to \forall p \exists^{\Box\mathsf{E}} q ((p \approx (q \lor i)) \lor (p \approx (q \setminus i)))$ \\
        \\
        \multicolumn{2}{l}{\textbf{Differentiation, semi-separation, and virtual atomlessness}} \\
        (DIFF) & $(\mathsf{W}i \land \lnot i) \to \exists^{\Box\mathsf{E}} p (p \land \Diamond(i \land \lnot p))$\\
        (SSEP) & $\exists^{\Box\mathsf{E}} p \LUB(p, \mathsf{UAT})$ \\
        (VATL) & $\forall^{\Box\mathsf{E}} p (\Diamond(p \land \lnot \mathsf{UAT}) \to \exists^{\Box\mathsf{E}} q (\Diamond (p \land q \land \lnot \mathsf{UAT}) \land \Diamond (p \land \lnot q \land \lnot \mathsf{UAT})))$ \\
        \hline
    \end{tabular}
    \end{center}
    \caption{The logic $\LOGCONT$}\label{table:axioms}
\end{table}

\begin{definition}
    Let $\LOGCONT$ be the logic presented in Table \ref{table:axioms}. 
\end{definition}
The first group of axioms and rules is standard, though we can no longer have Barcan for $\mathsf{A}$ and therefore we upgrade (SR) to (SR$\forall$) correspondingly (cf.~Proposition \ref{prop:BC-RAforall-equivalent}); their validity on any field of sets is easy to show.
The second group is also fairly standard for free first-order modal logics.
In particular, rules like (NUG) are often needed to introduce enough witnesses (cf.~the discussion of (GUG) of Section 2.2.4 of~\citealt{garsonQuantificationModalLogic1984}).
Since validity quantifies over valuations where propositional variables can be assigned any sets in the outer domain, the validity of (NUG) is easy to see.
The third group talks about the local domains and the outer domain.
The axiom (VPE) (`variable possibly exists') states that the valuation of variables must possibly exist, i.e., in the outer domain.
This matches how we define validity.
The axiom (DOMC) (`domain closure') states that every local domain is closed under the Boolean operations.
The axiom (VW) (`virtual world') fulfills the main promise of our semantics with propositional contingentism: as a matter of logic, there is a true world proposition.
While we have warned that the definition of $\mathsf{W}$ quantifies only over the common domain $\cp$, the axiom (ATOM) fixes this issue; it states that if $\tset{\varphi}$ is nonempty and decides all propositions in $\cp$, then it decides all sets of worlds that can be carved out by formulas with no requirement on whether the propositional variables used denote existing propositions.
(VW) is valid since by definition the singleton $\{u\}$ is in $\cp_{+u}$, and (ATOM) is valid since, as we have proved, in a differentiated $(U, \cp)$, $\mathsf{W}\varphi$ means that $\tset{\varphi}$ is a singleton.
Finally, (PDOM) expresses how $\cp_{+u}$ is obtained from $\cp$.
The characterization of Lemma~\ref{lem:+u-char} shows its validity.

The final group of three axioms comes from the special properties that fields of sets of the form $\VW(S, \sqsubseteq)$ enjoy.
Their acceptability, like that of (PDOM), heavily depends on interpreting the worlds in $U$ not as given, but as grown out of a possibility frame $(S, \sqsubseteq)$, and interpreting $\cp$ as representing the propositions in that possibility frame.
As is shown above, $\cp$ is the domain of propositions common to all local domains.
For worlds built from the propositions of $(S, \sqsubseteq)$, their differences should be attributable to differences in the truth value of propositions in $(S, \sqsubseteq)$.
Hence the axiom (DIFF).
The propositions of $(S, \sqsubseteq)$ form a complete Boolean algebra, which in particular contains a least upper bound of its atoms.
Thus, $\cp$ has a least upper bound of its atoms, and this necessitates (SSEP).
The justification of (VATL) is more difficult since it involves reasoning about maximal chains of $(S, \sqsubseteq)$.
Intuitively, if a set $X \in \cp$ goes beyond $\tset{\mathsf{UAT}}$, the union of the atoms of $\cp$, then the corresponding regular open $Y$ in $(S, \sqsubseteq)$ must include a tail of a maximal chain without a minimal possibility.
This means that $Y$ has the potential to be grown into two implied non-principal ultrafilters that will sit outside $\tset{\mathsf{UAT}}$.

\begin{remark}
    (VATL) is invalid on the so-called one-point compactification of $\mathbb{N}$.
    Let $(U, \cp)$ be defined by $U = \mathbb{N} \cup \{\infty\}$ and $\cp = \{X \subseteq U \mid \text{$X$ is finite and $\infty \not\in X$ or $U \setminus X$ is finite and $\infty \in X$}\}$.
    Then $\tset{\mathsf{UAT}} = \mathbb{N}$, and since it only leaves one point---namely $\infty$---out, (VATL) is invalid.
\end{remark}

In Appendix~\ref{sec:p-c-completeness}, we prove the following main theorem concerning the semantics with propositional contingentism.

\begin{theorem}\label{thm:main-sound-complete}
    A formula $\varphi \in \lpiba$ is a theorem of $\LOGCONT$ iff it is valid on every possibility frame under the semantics with propositional contingentism.
\end{theorem}

\noindent Thus, there is a technically well-behaved semantics for propositional contingentism, equivalent to a version of possibility semantics, that invalidates the key Barcan step $\Diamond \exists r\varphi\to \exists r\Diamond\varphi$ in the argument for the FTWT. 

\begin{remark}
In the debate between necessitism and contingentism, a well-known strategy to argue for the former despite apparent counterexamples is to start from sufficiently strong comprehension principles in a higher-order modal logic, derive the necessary being of haecceities for every individual, and then argue that necessitism for haecceities cannot be properly accounted for without necessitism for individuals (\citealt{Williamson2013}).
A key idea in this strategy is that a strong comprehension principle would offer enough simplicity and strength to the resulting higher-order modal logic to counterbalance the initial unintuitiveness of necessitism.
Given the established desirability of comprehension principles, to which we are sympathetic, we comment on how $\LOGCONT$ performs in this respect.

In the current setup, it is more intuitive to speak of closure principles instead of comprehension principles: we already have the abbreviation $\mathsf{E}\varphi$ for $\exists q \Box (q \leftrightarrow \varphi)$, and in our free-logic setting, it is not reasonable to ask for $\mathsf{E}\varphi$ without assuming that the building blocks used in $\varphi$ exist.
Thus, the strongest closure principle---``full closure''---is the following schema, where $n$ may be zero:
\begin{align*}
    \text{(FuC)}\qquad (\mathsf{E}p_0 \land \dots \land \mathsf{E}p_{n-1}) \to \mathsf{E}\varphi
    \quad(\free(\varphi) = \{p_0, \dots, p_{n-1}\}).
\end{align*}
According to the semantics given in this section, (FuC) is invalid, for two different reasons.
First, (FuC) has an instance $\mathsf{E}\forall p (\mathsf{A}p \to p)$. (Note that $\forall p (\mathsf{A}p \to p)$ has no free variables; thus we omit the antecedent with the empty conjunction, which by convention is $\top$.)
This essentially says that the world proposition true at the actual world exists.
So this is true at the actual world, but it is not necessarily true: we can take any atomless field of sets, say $\mathsf{VW}(\mathbf{T})$, to see this.
This failure of (FuC) is not particularly concerning, since at least $\mathsf{E}(\forall p (\mathsf{A}p \to p))$ is \textit{a priori}: it is always true at the actual world, or equivalently, $\mathsf{A}\mathsf{E}(\forall p (\mathsf{A}p \to p))$ is valid.
At a non-actual possible world, the expressive resource provided by the operator $\mathsf{A}$ is not intrinsic to this world, so we do not expect $\forall p (\mathsf{A}p \to p)$ to express an existing proposition.

The second invalid instance of (FuC), which directly results from the way we generate virtual worlds, is $\mathsf{E}\mathsf{UAT}$: that $\mathsf{UAT}$ expresses an existing proposition.
The canonical situation where $\mathsf{UAT}$ does not express an existing proposition is $(U, \mathcal{P}) = \mathsf{VW}(\mathbf{B})$, the field of sets generated from the Beth comb (see Example \ref{ex:beth-comb} and \ref{ex:beth-comb-contingentism}).
Here the set $\tset{\mathsf{UAT}}$ is the union of the atoms of $\mathcal{P}$, but because of the structure of the Beth comb, this set is not in $\mathcal{P}$ or any $\mathcal{P}_{+u}$.

We will call fields of sets $(U, \cp)$ \emph{separable} if the union of atoms of $\cp$, denoted by $A_\cp$, is in $\cp$.
By Lemma~\ref{lem:common-local-domain}, a differentiated field $(U, \cp)$ is separable iff $\mathsf{E}\mathsf{UAT}$ is true at every world.
We can show that separability gives the validity of (FuC) at the actual world.
Say that a formula $\theta$ is \emph{valid at the actual world} on $(U,\cp)$ if, for every $@ \in U$ and every valuation $\sigma:\PROP\to\bigcup_{u\in U}\cp_{+u}$,
\[
(U,\cp),@,@,\sigma\vDash\theta.
\]
Equivalently, $\theta$ is valid at the actual world iff $\mathsf{A}\theta$ is valid in the sense defined above.
\begin{theorem}\label{thm:actual-full-closure}
    Let $(U,\cp)$ be a differentiated field of sets.
    Then (FuC) is valid at the actual world on $(U,\cp)$ iff $(U,\cp)$ is separable.
\end{theorem}
\noindent The proof is given in Appendix~\ref{sec:equivalences-between-special-fields}, after the requisite back-and-forth lemmas.

Should we base our semantics only on separable fields of sets to validate (FuC) at the actual world?
And is there a way to modify $\mathsf{VW}$, the way virtual worlds are generated from possibility frames, so that only separable fields of sets can arise?
Note that in Proposition \ref{prop:pc-counterexample}, we used $\mathsf{VW}(\mathbf{T})$ to separate `if possibly $p$, then there is a world proposition entailing $p$' from `if possibly $p$, then there could have been a world proposition entailing $p$'.
The field of sets $(U, \cp) = \mathsf{VW}(\mathbf{T})$ is separable: in fact $\cp$ has no atoms, so the union of the atoms is the empty set, which is trivially in $\cp$.
To guarantee separability even for the Beth comb $\mathbf{B}$, one can modify $\VW$ by taking as $U$ only the principal ultrafilters and the non-principal ultrafilters containing the regular open $\dar s$ generated by some atomless possibility $s$, where a possibility is atomless if it has no minimal refinement.
The resulting field is separable.
Indeed, if $b$ is the join of the atoms of $\mathsf{RO}(S,\sqsubseteq)$, then $\widehat b$ consists exactly of the principal ultrafilters: every principal ultrafilter contains $b$, whereas a selected non-principal ultrafilter contains $\dar s$ for some atomless $s$, and $\dar s\cap b=\varnothing$.
Moreover, no selected non-principal ultrafilter becomes an atom of the resulting field: every one of its neighborhoods contains the regular open generated by an atomless possibility, which can be split to obtain two distinct selected ultrafilters in that neighborhood.
Thus $\widehat b=A_\cp\in\cp$.
Since the Beth comb has no atomless possibility, this modified construction adds no worlds to it.
However, we take it that the infinite descending chain in the Beth comb clearly suggests that there are `merely virtual' worlds.
Thus, we opt for Definition \ref{def:virtual-world-frame} and accept the possibility of non-separability.
\end{remark}

\section{Conclusion}

Much of the richness of possibility semantics is due to allowing possibility frames in which not every possibility is refined by a possible world.\footnote{Much, but not all: even if each possibility is refined by a world, extended modal languages can take advantage of the presence of partial possibilities in addition to worlds. \textit{Inquisitive semantics} (see, e.g., \citealt{Ciardelli2009}), which can be regarded as a kind of possibility semantics (see \citealt[\S~6.4]{Holliday2021-HOLPS-4} and \citealt[\S~8.1]{Holliday2025}), is a good example of this point.} If every possibility is refined by a world, then the algebra of regular open sets is isomorphic to the powerset algebra of the set of worlds, and hence no new modal algebras can be realized. Fine's argument for the Fundamental Theorem of World Theory threatens to flatten a rich frame of possibilities down to a set of worlds in this way. But as we have seen, there are several ways to resist such a flattening. Although our logical results do not settle the philosophical controversy, we hope that they at least sharpen it by showing a clear alternative to the standard picture of possible worlds. In the end, we believe that no one shall drive us out of the paradise of possibilities which Humberstone created for us.

\subsection*{Acknowledgements}

We thank Kit Fine for introducing us to the argument in \S~\ref{Fine} at the CSLI Workshop at Stanford in June 2017. Versions of the present work were presented at the Workshop on Modality and Truthmaking in Augsburg in July 2017, at Fudan University in Shanghai in April 2024, at Southwest University in Chongqing in November 2025, and at Sun Yat-sen University (Zhuhai) in April 2026, for which we thank the organizers and audiences. For helpful feedback on the March 2026 version of this manuscript, we thank the anonymous referee for this volume.

\begin{appendices}
\section{The logic of doubly atomless possibility frames with actuality}
\label{sec:LOGDATL-axiomatization}

In this appendix, we show that $\LOGDATL$ in Table \ref{table:LOGDATL} axiomatizes the logic of doubly atomless possibility frames with actuality.
Here is our strategy:
\begin{itemize}
    \item We will work in algebraic semantics based on Boolean algebras with a pair of adjoint operators satisfying properties that validate the axioms for actuality.
        We call these algebras \emph{actuality algebras}. 
        It is well known that interpreting $\lpiba$ on a given possibility frame is equivalent to interpreting $\lpiba$ on the complete Boolean algebra of the regular open sets of the possibility frame (see \citealt[\S~5.1]{Holliday2021-HOLPS-4}).
        The extra pair of adjoint operators comes from the function $f$ in the possibility frame with actuality interpreting the actuality modality $\mathsf{A}$.
    \item By the standard Lindenbaum algebra construction from a maximally consistent set with the witnessing property for quantified formulas, we show that every consistent formula $\theta$ is satisfiable on an actuality algebra.
        However, this actuality algebra need not be complete.
        We thus need to turn this actuality algebra into a complete actuality algebra while preserving the truth of $\theta$.
    \item To do this, we utilize the theory of existentially closed algebras, an early achievement of model theory.
        We show that doubly atomless actuality algebras are existentially closed and that the theory of existentially closed actuality algebras is model complete, so embeddings between them are elementary embeddings.
        The language $\lpiba$, when given an algebraic semantics, is a fragment of first-order logic.
        Thus, we can perform MacNeille completion on the actuality algebra satisfying $\theta$, which must be doubly atomless due to the axioms, and obtain a complete and still doubly atomless actuality algebra that embeds the original algebra. The formula $\theta$ is still satisfied since the embedding is elementary.
\end{itemize}
This appendix proceeds as follows: In Section~\ref{sec:actuality-algebra-semantics}, we lay down the algebraic semantics of $\lpiba$ and its equivalence to the semantics based on possibility frames with actuality.
We also note that $\lpiba$ is a fragment of first-order logic on actuality algebras.
In Section \ref{sec:henkin-Lindenbaum}, we fix a consistent formula and construct an actuality algebra satisfying it.
The algebra validates $\LOGDATL$, so it will also be doubly atomless.
Finally, in Section~\ref{sec:e-c-theory}, we show that every doubly atomless actuality algebra can be elementarily embedded into a complete doubly atomless actuality algebra, utilizing the theory of existentially closed algebras.
We then conclude the completeness proof.

\textbf{Notation}: in all three appendices, we use the notation $f[x \mapsto a]$ to mean the least (as a set of ordered pairs) function $g$ such that $g(x) = a$ while $g(y) = f(y)$ for all other $y$ in the domain of $f$. 
This will be used for both valuations and substitutions.

\subsection{Actuality algebras}\label{sec:actuality-algebra-semantics}
\begin{definition}
    An \emph{actuality algebra} is a triple $\mfb = (B, \mff, \mfg)$ where $B$ is a Boolean algebra (possibly trivial) and $\mff$ and $\mfg$ are monotone functions on $B$ with the following further properties:
    \begin{enumerate}
            \item $\mff$ and $\mfg$ are an adjoint pair: for all $x, y \in B$, $\mff(x) \le y$ iff $x \le \mfg(y)$ (often written $\mff \dashv \mfg$). 
            \item $\mfg$ satisfies the propositional axioms for actuality: for every $x \in B$,
            \begin{itemize}
                \item $\mfg(\lnot x) = \lnot\mfg(x)$, and
                \item $\mfg(\mfg(x) \to x) = 1$.
            \end{itemize}
    \end{enumerate}
    It is complete if the underlying Boolean algebra $B$ is complete.
\end{definition}
\noindent The adjointness between $\mff$ and $\mfg$ means that $\mff$ distributes over all existing joins, and $\mfg$ distributes over all existing meets.
We include $\mff$ since it naturally corresponds to the function $f$ in a possibility frame with actuality $(S, \sqsubseteq, f)$.
Having both $\mff$ and $\mfg$ also constrains the homomorphisms between actuality algebras since they now must preserve both $\mff$ and $\mfg$.
This is necessary since $\lpiba$ can define $\mff$ from $\mfg$: if $\mathsf{A}$ is the modal operator for $\mfg$, then $\mathsf{f}(\varphi)$ as an operator defines $\mff$, as can be seen from the semantics below.
For readers familiar with tense logic, the actuality algebras defined above could more precisely be called tense actuality algebras.

The following defines the algebraic semantics of $\lpiba$ on actuality algebras.
\begin{definition}
    Let $\mfb = (B, \mff, \mfg)$ be an actuality algebra.
    A \emph{valuation} is a function $\nu$ from $\PROP$ to $B$.
    We recursively define the denotation $\tset{\varphi}^\nu$ of a formula $\varphi$ under valuation $\nu$ as follows:
    \begin{align*}
        \tset{p}^{\nu} &= \nu(p) \\
        \tset{\lnot \varphi}^{\nu} &= \lnot \tset{\varphi}^{\nu} \text{, or undefined if $\tset{\varphi}^{\nu}$ is undefined} \\
        \tset{\varphi \land \psi}^{\nu} &= \tset{\varphi}^{\nu} \land \tset{\psi}^{\nu} \text{, or undefined if either $\tset{\varphi}^{\nu}$ or $\tset{\psi}^{\nu}$ is undefined} \\
        \tset{\Box \varphi}^{\nu} &= \begin{cases}
            1 & \text{if } \tset{\varphi}^{\nu} = 1 \\
            0 & \text{if } \tset{\varphi}^{\nu} \not= 1, \\
        \end{cases} \text{or undefined if $\tset{\varphi}^{\nu}$ is undefined} \\
        \tset{\mathsf{A} \varphi}^{\nu} &= \mfg(\tset{\varphi}^{\nu}) \text{, or undefined if $\tset{\varphi}^{\nu}$ is undefined} \\
        \tset{\forall r \varphi}^{\nu} &= \begin{cases}
            \bigwedge_{b \in B} \tset{\varphi}^{\nu[r \mapsto b]} & \text{if each $\tset{\varphi}^{\nu[r \mapsto b]}$ is defined and the meet exists} \\
            \text{undefined} & \text{otherwise}.
        \end{cases}
    \end{align*}
    $\mfb$ is \emph{quantifiable} if the denotation of every formula under every valuation is defined.
\end{definition}
\begin{lemma}
    Let $\mfb = (B, \mff, \mfg)$ be an actuality algebra and $\nu$ a valuation such that $\tset{\varphi}^\nu$ and $\tset{\psi}^\nu$ are defined.
    Then $\tset{\varphi \approx \psi}^\nu = 1$ if $\tset{\varphi}^\nu = \tset{\psi}^\nu$ and $\tset{\varphi \approx \psi}^\nu = 0$ otherwise.
    Also, using $\mff \dashv \mfg$, $\tset{\mathsf{f}(\varphi)}^\nu = \mff(\tset{\varphi}^\nu)$.
\end{lemma}

It is important to note that the above definition is first-order definable, and hence $\lpiba$ as a language for talking about actuality algebras is a fragment of the first-order language for these algebras.
We regard $\mfb$ as a first-order structure in the language of Boolean algebras with two extra unary function symbols $\mff$ and $\mfg$.
For convenience, we do not distinguish between symbols in the formal language and symbols for the operations in the structure.
We also take $\PROP$ to be the set of variables in the first-order language.
\begin{lemma}\label{lem:first-order-translation}
We associate a first-order formula $\gamma_\varphi(\vec{p}, q)$ with each $\varphi \in \lpiba$ with free variables all from $\vec{p}$ as follows:
\begin{align*}
    \gamma_p &:= (q = p) \\
    \gamma_{\lnot \varphi} &:= \exists q_0 (\gamma_\varphi(\vec{p}, q_0) \land (q = \lnot q_0)) \\
    \gamma_{\varphi \land \psi} &:= \exists q_0\exists q_1 (\gamma_\varphi(\vec{p}, q_0) \land \gamma_\psi(\vec{p}, q_1) \land (q = (q_0 \land q_1))) \\
    \gamma_{\Box \varphi} &:= \exists q_0 (\gamma_\varphi(\vec{p}, q_0) \land ((q_0 = 1) \to (q = 1)) \land (\lnot(q_0 = 1) \to (q = 0))) \\
    \gamma_{\mathsf{A} \varphi} &:= \exists q_0 (\gamma_\varphi(\vec{p}, q_0) \land (q = \mfg(q_0))) \\
    \gamma_{\forall r \varphi} &:= \forall r \exists q_0(\gamma_\varphi(\vec{p},r, q_0) \land (q \le q_0)) \land \forall q' (\forall r \exists q_0(\gamma_\varphi(\vec{p},r, q_0) \land (q' \le q_0)) \to (q' \le q)).
\end{align*}
Then $\mfb \vDash \gamma_{\varphi}[\vec{b}, c]$ iff $\tset{\varphi}^{\nu[\vec{p} \mapsto \vec{b}]} = c$ (for every valuation $\nu$).
\end{lemma}

Now we start to establish the equivalence between possibility frames with actuality and actuality algebras.

\begin{definition}
    Let $\mathcal{F} = (S, \sqsubseteq, f)$ be a possibility frame with actuality.
    Define $\mfb(\mathcal{F}) = (B, \mff, \mfg)$, the actuality algebra dual to $\mathcal{F}$, as follows:
    \begin{itemize}
        \item $B$ is the complete Boolean algebra $\mathsf{RO}(S, \sqsubseteq)$ of the regular opens of $(S, \sqsubseteq)$;
        \item $\mfg(X) = f^{-1}[X]$;
        \item $\mff(X)$ is the regular open generated by $f[X]$, i.e., the intersection of all regular open supersets of $f[X]$.
    \end{itemize}
\end{definition}
It is not too hard to verify that $\mathfrak{B}(\mathcal{F})$ is indeed an actuality algebra.
The soundness of the axioms for the actuality operator has been verified in Proposition \ref{prop:sfivepia-soundness}, and the adjointness between $\mff$ and $\mfg$ requires only a routine verification. 
$\mathcal{F}$ and $\mathfrak{B}(\mathcal{F})$ are also semantically equivalent: valuations for $\mathcal{F}$ are precisely also valuations for $\mathfrak{B}(\mathcal{F})$ since they are precisely functions mapping $\PROP$ to $\mathsf{RO}(S, \sqsubseteq)$.
Then the set of possibilities forcing $\varphi$ under valuation $\nu$ is precisely $\tset{\varphi}^\nu$ using the algebraic semantics above, except there is no danger of undefinedness since $\mathsf{RO}(S, \sqsubseteq)$ is a complete Boolean algebra.

For the other direction, we note that given a nontrivial actuality algebra, we obtain a possibility frame with actuality by removing its bottom element.
The actuality algebra from the regular opens of this bottom-removed possibility frame is the MacNeille completion of the original actuality algebra.
We record what we need in the following lemma, which is a special case of the general theory explained in \citealt{Holliday2021-HOLPS-4}.
\begin{lemma}
    For any nontrivial actuality algebra $\mathfrak{B} = (B, \mff, \mfg)$, let
    \begin{align*}
      \mathcal{F}(\mathfrak{B}) := (B_{>0}, \le_{>0}, \mff_{>0})
    \end{align*}
    where $B_{>0}$ is the set of non-$0$ elements of $B$, $\le_{>0}$ is the Boolean lattice order of $B$ restricted to $B_{>0}$, and $\mff_{>0}$ is $\mff$ restricted to $B_{>0}$, which is a function from $B_{>0}$ to $B_{>0}$ since $\mff(x) > 0$ for all $x > 0$.

    Then, $\mathcal{F}(\mathfrak{B})$ is a possibility frame with actuality, and $\mathfrak{B}$ densely embeds in $\mathfrak{B}(\mathcal{F}(\mathfrak{B}))$ through the mapping $a \mapsto \dar_{>0} a := \{x \in B_{>0} \mid x \le a\}$.
    In other words, $\mathfrak{B}(\mathcal{F}(\mathfrak{B}))$ is the MacNeille completion of $\mathfrak{B}$.
    As a special case, if $\mathfrak{B}$ is complete, then $\mathfrak{B}(\mathcal{F}(\mathfrak{B}))$ is isomorphic to $\mathfrak{B}$.
\end{lemma}
\begin{proof}
    We only verify that $\mathcal{F}(\mathfrak{B})$ is a possibility frame with actuality;
    the claims about dense embedding and MacNeille completion can be found in \citealt{Holliday2021-HOLPS-4}.
    We write $\le$ and $\mff$ instead of $\le_{> 0}$ and $\mff_{>0}$ for cleanliness; all variables below range over $B_{>0}$.
    
    \textit{Monotonicity}: $\mff$ is monotone since it comes from the actuality algebra $\mathfrak{B}$.

    \textit{Density}: Suppose $y \le \mff(x)$ and, for a contradiction, that no $x' \le x$ has $\mff(x') \le y$.
    By $\mff \dashv \mfg$, no $x' \le x$ has $x' \le \mfg(y)$.
    This means $x \le \lnot\mfg(y)$ (otherwise consider $x \land \mfg(y)$).
    So $x \le \mfg(\lnot y)$, and $\mff(x) \le \lnot y$ by adjointness.
    Then $y \le \lnot y$, which is a contradiction since $y \in B_{>0}$.
    
    \textit{Idempotence}:
    By the shift-reflexivity axiom, $x \le 1 = \mfg(\mfg(\lnot\mff(x)) \to \lnot\mff(x))$.
    Then \[\mff(x) \le \mfg(\lnot\mff(x)) \to \lnot\mff(x) = \mff(x) \to \mfg(\mff(x))\] using $\mff \dashv \mfg$ and the functionality axiom.
    This means $\mff(x) \le \mfg(\mff(x))$, and $\mff(\mff(x)) \le \mff(x)$.
    For the other direction, instantiate the shift-reflexivity axiom by $\mff(\mff(x))$ and observe that $x \le \mfg(\mfg(\mff(\mff(x))) \to \mff(\mff(x)))$.
    So $\mff(x) \le \mfg(\mff(\mff(x))) \to \mff(\mff(x))$, and thus $\mff(x) \land \mfg(\mff(\mff(x))) \le \mff(\mff(x))$.
    But $\mff(x) \land \mfg(\mff(\mff(x))) = \mff(x)$: 
    observe that $\mff(x) \le \mfg(\mff(\mff(x)))$ since trivially $\mff(\mff(x)) \le \mff(\mff(x))$.
    So $\mff(x) \le \mff(\mff(x))$.
\end{proof}

Thus, if we want to satisfy a formula by a possibility frame with actuality, it is enough to satisfy it by a complete actuality algebra.
This is indeed what we will do later in this appendix.

For the remainder of this section, we focus on the property of double atomlessness.
We first define it for actuality algebras.
\begin{definition}
    An actuality algebra $\mathfrak{B} = (B, \mff, \mfg)$ is \textit{doubly atomless} if the following hold:
    \begin{itemize}
        \item $B$ is atomless, i.e., there are no minimally non-zero elements;
        \item for any non-zero $x$ with $x \land \mff(x) = 0$, there is $y$ with $\mff(x) = \mff(x \land y) = \mff(x \land \lnot y)$.
    \end{itemize}
\end{definition}
Note that since $\mff(x) = 0$ iff $x = 0$, in the above definition, $x \land y$ and $x \land \lnot y$ must be non-zero.
With the easily shown monotonicity of $\mff$, it is then clear that a nontrivial $\mathfrak{B}$ is doubly atomless iff $\mathcal{F}(\mathfrak{B})$ is doubly atomless.
But what we need is the direction from possibility frames to algebras:
\begin{lemma}\label{lem:atomlessness-preserved}
    The actuality algebra $\mfb(\mathcal{F})$ is doubly atomless if $\mathcal{F}$ is doubly atomless.
\end{lemma}
\begin{proof}
    Suppose $\mathcal{F} = (S, \sqsubseteq, f)$ is doubly atomless.
    It is trivial to see that for every nonempty regular open there is a nonempty regular open strictly contained in it using the first atomlessness condition of $\mathcal{F}$.
    Now suppose we have a nonempty regular open $X$ of $\mathcal{F}$ disjoint from $\mff(X)$.
    We first note that for every $x\in X$, $x \incompat f(x)$.
    Suppose otherwise: $y \sqsubseteq x, f(x)$.
    When verifying the validity of (SR) in Proposition \ref{prop:sfivepia-soundness}, we have shown that if $f(s) = s$ and $y \sqsubseteq s$, then $f(y) = y$.
    Now $f(f(x)) = f(x)$ by idempotence.
    So $f(y) = y$.
    Then $y \in X$ by persistence of $X$, and $f(y) = y \in X$, contradicting that $X$ is disjoint from $\mff(X) \supseteq f[X]$.
    With Zorn's lemma, there is a pairwise incompatible $X_0 \subset X$ such that $X$ is the regular open generated from $X_0$.
    For every $x \in X_0$, $x \incompat f(x)$, so take $y_x$ and $z_x$ promised by the second atomlessness condition of $\mathcal{F}$, and $f(y_x) = f(z_x) = f(x)$.
    Let $Y_0 = \{y_x \mid x \in X_0\}$ and $Z_0 = \{z_x \mid x \in X_0\}$, and let $Y, Z$ be the regular opens generated by $Y_0$ and $Z_0$ respectively.
    Since $\mff$ preserves joins and $\mff(\dar s) = \dar f(s)$ for every $s \in S$, we have $\mff(Y) = \mff(Z) = \mff(X)$.
    Also, $Y, Z \subseteq X$ and $Y \cap Z = \varnothing$, so $Y = X \land Y$ and $Z \le X \land \lnot Y$.
    By monotonicity,
    \[
        \mff(X) = \mff(Z) \le \mff(X \land \lnot Y) \le \mff(X).
    \]
    Thus, $Y$ witnesses the required splitting of $X$.
\end{proof}
This lemma also shows the soundness of (ATLF) over doubly atomless possibility frames with actuality since (ATLF) precisely states the second double atomlessness condition on doubly atomless actuality algebras, using the observation that $\approx$ defines equality and $\mathsf{f}$ defines $\mff$.

\subsection{Henkin-Lindenbaum algebra}\label{sec:henkin-Lindenbaum}
In this section, we fix a formula $\theta$ consistent in $\LOGDATL$.
We also reserve the symbol $\vdash$ for the consequence relation of $\LOGDATL$: $\Gamma\vdash\psi$ means that there is a finite list $\varphi_1, \varphi_2, \dots, \varphi_n$ of formulas from $\Gamma$ such that $(\varphi_1 \land \varphi_2 \land \dots \land \varphi_n) \to \psi$ is a theorem of $\LOGDATL$.
Our goal is to find a quantifiable actuality algebra in which $\theta$ is satisfiable, i.e., there is a valuation $\nu$ on it such that $\tset{\theta}^\nu$ is non-zero.
The strategy is as follows:
\begin{itemize}
    \item extend $\theta$ into a maximally consistent $\Gamma$ with witnesses;
    \item form the syntactic algebra of $\lpiba$ under the equivalence relation $\Box(\varphi \leftrightarrow \psi) \in \Gamma$;
    \item prove the truth lemma for this algebra.
\end{itemize}

We begin by defining $\Gamma$.
Enumerate pairs in $\PROP \times \lpiba$ as $(p_0, \delta_0), (p_1, \delta_1), \dots$.
Let $\Delta_0 = \{\theta\}$, and define
\begin{align*}
    \Delta_{i+1} = \Delta_i \cup \{\delta_i[q/p_i] \to \forall p_i \delta_i\}
\end{align*}
where $q$ is the first variable in $\PROP$ that does not occur in any formula of $\Delta_i$ or $\forall p_i \delta_i$, which exists because $\Delta_i$ is finite.
Note that assuming $\Delta_i$ is consistent, $\Delta_{i+1}$ must be consistent, since otherwise $\Delta_i \vdash \lnot\forall p_i\delta_i$ and $\Delta_i \vdash \delta_i[q/p_i]$, and by (UG) and the freshness of $q$, $\Delta_i \vdash \forall p_i \delta_i$, making $\Delta_i$ inconsistent.
Since $\Delta_0$ is consistent by assumption, all $\Delta_i$'s are consistent, and thus $\bigcup_i\Delta_i$ is consistent.
Let $\Gamma$ be any maximally consistent set extending $\bigcup_i\Delta_i$, which can be constructed in the most standard way.
To sum up, we have the following.
\begin{lemma}
    $\Gamma$ is a maximally consistent set such that $\theta \in \Gamma$, and for any universal formula $\forall p \varphi$, there is a $q \in \PROP$ not occurring in $\forall p \varphi$ such that $\varphi[q/p] \to \forall p\varphi$ is in $\Gamma$.
\end{lemma}

To define the actuality algebra, we define the equivalence relation $\sim$ on $\lpiba$ by
\begin{align*}
    \varphi \sim \psi \iff \Box(\varphi \leftrightarrow \psi) \in \Gamma.
\end{align*}
This is an equivalence relation because $\Box$ is a normal modality in $\LOGDATL$.
We can then define the algebra on the equivalence classes:
\begin{align*}
    |\varphi| := \{\psi \in \lpiba \mid \psi \sim \varphi\} \quad \text{ and } \quad B := \{|\varphi| \mid \varphi \in \lpiba\}.
\end{align*}
The Boolean operations and $\mfg$ are defined using the corresponding syntactic operators,
while $\mff$ is given by the operator $\mathsf{f}(\varphi)$, as discussed after the definition of actuality algebras:
\begin{align*}
    &\mathsf{f}(\varphi) := \forall q (\Box(\varphi \to \mathsf{A}q) \to q)\quad q \not\in \free(\varphi), \\
    &\lnot|\varphi| := |\lnot\varphi|, \quad |\varphi|\land|\psi| := |\varphi \land \psi|, \quad \mfg(|\varphi|) := |\mathsf{A}\varphi|,  \quad \mff(|\varphi|) := |\mathsf{f}(\varphi)|.
\end{align*}
These operations are well-defined since the following are easy theorems of $\LOGDATL$:
\begin{align*}
    &\Box(\varphi \leftrightarrow \varphi') \to \Box(\lnot\varphi \leftrightarrow \lnot\varphi'),\\
    &(\Box(\varphi \leftrightarrow \varphi') \land \Box(\psi \leftrightarrow \psi'))\to \Box((\varphi \land \psi) \leftrightarrow (\varphi' \land \psi')),\\
    &\Box(\varphi \leftrightarrow \varphi') \to \Box(\mathsf{A}\varphi \leftrightarrow \mathsf{A}\varphi'), \\
    &\Box(\varphi \leftrightarrow \varphi') \to \Box(\mathsf{f}(\varphi) \leftrightarrow \mathsf{f}(\varphi')).
\end{align*}
It is also important to note that the Boolean lattice order $\le$ is given by
\begin{align*}
    |\varphi| \le |\psi| \iff \Box(\varphi \to \psi) \in \Gamma.
\end{align*}
The operators $\mff$ and $\mfg$ form an adjoint pair since $\LOGDATL$ proves\footnote{For the left-to-right direction, first derive $\varphi \to \mathsf{A}\mathsf{f}(\varphi)$. By (BCA), this follows from the easily derivable ${\varphi \to \mathsf{A}(\Box(\varphi \to \mathsf{A}q) \to q)}$ where $q$ is not free in $\varphi$. For the other direction, it is enough to derive $\Box(\varphi \to \mathsf{A}\psi) \to (\mathsf{f}(\varphi) \to \psi)$. But this is easy since we just instantiate $\mathsf{f}(\varphi)$ with $\psi$.}
\begin{align*}
    \Box(\mathsf{f}(\varphi) \to \psi) \leftrightarrow \Box(\varphi \to \mathsf{A}\psi),
\end{align*}
while the axioms for actuality are satisfied by $\mfg$ since the corresponding axioms are in $\LOGDATL$.
Thus, we have defined an actuality algebra $(B, \mff, \mfg)$ from $\Gamma$ and the induced equivalence relation $\sim$.

We are now left to prove the truth lemma.
For the induction to go through, we must consider all substitutions $\rho: \PROP \to \lpiba$ and corresponding valuations $|\rho|$ mapping $p$ to $|\rho(p)|$.
Where $\varphi \in \lpiba$, we force substitution by renaming bound variables when necessary and let $\rho(\varphi)$ be the result of the substitution.
In particular, $\rho(\forall p \varphi) = \forall p \rho[p \mapsto p](\varphi)$ if $p \not\in \free(\rho(r))$ for every $r \in \free(\forall p\varphi)$, and otherwise, $\rho(\forall p \varphi) = \forall q \rho[p \mapsto q](\varphi)$ where $q$ is the first variable not free in $\rho(r)$ for every $r \in \free(\forall p\varphi)$.
The identity substitution is denoted $\iota$, and note that $\iota(\varphi) = \varphi$ for every $\varphi$.
\begin{lemma}
    For every formula $\varphi \in \lpiba$ and every substitution $\rho: \PROP \to \lpiba$, $\tset{\varphi}^{|\rho|} = |\rho(\varphi)|$.
\end{lemma}
\begin{proof}
    The only nontrivial case is the inductive case for quantifiers, and here is where we use the fact that $\Gamma$ has those witnessing formulas.
    Consider a formula $\forall p \varphi$ and suppose as the inductive hypothesis that for every substitution $\rho$, $\tset{\varphi}^{|\rho|} = |\rho(\varphi)|$.
    We intend to show that $\tset{\forall p \varphi}^{|\rho|} = |\rho(\forall p \varphi)|$, i.e., $|\rho(\forall p \varphi)|$ is the greatest lower bound of
    \begin{align*}
        X := \{\tset{\varphi}^{|\rho|[p \mapsto b]} \mid b \in B\}.
    \end{align*}
    By the definition of $B$ and the inductive hypothesis, this set $X$ is in fact
    \begin{align*}
        \{|\rho[p \mapsto \psi](\varphi)| \mid \psi \in \lpiba\}.
    \end{align*}
    For every $\psi \in \lpiba$, $\rho(\forall p \varphi) \to \rho[p \mapsto \psi](\varphi)$ is a theorem of $\LOGDATL$ using just (INS) and renaming bound variables (e.g., first rename the bound variables of $\varphi$ so that all later substitutions can be done without needing to rename bound variables), and so its boxed version must be a theorem.
    So $|\rho(\forall p \varphi)|$ is a lower bound of $X$.
    To show that it is the greatest lower bound, suppose 
    \begin{align}\label{eq:all-instances}
        \Box(\chi \to \rho[p \mapsto \psi](\varphi)) \in \Gamma \text{ for all } \psi \in \lpiba.
    \end{align}
    Take a variable $r \not\in \free(\chi) \cup \bigcup_{x \in \free(\forall p \varphi)}\free(\rho(x))$ and consider $\forall r \Box(\chi \to \rho[p \mapsto r](\varphi))$.
    By the witnessing property of $\Gamma$, there is a variable $r^*$ such that
    \begin{align*}
        \Box(\chi \to \rho[p \mapsto r](\varphi))[r^*/r] \to \forall r \Box(\chi \to \rho[p \mapsto r](\varphi)) \in \Gamma.
    \end{align*}
    By \eqref{eq:all-instances}, 
    \begin{align*}
        \forall r \Box(\chi \to \rho[p \mapsto r](\varphi)) \in \Gamma.
    \end{align*}
    By the Barcan schema, which is derivable in $\LOGDATL$ since $\Box$ follows the $\mathsf{S5}$ logic, and we have classical quantificational rules, and the fact that $r \not\in \free(\chi)$, we have
    \begin{align*}
        \Box(\chi \to \forall r \rho[p \mapsto r](\varphi)) \in \Gamma.
    \end{align*}
    $\forall r \rho[p \mapsto r](\varphi)$ and $\rho(\forall p \varphi)$ differ only by renaming bound variables, so we have shown that $|\chi| \le |\rho(\forall p \varphi)|$.
\end{proof}
It immediately follows from the above lemma that $\mathfrak{B}$ is quantifiable, and $\theta$ is satisfiable in it since $\tset{\theta}^{|\iota|} = |\theta|$, which is not $|\bot|$ since $\theta \in \Gamma$, and thus $\Diamond\theta \in \Gamma$ and $\Box(\theta \leftrightarrow \bot) \not\in \Gamma$.

We also note that $\mathfrak{B}$ is doubly atomless since the axioms (ATL) and (ATLF) are valid on $\mathfrak{B}$.
\begin{lemma}
    $\mathfrak{B}$ is doubly atomless.
\end{lemma}
\begin{proof}
    (ATL) states precisely that $\mathfrak{B}$ is atomless, while (ATLF) states precisely that for every non-zero $x$ of $\mathfrak{B}$ such that $x \land \mff(x) = 0$, there is $y$ such that $\mff(x \land y) = \mff(x \land \lnot y) = \mff(x)$.
\end{proof}

\subsection{Existentially closed algebras}\label{sec:e-c-theory}
We first recall some general facts about varieties of algebras and their existentially closed (e.c.)~members without proof; a standard reference is \citealt{changKeislerModelTheory1990}.
Recall that a universal (first-order) formula is one that consists of a block of universal quantifiers followed by a quantifier-free formula.
Dually, an existential formula is one with a block of existential quantifiers followed by a quantifier-free formula.
A universal theory is one that can be axiomatized with only universal sentences.
We write $\Mod(T)$ for the class of models of $T$. In this subsection, we assume that the first-order language has at least one constant symbol, as the language of actuality algebras does.

\begin{definition}
    A first-order theory $T$ is \emph{model complete} if for all $\mathfrak{A}, \mathfrak{B} \in \Mod(T)$, if $\mathfrak{A}$ is a submodel of $\mathfrak{B}$, then $\mathfrak{A}$ is an elementary submodel of $\mathfrak{B}$.
\end{definition}

\begin{definition}
    A model $\mfa$ is \emph{existentially closed} (e.c.)~in $\mfb$ if $\mfa$ is a submodel of $\mfb$ and every existential sentence with parameters in $\mfa$ that is true in $\mfb$ is also true in $\mfa$.
    A model $\mfa$ is e.c.\ for theory $T$ if it is e.c.\ in all $\mfb \in \Mod(T)$ of which $\mfa$ is a submodel.
\end{definition}

\begin{definition}
    A theory $T$ has the \emph{amalgamation property} if any two embeddings $f: \mfc \to \mfa, g: \mfc \to \mfb$ in $T$ can be amalgamated into $f': \mfa \to \mfc'$ and $g': \mfb \to \mfc'$ so that $f' \circ f = g' \circ g$.
\end{definition}

\begin{theorem}
    Let $T$ be a universal theory with the amalgamation property.
    If $T$'s class $K$ of e.c.\ models is elementary,
    then $K$'s theory $T^*$ is model complete.
    In fact, $T^*$ also proves the same universal sentences as $T$ does and has quantifier elimination; but we do not need these further properties.
\end{theorem}

\begin{definition}
    Let $T$ be a theory. $T$ is \emph{finitely presentable} if for every $\mfa \in \Mod(T)$ and any finite tuple $\vec{a}$ of $\mfa$, there is a universal formula $\varphi_{\mfa, \vec{a}}(\vec{x})$ that completely describes $\vec{a}$ in $\mfa$ modulo $T$: for every $\mfb \in \Mod(T)$ and tuple $\vec{b}$ of $\mfb$ of the same length, $\mfb \models \varphi_{\mfa, \vec{a}}[\vec{b}]$ iff $\vec{a}$'s quantifier-free type in $\mfa$ is equal to $\vec{b}$'s quantifier-free type in $\mfb$.
    In other words, $\mfb \vDash \varphi_{\mfa, \vec{a}}[\vec{b}]$ iff the submodel of $\mfa$ generated by $\vec{a}$ (denoted by $\langle\vec{a}\rangle_{\mfa}$) embeds into $\mfb$ with $\vec{a}$ mapped to $\vec{b}$ pointwise.
\end{definition}

\begin{theorem}
    Let $T$ be a finitely presentable universal theory with amalgamation property.
    Consider 
    \begin{align*}
    T^* = T \cup \{\forall \vec{x}(\varphi_{\mfa, \vec{a}}(\vec{x}) \to \exists \vec{y} \alpha(\vec{x}, \vec{y})) \mid \mfa \in \Mod(T), \vec{a} \in \mfa, \mfa \vDash \exists \vec{y}\alpha(\vec{a}, \vec{y}), \alpha \text{ quantifier-free}\}.
    \end{align*}
    $T^*$ axiomatizes the class of e.c.\ models of $T$ and hence is model complete.
\end{theorem}
\begin{proof}
    Let $\mfb$ be an e.c.\ model of $T$ and take $\forall\vec{x}(\varphi_{\mfa, \vec{a}}(\vec{x}) \to \exists \vec{y}\alpha(\vec{x}, \vec{y}))$ as needed.
    To see that this sentence is true in $\mfb$, take any $\vec{b} \in \mfb$ such that $\mfb \vDash \varphi_{\mfa, \vec{a}}(\vec{b})$.
    Then $\langle \vec{a} \rangle_{\mfa}$ embeds into $\mfb$ where $\vec{a}$ maps to $\vec{b}$ pointwise.
    Since $T$ has the amalgamation property, there is $\mfc \in \Mod(T)$ that embeds both $\mfa$ and $\mfb$ with $\vec{c}$ the common image of $\vec{a}$ and $\vec{b}$.
    Then $\mfc \vDash \exists \vec{y} \alpha(\vec{c}, \vec{y})$ since $\alpha$ is quantifier-free and $\mfa \vDash \exists \vec{y}\alpha(\vec{a}, \vec{y})$.
    Since $\mfb$ is e.c.\ and $\mfb$ embeds in $\mfc$, we have $\mfb \vDash \exists \vec{y} \alpha(\vec{b}, \vec{y})$, and we are done.

    Now suppose $\mfb \vDash T^*$. Then clearly $\mfb \vDash T$.
    To see that $\mfb$ is e.c.~for $T$, take any $\mfc \in \Mod(T)$ in which $\mfb$ embeds and take any quantifier-free $\alpha(\vec{x}, \vec{y})$ and $\vec{b} \in \mfb$ such that $\mfc \vDash \exists \vec{y}\alpha(\vec{b}, \vec{y})$.
    Then $T^*$ contains $\forall\vec{x}(\varphi_{\mfc, \vec{b}}(\vec{x}) \to \exists \vec{y}\alpha(\vec{x}, \vec{y}))$, which $\mfb$ satisfies. 
    Now $\mfb \vDash \varphi_{\mfc, \vec{b}}(\vec{b})$ since $\mfc$ satisfies it, it is universal, and $\mfb$ is a submodel of $\mfc$.
    Thus, $\mfb \vDash \exists \vec{y}\alpha(\vec{b}, \vec{y})$.
\end{proof}
We now apply the general theory to actuality algebras.
By definition, the first-order theory of actuality algebras is axiomatized by universal sentences.
It is also finitely presentable since the variety of actuality algebras is locally finite.
To see local finiteness, use the duality with descriptive actuality frames described below, where $\mff$ and $\mfg$ are interpreted by $r[X]$ and $r^{-1}[X]$, respectively.
Each component has a reflexive point and a set of irreflexive points mapping to it.
Given a finite tuple $\vec{p} = (p_1,\dots,p_n)$ of generators, put $d := \mff(1)$, which denotes the set of reflexive points, and let $\chi_\epsilon$ be the Boolean conjunction specifying the truth values $\epsilon \in \{0,1\}^n$ of $\vec{p}$.
Consider the following finite list of tests:
\begin{itemize}
    \item $d$, stating whether the current point is reflexive;
    \item $p_i$ and $\mfg(p_i)$ for $1 \le i \le n$, stating the truth values at the current point and its actual point;
    \item $\mfg(\mff(\lnot d \land \chi_\epsilon))$ for each $\epsilon \in \{0,1\}^n$, stating whether some irreflexive point in the component has truth values $\epsilon$.
\end{itemize}
An induction on terms shows that these tests determine the truth of every term in $\vec{p}$.
The Boolean cases are immediate, and $\mfg$ evaluates its argument at the actual point, whose test values are determined by those at the current point.
For $\mff$, its value is false at an irreflexive point; at a reflexive point, its value is true exactly when its argument is true there or at an irreflexive point in the component.
The listed tests determine the test values at each such point and which truth value combinations occur there.
Thus every term in $\vec{p}$ is equivalent to a Boolean combination of finitely many tests, proving local finiteness.
To describe the quantifier-free type of a finite tuple $\vec{a}$, it therefore suffices to state the equations and inequations between a finite list of representative terms evaluated at $\vec{a}$.
This gives the formula required for finite presentability.

To show that this variety has the amalgamation property and to show that doubly atomless actuality algebras are e.c., we more intensely utilize this dual perspective.

\begin{definition}
    \noindent A \emph{descriptive actuality frame} is a pair $\mathbf{F} = (S, r)$ where $S$ is a Stone space and $r: S \to S$ is a function such that:
    \begin{itemize}
        \item if $X$ is clopen, then both $r[X]$ and $r^{-1}[X]$ are also clopen;
        \item $r^{-1}[\{s\}]$ is closed for all $s \in S$;
        \item $r(r(s)) = r(s)$ for all $s \in S$.
    \end{itemize}
    Intuitively, $r(s)$ is the ``actual world'' of $s$.
    We also define the following notions for $\mathbf{F}$:
    \begin{itemize}
        \item The set $@ = r[S]$, which is clopen and is also the set $\{s \in S \mid r(s) = s\}$ of reflexive points.
        \item The equivalence relation $\sim$ on $S$ by $s \sim t$ iff $r(s) = r(t)$. When we speak of the equivalence class of some $s \in S$, denoted $|s|_\sim$, we always mean the one generated by this $\sim$.
        \item The function $r^{na}: s \mapsto r^{-1}[\{r(s)\}] \setminus \{r(s)\}$ assigning to $s$ the set of non-actual worlds sharing the same actual world as $s$.
    \end{itemize}
    When we have a subscripted $\mathbf{F}_i$, the corresponding notations are $r_i$, $@_i$, $\sim_i$, and $r^{na}_i$.
\end{definition}
By standard duality theory for (tense) modal algebras, the category of actuality algebras under homomorphisms is dually equivalent to the category of descriptive actuality frames under (tense) p-morphisms, defined below.
\begin{definition}
    Let $\mathbf{F}_1 = (S_1, r_1)$ and $\mathbf{F}_2 = (S_2, r_2)$ be two descriptive actuality frames.
    A function $f$ from $S_1$ to $S_2$ is a \emph{p-morphism} from $\mathbf{F}_1$ to $\mathbf{F}_2$ if:
    \begin{itemize}
        \item $f$ is a continuous function from $S_1$ to $S_2$;
        \item $f(r_1(s)) = r_2(f(s))$ for all $s \in S_1$;
        \item if $r_2(u) = f(s)$, then there is $u' \in S_1$ such that $r_1(u') = s$ and $f(u') = u$; in other words, $f[r^{-1}_1[\{s\}]] \supseteq r^{-1}_2[\{f(s)\}]$.
    \end{itemize}
\end{definition}
While the above definition is the one that can be read off of duality theory, it is not convenient in this context.
We simplify it by the following easy lemma.
\begin{lemma}
    Let $\mathbf{F}_1 = (S_1, r_1)$ and $\mathbf{F}_2 = (S_2, r_2)$ be two descriptive actuality frames. 
    A function $f$ from $S_1$ to $S_2$ is a p-morphism from $\mathbf{F}_1$ to $\mathbf{F}_2$ iff:
    \begin{itemize}
        \item $f$ is continuous;
        \item $f[@_1] \subseteq @_2$;
        \item for any $s \in @_1$, $f[r^{na}_1(s)] = r^{na}_2(f(s))$.
    \end{itemize}
\end{lemma}

Now we show that the theory of actuality algebras has the amalgamation property.
By duality, since congruences correspond to closed sets that are also closed under $r$ and $r^{-1}$, the duals of subdirectly irreducible actuality algebras are descriptive actuality frames with just one equivalence class under $\sim$, where the $@$ set must be a singleton.
This class of algebras is closed under isomorphisms and subalgebras, since a surjective p-morphic image of a one-component frame still has one component.
Using Theorem~9 of \citealt{metcalfeAmalgamationInterpolationOrdered2014}, it therefore suffices to show that these algebras can be amalgamated.\footnote{
    There is a technical side condition to verify.
    In terms of descriptive frames, it amounts to this:
    for any descriptive actuality frames $\mathcal{F}_1$ and $\mathcal{F}_2$ with a surjective p-morphism $f$ from $\mathcal{F}_1$ to $\mathcal{F}_2$ and any point-generated subframe $\mathcal{G}_2$,
    there is a point-generated subframe $\mathcal{G}_1$ of $\mathcal{F}_1$ such that for every two clopens $X$ and $Y$ of $\mathcal{F}_2$, their restrictions to $\mathcal{G}_2$ are equal iff the restrictions of $f^{-1}[X]$ and $f^{-1}[Y]$ to $\mathcal{G}_1$ are equal.
    Take any reflexive point $a_1$ mapped by $f$ to the reflexive point $a_2$ generating $\mathcal{G}_2$, and let $\mathcal{G}_1$ be the subframe generated by $a_1$.
    Then $f$ maps $\mathcal{G}_1$ onto $\mathcal{G}_2$, which proves the required equivalence.
    }
\begin{lemma}
    The theory of actuality algebras has the amalgamation property.
\end{lemma}
\begin{proof}
    By duality, suppose we have surjective p-morphisms $f_1$ from $\mathbf{F}_1 = (S_1, r_1)$ to $\mathbf{F}_0 = (S_0, r_0)$ and $f_2$ from $\mathbf{F}_2 = (S_2, r_2)$ to $\mathbf{F}_0$.
    As we commented above, we may assume that all of $@_0$, $@_1$, $@_2$ are singletons.
    Write them as $\{a_0\}$, $\{a_1\}$, and $\{a_2\}$ respectively.
    Then $f_1(a_1) = f_2(a_2) = a_0$, and $f_1$ maps $S_1 \setminus \{a_1\}$ surjectively to $S_0 \setminus \{a_0\}$, and similarly for $f_2$.
    Now we form the fibered product $\mathbf{F}_3 = (S_3, r_3)$ where:
    \begin{itemize}
        \item $S_3 = \{(u, v) \in S_1 \times S_2 \mid f_1(u) = f_2(v)\}$ with the topology inherited from the product topology in $S_1 \times S_2$;
        \item for any $(u, v) \in S_3$, since $f_1(u) = f_2(v)$ and $f_1, f_2$ are p-morphisms, $f_1(r_1(u)) = f_2(r_2(v))$.
            Thus, let $r_3((u, v)) = (r_1(u), r_2(v))$.
    \end{itemize}
    The p-morphisms from $\mathbf{F}_3$ to $\mathbf{F}_1$ and $\mathbf{F}_2$ are also easy to define: let $f_{31}$ be projection to the first coordinate, and $f_{32}$ be projection to the second coordinate.
    From the general theory of Stone spaces, $S_3$ is a Stone space and $f_{31}$ and $f_{32}$ are continuous.

    To see that $\mathbf{F}_3$ is a descriptive actuality frame, note first that $@_3 = \{(a_1, a_2)\}$, and $r_3$ behaves as required.
    In particular, all the topological requirements for $\mathbf{F}_3$ are almost trivial to verify.
    For example, $r_3[X]$ is either empty or $\{(a_1, a_2)\}$. The latter is clopen since it is the intersection of $\{a_1\} \times S_2$ and $S_1 \times \{a_2\}$ in $S_1 \times S_2$, which are clopens since $\{a_1\}$ and $\{a_2\}$ are clopens of their respective spaces.

    The most important point to make in this proof is that $f_{31}$ and $f_{32}$ satisfy the requirement that they map irreflexive points surjectively to irreflexive points: $f_{31}[S_3 \setminus @_3] = S_1 \setminus @_1$ and similarly for $f_{32}$.
    Take any $u \in S_1 \setminus \{a_1\}$.
    Then $f_1(u) \in S_0 \setminus \{a_0\}$.
    Since $f_2$ is a p-morphism, it maps $S_2 \setminus \{a_2\}$ surjectively to $S_0 \setminus \{a_0\}$.
    So there is $v \in S_2 \setminus \{a_2\}$ such that $f_2(v) = f_1(u)$.
    Then $(u, v) \in S_3 \setminus \{(a_1, a_2)\}$ and $f_{31}((u, v)) = u$.
    A symmetric argument shows that $f_{32}$ satisfies the requirement.
\end{proof}

We now work towards showing that doubly atomless actuality algebras are e.c.\ for actuality algebras.
Since the variety of actuality algebras is locally finite, reading from the definition of e.c.\ algebras, we obtain the following alternative sufficient criterion for e.c.\ algebras.
\begin{lemma}\label{lem:alternative-e-c}
    Let $\mfb$ be an actuality algebra.
    Suppose for every finite tuple $\vec{b}$ of $\mfb$ with $\langle \vec{b} \rangle_{\mfb}$ being the subalgebra of $\mfb$ generated by $\vec{b}$, and for every finite actuality algebra $\mfc$ of which $\langle \vec{b} \rangle_{\mfb}$ is a proper subalgebra, there is an embedding $h: \mfc \to \mfb$ fixing $\vec{b}$ pointwise.
    Then $\mfb$ is e.c.\ for actuality algebras.
\end{lemma}
\begin{proof}
    This is a direct consequence of the definition of e.c.\ algebras and the fact that the variety of actuality algebras is locally finite.
    Let $\mfd$ be an actuality algebra of which $\mfb$ is a subalgebra, and let $\exists \vec{y} \alpha(\vec{b}, \vec{y})$ be an existential sentence with parameters $\vec{b}$ in $\mfb$ that is true in $\mfd$.
    Then there is a tuple $\vec{d}$ of $\mfd$ such that $\alpha(\vec{b}, \vec{d})$ is true in $\mfd$.
    If every entry of $\vec{d}$ lies in $\mfb$, we are done, so suppose that some entry does not.
    Let $\mfc$ be the subalgebra of $\mfd$ generated by $\vec{b}$ and $\vec{d}$.
    Then $\mfc$ is finite since the variety of actuality algebras is locally finite, and $\langle \vec{b} \rangle_{\mfb}$ is a proper subalgebra of $\mfc$ since some entry of $\vec{d}$ is not in $\mfb$.
    By the assumption of the lemma, there is an embedding $h: \mfc \to \mfb$ fixing $\vec{b}$ pointwise.
    Then $\alpha(\vec{b}, h(\vec{d}))$ is true in $\mfb$, and thus $\mfb \vDash \exists \vec{y} \alpha(\vec{b}, \vec{y})$.
\end{proof}
We now study the structure of surjective p-morphisms between finite descriptive actuality frames, which are dual to embeddings between finite actuality algebras.
\begin{lemma}
    Let $f$ be a surjective p-morphism from $\mathbf{F}_1 = (S_1, r_1)$ to $\mathbf{F}_2 = (S_2, r_2)$, both finite.
    Then $f$ can be factored into a sequence of surjective p-morphisms of the following two types:
    \begin{itemize}
        \item[(Type 1)] merging two points in some $r^{na}_1(s)$;
        \item[(Type 2)] merging two $a, a' \in @_1$ and their corresponding $r^{na}_1(a)$ and $r^{na}_1(a')$ one-to-one.
    \end{itemize}
\end{lemma}
\begin{proof}
    Given a surjective p-morphism $f$ from $\mathbf{F}_1$ to $\mathbf{F}_2$, finiteness ensures that it is enough to show that if there are $x \not= y \in S_1$ such that $f(x) = f(y)$, then we can construct a finite descriptive actuality frame $\mathbf{F}_3$ and surjective p-morphisms $f_{13}$ from $\mathbf{F}_1$ to $\mathbf{F}_3$ and $f_{32}$ from $\mathbf{F}_3$ to $\mathbf{F}_2$ such that their composition is $f$ and $f_{32}$ is of one of the types mentioned in the lemma.

    So suppose $f$ is not injective.
    We consider two cases: that $f$ is injective on $@_1$ and that $f$ is not injective on $@_1$.
    In the first case, there are $x \not= y \in S_1 \setminus @_1$ such that $f(x) = f(y)$.
    Then $r_1(x) = r_1(y)$, and thus $x, y \in r_1^{na}(a)$ where $a = r_1(x) = r_1(y)$.
    Also let $b = f(x) = f(y)$.
    We construct $\mathbf{F}_3 = (S_3, r_3)$ as follows:
    \begin{itemize}
        \item $S_3 = S_2 \times \{1\} \cup \{(b, 2)\}$;
        \item $r_3((s, \cdot)) = (r_2(s), 1)$.
    \end{itemize}
    In other words, $\mathbf{F}_3$ is obtained by splitting $b$ into $(b, 1)$ and $(b, 2)$.
    Let $f_{32}$ be the projection function to the first coordinate, which is clearly a tense p-morphism of the first type mentioned in the lemma.
    $f_{13}$ is defined by
    \begin{align*}
        f_{13}(s) = \begin{cases}
            (f(s), 1) & \text{if } s \in S_1 \setminus \{y\}, \\
            (b, 2) & \text{if } s = y.
        \end{cases}
    \end{align*}
    Since $f$ is injective on $@_1$, only the component of $a$ maps to the component of $b$.
    The points $x$ and $y$ supply both copies of $b$, while all other points retain their images.
    Thus $f_{13}$ is a surjective p-morphism.
    Clearly $f = f_{32} \circ f_{13}$, so we are done with the case when $f$ is injective on $@_1$.

    Now suppose $f$ is not injective on $@_1$.
    Then there are $a \not= a' \in @_1$ such that $f(a) = f(a')$.
    Let $b = f(a) = f(a')$.
    We construct $\mathbf{F}_3 = (S_3, r_3)$ as follows:
    \begin{itemize}
        \item $S_3 = S_2 \times \{1\} \cup r_2^{-1}[\{b\}] \times \{2\}$;
        \item $r_3((s, i)) = (r_2(s), i)$.
    \end{itemize}
    In other words, $\mathbf{F}_3$ is obtained by duplicating the equivalence class of $b$.
    Again, $f_{32}$ is the projection function to the first coordinate, which is clearly a tense p-morphism of the second type mentioned in the lemma.
    For $f_{13}$, we define it by
    \begin{align*}
        f_{13}(s) = \begin{cases}
            (f(s), 1) & \text{if } r_1(s) \not= a', \\
            (f(s), 2) & \text{if } r_1(s) = a'.
        \end{cases}
    \end{align*}
    It is routine to verify that $f_{13}$ is a surjective p-morphism and $f =   f_{32}\circ f_{13}$.
\end{proof}

\begin{theorem}
    Every doubly atomless actuality algebra $\mfb = (B, \mff, \mfg)$ is e.c.
\end{theorem}
\begin{proof}
    The trivial algebra is e.c.\ since it has no nontrivial extension, so suppose $\mfb$ is nontrivial.
    By duality and Lemma \ref{lem:alternative-e-c}, we show that if there is a surjective p-morphism $f_{12}$ from the dual frame $\mathbf{F}_1 = (S_1, r_1)$ of $\mfb$ to a finite descriptive actuality frame $\mathbf{F}_2 = (S_2, r_2)$ and there is a surjective p-morphism $f_{32}$ of type 1 or 2 from $\mathbf{F}_3$ to $\mathbf{F}_2$, then there is a surjective p-morphism $f_{13}$ from $\mathbf{F}_1$ to $\mathbf{F}_3$ such that $f_{12} =  f_{32}\circ f_{13}$.

    Suppose $f_{32}$ is of type 1 with the two merged points in $S_3$ being $x$ and $y$.
    For convenience, we take $b = f_{32}(x) = f_{32}(y)$ and $S_3$ to be the disjoint union of $S_2 \setminus \{b\}$ and $\{x, y\}$.
    Recall that in this case $b \not\in @_2$ and $x, y \not\in @_3$, while $r_2(b) = r_3(x) = r_3(y)$.
    To define $f_{13}$, first apply the second double atomlessness condition to $Z := f_{12}^{-1}[\{b\}]$, which is a clopen subset of $S_1$ and must be disjoint from $r_1[Z]$, since $b \not\in @_2$ and thus $Z \subseteq S_1 \setminus @_1$ while $r_1[Z] \subseteq @_1$. This results in a clopen $X$ such that $r_1[Z \cap X] = r_1[Z \setminus X] = r_1[Z]$, which also means that $Z \cap X, Z \setminus X$ are non-empty, since $Z$ and thus $r_1[Z]$ are non-empty.
    Define $f_{13}$ by
    \begin{align*}
        f_{13}(s) = \begin{cases}
            f_{12}(s) & \text{if } s \not\in Z, \\
            x & \text{if } s \in Z \cap X, \\
            y & \text{if } s \in Z \setminus X.
        \end{cases}
    \end{align*}
    $f_{13}$ is continuous since the preimage of any single point is a clopen.
    $f_{13}$ maps $@_1$ surjectively to $@_3$ since $@_3 = @_2$ and when restricted to $@_1$, $f_{13}$ is equal to $f_{12}$.
    $f_{13}$ also maps $S_1 \setminus @_1$ surjectively to $S_3 \setminus @_3$ since both $x$ and $y$ are covered.
    To see that $f_{13}$ is a p-morphism, take any $a \in @_1$.
    We need to verify that $f_{13}[r_1^{na}(a)] = r_3^{na}(f_{13}(a))$.
    If $a \not\in r_1[Z]$, or equivalently if $f_{12}(a) \not= r_2(b)$, then this follows from the assumption that $f_{12}$ is a p-morphism and that $f_{13}$ is identical to $f_{12}$ on $r_1^{na}(a)$.
    If $a \in r_1[Z]$, then $r_3^{na}(f_{13}(a)) = r_2^{na}(f_{13}(a)) \setminus \{b\} \cup \{x, y\}$.
    Since both $r_1[Z \cap X]$ and $r_1[Z \setminus X]$ are equal to $r_1[Z]$, $a$ is in both images, meaning that $r_1^{na}(a)$ intersects both $Z \cap X$ and $Z \setminus X$.
    This shows precisely that $f_{13}$ maps $r_1^{na}(a)$ surjectively to $r_3^{na}(f_{13}(a))$.

    Now suppose $f_{32}$ is of type 2.
    For convenience, we take $S_3$ to be the disjoint union of $S_2$ and an isomorphic copy of $r_2^{-1}[\{a\}]$ for some $a \in @_2$.
    The elements of the isomorphic copy are denoted by $x'$ for each $x \in r_2^{-1}[\{a\}]$.
    To define $f_{13}$, apply the first double atomlessness condition to $Z := f_{12}^{-1}[\{a\}]$, which is a clopen subset of $S_1$ contained in $@_1$, and get a non-empty clopen $X$ that is a strict subset of $Z$.
    Now define $f_{13}$ by
    \begin{align*}
        f_{13}(s) = \begin{cases}
            f_{12}(s) & \text{if } s \not\in r_1^{-1}[Z], \\
            x & \text{if } f_{12}(s) = x \text{ and } s \in r_1^{-1}[X], \\
            x' & \text{if } f_{12}(s) = x \text{ and } s \in r_1^{-1}[Z \setminus X].
        \end{cases}
    \end{align*}
    The general picture here is that we not only split $Z = f_{12}^{-1}[\{a\}]$ into two clopens $X$ and $Z \setminus X$, but also split $f_{12}^{-1}[\{b\}]$ for each $b \in r_2^{na}(a)$ into $f_{12}^{-1}[\{b\}] \cap r_1^{-1}[X]$ and $f_{12}^{-1}[\{b\}] \cap r_1^{-1}[Z \setminus X]$.
    The splits are non-trivial since, given that $f_{12}$ is a p-morphism, for any $s \in Z$ and any $b \in r_2^{na}(a)$, there is a $t \in r_1^{-1}(s)$ (in fact, $r_1^{na}(s)$) such that $f_{12}(t) = b$.
    It is then easy to verify that $f_{13}$ is a surjective p-morphism and $f_{12} = f_{32}\circ f_{13}$.
\end{proof}

\begin{theorem}
    For any formula $\varphi$ consistent in $\LOGDATL$, there is a complete e.c.\ actuality algebra $\mfb$ and a valuation $\nu$ on it such that $\tset{\varphi}^{\nu} \not= 0$.
    Hence $\LOGDATL$ is complete with respect to doubly atomless possibility frames with actuality.
\end{theorem}
\begin{proof}
    Suppose $\varphi$ is consistent in $\LOGDATL$.
    By our work in Section \ref{sec:henkin-Lindenbaum}, take $\mfb = (B, \mff, \mfg)$ to be a quantifiable doubly atomless actuality algebra and a valuation $\nu$ on it such that $c := \tset{\varphi}^{\nu} \not= 0$.
    With $\vec{b} = (\nu(p))_{p \in \free(\varphi)}$, $\mfb\models \gamma_{\varphi}[\vec{b}, c]$.
    Consider the MacNeille completion $\mfb^{mc} = (B^{mc}, \mff^{mc}, \mfg^{mc})$ of $\mfb$, which is also doubly atomless since the possibility frame obtained by removing the $0$ element from $\mfb$ is clearly doubly atomless, and $\mfb^{mc}$ is the actuality algebra of this possibility frame using its regular opens, so it is doubly atomless by Lemma \ref{lem:atomlessness-preserved}.
    Then, both $\mfb$ and $\mfb^{mc}$ are e.c., and since the theory of e.c.\ actuality algebras is model complete, $\mfb^{mc}$ is an elementary extension of $\mfb$.
    Thus, $\mfb^{mc}\models \gamma_{\varphi}[\vec{b}, c]$, and hence $\tset{\varphi}^{\nu} \not= 0$.
\end{proof}

\section{The logic of possibility frames with atomic actuality}
\label{sec:LOGRA-axiomatization}

In this appendix, we sketch a proof that $\LOGRA$ (defined in Table \ref{table:LOGRA}) axiomatizes the logic of possibility frames with atomic actuality.
Details can be filled in largely following the strategy of the previous appendix.

First, we consider the algebraic semantics of $\LOGRA$ based on Boolean algebras with a distinguished atomic element, where the denotation of $\mathsf{A}\varphi$ is the top element if the denotation of $\varphi$ is above the distinguished atom and is the bottom element otherwise.
It is clear that the complete members of these algebras are the algebraic counterparts of possibility frames with atomic actuality.
So, our goal is to show that for any formula $\varphi$ consistent in $\LOGRA$, there is a complete Boolean algebra with a distinguished atom such that $\varphi$ is satisfiable in this algebra.

By the Henkin-Lindenbaum algebra construction in Section \ref{sec:henkin-Lindenbaum}, $\varphi$ is satisfiable in a quantifiable Boolean algebra $B$ with a distinguished atom $a$, which is obtained by the denotation of $\textsf{@} = \forall p (\mathsf{A}p \to p)$ and is atomic.
Also important is that the formula $\exists p (p \land W(p))$ has a denotation, and its denotation must be the join of the atoms of $B$.
This means that the Boolean algebra $B$ is separable, and using the Tarski invariants for Boolean algebras, $B$ is elementarily equivalent to its MacNeille completion $B^{mc}$ (or any complete Boolean algebra with the same number of atoms and an atomless part iff $B$ has an atomless part).
The satisfiability of $\varphi$ on a Boolean algebra with a distinguished atom amounts to the truth of a first-order formula $\psi$ on the Boolean algebra where $\psi$ is of the form
\begin{align*}
    \exists x (atom(x) \land \exists \vec{p} \exists q (\gamma_{x, \varphi}(\vec{p}, q) \land q \not= 0)),
\end{align*}
where $\gamma_{x, \varphi}(\vec{p}, q)$ is defined similarly to the formula in Lemma \ref{lem:first-order-translation} with the clause for $\mathsf{A}$ being
\begin{align*}
    \gamma_{x,\mathsf{A}\chi}(\vec{p}, q) := \exists q_0\bigl(\gamma_{x,\chi}(\vec{p}, q_0) \land (x \le q_0 \to q = 1) \land (x \not\le q_0 \to q = 0)\bigr),
\end{align*}
while $atom(x)$ is the first-order formula stating that $x$ is an atom:
\begin{align*}
    atom(x) := \lnot (x = 0) \land \forall y\bigl((y \le x) \to ((y = 0) \lor (y = x))\bigr).
\end{align*}
Now that $B$ and $B^{mc}$ are elementarily equivalent, $\psi$ is also true in $B^{mc}$, and hence $\varphi$ is satisfiable in $B^{mc}$ with a distinguished atom $a'$ (obtained by the first existential quantifier of $\psi$).
Thus, $\varphi$ is satisfiable in a possibility frame with atomic actuality.

\section{The logic of possibility frames with propositional contingentism}\label{sec:p-c-completeness}

In this appendix, we prove that the system $\LOGCONT$ in Table~\ref{table:axioms} axiomatizes the formulas valid on all possibility frames under the semantics with propositional contingentism.
The general strategy is the same as the other cases: given a consistent formula, we first build a canonical model for it.
This model may not arise from a possibility frame, but it is semantically equivalent to a model that arises from a possibility frame.
Here is an outline of this strategy applied to the current setting:
\begin{itemize}
    \item In Section \ref{sec:properties-of-vw-fields}, we show that all fields of sets of the form $\VW(S, \sqsubseteq)$ are differentiated, semi-separable, and virtually atomless, which correspond to the validity of the axioms (DIFF), (SSEP), and (VATL). This also completes the soundness proof of $\LOGCONT$.
    \item In Section \ref{sec:semantic-equivalences-between-fields-of-sets}, we define back-and-forth equivalences between fields of sets.
        They are essentially EF-games where we treat fields of sets as models for a two-sorted first-order language, with a sort of worlds and a sort of sets.
        Back-and-forth equivalent fields of sets are shown to be semantically equivalent for~$\lpiba$.
    \item Our next goal is to produce an invariant for differentiated, semi-separable, and virtually atomless fields of sets, so that any two such fields of sets sharing the same invariant are back-and-forth equivalent.
        Section \ref{sec:structural-lemmas} proves several important structural lemmas, and the invariant is presented in Section \ref{sec:equivalences-between-special-fields}.
        As a consequence, any formula satisfiable on a differentiated, semi-separable, and virtually atomless field of sets is also satisfiable on some $\VW(S, \sqsubseteq)$.
    \item Finally, Section \ref{sec:completeness-proof} completes the proof by constructing the canonical field of sets for a given consistent formula, which has the three special properties.
\end{itemize}
The proof strategy in Sections \ref{sec:semantic-equivalences-between-fields-of-sets}, \ref{sec:structural-lemmas}, and \ref{sec:equivalences-between-special-fields} is fairly standard in the monadic second-order logic literature (cf.~Chapter 1 of \citealt{blumensathMSO}, as well as \citealt{thomasEhrenfeuchtGamesComposition1997}, \citealt{makowskyAlgorithmicUsesFeferman2004}, \citealt{blumensathLogicalTheoriesCompatible2008}).
We could not find any directly citable results, however, because our language is neither full monadic second-order logic, where the set variables range over all subsets, nor ordinary first-order logic of Boolean algebras, since we also have world variables.

\subsection{Special properties of fields of sets generated from possibility frames}
\label{sec:properties-of-vw-fields}

While it is an interesting question to characterize those fields of sets $(U, \cp)$ that are generated from a possibility frame $(S, \sqsubseteq)$, for the purpose of showing that our proposed logic is complete, we only need to focus on the following properties.
\begin{definition}\label{def:properties-of-fields}
    Given a field of sets $(U, \cp)$, an \emph{atom} of $\cp$ is a nonempty $X \in \cp$ such that every $Y \subseteq X$ in $\cp$ is either $\varnothing$ or $X$ itself.
    $A_\cp$ is the union of all atoms of $\cp$, and $\overline{A}_\cp$ is the least upper bound of $A_\cp$ in $\cp$ (if it exists). 

    A field of sets $(U, \cp)$ is
    \begin{itemize}
        \item \emph{differentiated} if for any $u \not= v \in U$, there is $X \in \cp$ such that $u \in X$ and $v \not \in X$;
        \item \emph{separable} if $A_\cp \in \cp$;
        \item \emph{semi-separable} if $\overline{A}_\cp$ exists;
        \item \emph{atomic} if $A_\cp = U$;
        \item \emph{atomless} if $A_\cp = \varnothing$;
        \item \emph{virtually atomless} if for any $X \in \cp$ such that $X \not\subseteq A_\cp$, there is $Y \in \cp$ such that both $X \cap Y, X \setminus Y \not\subseteq A_\cp$.
    \end{itemize}
\end{definition}
\begin{proposition}
    For any possibility frame $(S, \sqsubseteq)$, $\VW(S, \sqsubseteq)$ is differentiated, semi-separable, and virtually atomless.
\end{proposition}
\begin{proof}
    Let $(U, \cp) = \VW(S, \sqsubseteq)$.
    For any $u \not= u' \in U$, since they are ultrafilters of $\mathsf{RO}(S, \sqsubseteq)$, there is $X \in \mathsf{RO}(S, \sqsubseteq)$ such that $X \in u$ and $X \not\in u'$.
    Then $\widehat{X} \in \cp$, $u \in \widehat{X}$, and $u' \not\in \widehat{X}$.
    This shows that $(U, \cp)$ is differentiated.

    For semi-separability, since $\mathsf{RO}(S, \sqsubseteq)$ is a complete Boolean lattice, there is a join $X$ of all atoms of $\mathsf{RO}(S, \sqsubseteq)$ in $\mathsf{RO}(S, \sqsubseteq)$.
    Since $\widehat{\,\cdot\,}$ is an isomorphism between the Boolean lattices $(\mathsf{RO}(S, \sqsubseteq), \subseteq)$ and $(\cp, \subseteq)$, the atoms of $\cp$ precisely come from the atoms of $\mathsf{RO}(S, \sqsubseteq)$ using $\widehat{\,\cdot\,}$.
    Then $A_\cp \subseteq \widehat{X}$, since for any $a \in A_\cp$, by definition, there is an atom $Z$ of $\mathsf{RO}(S, \sqsubseteq)$ such that $a \in \widehat{Z}$, and $\widehat{Z} \subseteq \widehat{X}$, $X$ being the join of the atoms of $\mathsf{RO}(S, \sqsubseteq)$.
    On the other hand, if $A_\cp \subseteq \widehat{Y}$ for some $Y \in \mathsf{RO}(S, \sqsubseteq)$, then for any atom $Z$ of $\mathsf{RO}(S, \sqsubseteq)$, $\widehat{Z} \subseteq A_\cp \subseteq \widehat{Y}$. This makes $Y$ an upper bound of the atoms of $\mathsf{RO}(S, \sqsubseteq)$, and then $X \subseteq Y$, and $\widehat{X} \subseteq \widehat{Y}$.
    So $\widehat{X}$ is the least upper bound of $A_\cp$ in $\cp$.

    For virtual atomlessness, we first note the following chain of equivalences:
    \begin{itemize}
        \item $u \in A_\cp$ iff $\{u\} \in \cp$ by differentiation.
        \item $\{u\} \in \cp$ iff there is a regular open $X$ such that $\widehat{X} = \{u\}$ by definition.
        \item A regular open $X$ of $(S, \sqsubseteq)$ belongs to exactly one ultrafilter implied by $(S, \sqsubseteq)$ iff there is a minimal possibility $s$ of $(S, \sqsubseteq)$ such that $X = \{s\}$.
    \end{itemize}
    The third equivalence needs some explanation.
    For the right-to-left direction, we can extend $\{s\}$ to a maximal chain, in which $s$ will be the minimal element.
    Then $u = \{X \in \mathsf{RO}(S, \sqsubseteq) \mid \{s\} \subseteq X\}$ is an implied ultrafilter using this maximal chain.
    Since $\{s\}$ is a singleton, any ultrafilter containing $\{s\}$ must be identical to $u$.
    For the other direction, suppose $X$ belongs to exactly one implied ultrafilter.
    Then $X$ is nonempty. If it contains distinct $s,t$, we may assume $s\not\sqsubseteq t$ by antisymmetry.
    By separativity, there is $t_1\sqsubseteq s$ incompatible with $t_2:=t$.
    Since $X$ is downward closed, $\dar t_1,\dar t_2\subseteq X$.
    For both $i = 1, 2$, extend $\{t_i\}$ to a maximal chain $C_i$ and then obtain an ultrafilter $u_i$ extending $\{\dar c\mid c \in C_i\}$, which has the finite intersection property.
    Then $u_i\in U$ and $X\in u_i$, while $u_1\ne u_2$ since $\dar t_1\in u_1\setminus u_2$, a contradiction.
    Hence $X=\{s\}$ for some $s$, and downward closure makes $s$ minimal.
    Combining the above three equivalences, we see that elements $u \in A_\cp$ are in one-to-one correspondence with minimal possibilities in $(S, \sqsubseteq)$, and the correspondence is given by mapping minimal possibilities $s$ to $u_s = \{X \in \mathsf{RO}(S, \sqsubseteq) \mid X \supseteq \{s\}\}$.

    Now we prove that $(U, \cp)$ is virtually atomless.
    Take any $X \in \mathsf{RO}(S, \sqsubseteq)$ such that $\widehat{X} \not\subseteq A_\cp$.
    Call a possibility $s \in S$ \emph{atomless} if there are no minimal possibilities in $\dar s$.
    We consider two cases. 

    \emph{$X$ contains an atomless possibility $s$.}
    Observe that for every atomless $t \in S$, $\widehat{\dar t} \not\subseteq A_\cp$.
    In fact, $\widehat{\dar t}$ is disjoint from $A_\cp$, because otherwise there would be a minimal possibility $t_0$ such that $\widehat{\{t_0\}} \subseteq \widehat{\dar t}$ and thus $t_0 \sqsubseteq t$, contradicting that $t$ is atomless.
     Also, $\dar s$ has at least two incompatible and atomless $t_1, t_2$.
     We can then let $Y = \dar t_1$, and both $\widehat{X \cap Y}$ and $\widehat{X \cap \lnot Y}$ are not subsets of $A_\cp$.

    \emph{$X$ does not contain atomless possibilities.}
    In other words, for any $x \in X$, there is a minimal $a \in \dar x$.
    Let $X^{at}$ be the set of minimal possibilities of $S$ in $X$.
    Then $X$ is the regular open generated by $X^{at}$ (the smallest regular open extending $X^{at}$).
    By assumption, take a $u \in \widehat{X} \setminus A_\cp$ and any maximal chain $C$ of $(S, \sqsubseteq)$ such that $u$ contains all $\dar c$ for $c \in C$ ($u$ must be implied by $(S, \sqsubseteq)$).
    This chain $C$ must have no minimal element, since otherwise, the minimal element $s \in C$ is also minimal in $S$, and $\widehat{\dar s} = \widehat{\{s\}} = \{u\}$, making $u \in A_\cp$.
    Since for every $c \in C$, $\dar c$ is in $u$ and $X$ is in $u$, $\dar c \cap X$ is nonempty.
    Then for every $c \in C$, let $c^{at}$ be the set of minimal possibilities of $S$ in $\dar c \cap X$.
    This $c^{at}$ must also be nonempty since $\dar c \cap X$ is a nonempty regular open subset of $X$, and $X$ is generated from $X^{at}$, a set of minimal possibilities.
    Since $C$ is a maximal chain, $\bigcap_{c \in C} \dar{c}$ is empty, and thus so is $\bigcap_{c \in C} c^{at}$.
    By the axiom of choice, there is a decreasing and coinitial sequence $\{c_\alpha\}_{\alpha < \gamma}$ of elements of $C$, where $\gamma$ is a limit ordinal, and $c_{\alpha}^{at} \setminus c_{\alpha+1}^{at}$ is always non-empty.
    Let $Y^{at}_0 = \bigcup\{{c^{at}_{\alpha}} \setminus {c^{at}_{\alpha+1}} \mid \alpha \text{ is an even ordinal } < \gamma \}$, $Y^{at}_1 = c_0^{at} \setminus Y^{at}_0$, and let $Y_0$ and $Y_1$ be the regular opens generated by $Y^{at}_0$ and $Y^{at}_1$, respectively.
    Now note that $Y^{at}_0$ and $Y^{at}_1$ partition $c^{at}_0$. The nonempty successive differences at even and odd indices, together with coinitiality, show that both meet $\dar c$ for every $c\in C$.
    Thus, we can extend $\{\dar c \mid c \in C\} \cup \{Y_i\}$ to an ultrafilter $u_i$ for both $i = 0, 1$.
    They are both implied by $(S, \sqsubseteq)$ using the chain $C$, and $u_0 \in \widehat{X \cap Y_0}$ while $u_1 \in \widehat{X \cap Y_1} \subseteq \widehat{X \cap \lnot Y_0}$.
    They are also clearly not in $A_\cp$ since $C$ is a maximal chain without a minimal element, and thus no singleton regular open can be compatible with every $\dar c$ for $c \in C$.
\end{proof}
The following proposition is not necessary for the completeness proof, but we present it for more context.
\begin{proposition}
    Let $\mathcal{B}$ be a nontrivial complete Boolean algebra. Then its Stone dual $(U, \cp)$, where $U$ is the set of ultrafilters of $\mathcal{B}$ and $\cp = \{\{u \in U \mid b \in u\} \mid b \in \mathcal{B}\}$, is differentiated, semi-separable, and virtually atomless.
\end{proposition}
\begin{proof}
    For $b \in \mathcal{B}$, write $\widehat{b} := \{u \in U \mid b \in u\} \in \cp$.

    \smallskip
    \noindent\emph{Differentiation.}
    If $u \neq v$ are ultrafilters, pick $b \in u \setminus v$. Then $u \in \widehat{b}$ and $v \not\in \widehat{b}$.

    \smallskip
    \noindent\emph{Semi-separability.}
    The map $b \mapsto \widehat{b}$ is an order-isomorphism between $\mathcal{B}$ and $(\cp,\subseteq)$ (indeed, $b \le c$ iff $\widehat{b} \subseteq \widehat{c}$).
    Hence the atoms of $\cp$ correspond exactly to the atoms of $\mathcal{B}$.
    Moreover, if $a$ is an atom of $\mathcal{B}$, then $\widehat{a}$ is a singleton: any ultrafilter containing $a$ must be $\{b \in \mathcal{B} \mid a \le b\}$.
    Since $\mathcal{B}$ is complete, the join
    \[
        a^\ast := \bigvee \{a \in \mathcal{B} \mid a \text{ is an atom}\}
    \]
    exists, and $\widehat{a^\ast}$ is the least upper bound (under $\subseteq$) of the atoms of $\cp$.
    Thus $\overline{A}_\cp$ exists, i.e., $(U,\cp)$ is semi-separable.

    \smallskip
    \noindent\emph{Virtual atomlessness.}
    Let $A_\cp$ be the union of all atoms of $\cp$ (equivalently, the set of all atomic ultrafilters).
    We first record the following equivalence.

    \medskip
    \noindent\emph{Claim.} For $b \in \mathcal{B}$, $\widehat{b} \subseteq A_\cp$ iff $b \le a_1 \vee \cdots \vee a_n$ for some atoms $a_1,\dots,a_n$ of $\mathcal{B}$, allowing $n=0$ with empty join $0$.

    \noindent\emph{Proof of claim.}
    If $b \le a_1 \vee \cdots \vee a_n$, then any $u \in \widehat{b}$ contains $a_1 \vee \cdots \vee a_n$ and hence (by primeness for finite joins) $a_i \in u$ for some $i$, so $u$ is atomic and $\widehat{b} \subseteq A_\cp$.
    Conversely, if $\widehat{b} \subseteq A_\cp$, then $\widehat{b}$ is covered by the open sets $\{\widehat{a} \mid a \text{ an atom}\}$.
    The Stone space of $\mathcal{B}$ is compact and $\widehat{b}$ is clopen, so $\widehat{b}$ is compact; hence there are atoms $a_1,\dots,a_n$ with
    $\widehat{b} \subseteq \widehat{a_1} \cup \cdots \cup \widehat{a_n} = \widehat{a_1 \vee \cdots \vee a_n}$, which implies $b \le a_1 \vee \cdots \vee a_n$.
    This proves the claim.

    \medskip
    Now take $X = \widehat{b} \in \cp$ with $X \not\subseteq A_\cp$.
    By the claim, $b$ is not below any finite join of atoms.
    Let $\mathrm{At}(b) := \{a \mid a \text{ is an atom and } a \le b\}$ and let $j := \bigvee \mathrm{At}(b)$ (which exists by completeness).

    \smallskip
    \noindent\emph{Case 1: $\mathrm{At}(b)$ is infinite.}
    Partition $\mathrm{At}(b)$ into two disjoint infinite sets $\mathrm{At}_0,\mathrm{At}_1$ and let $c := \bigvee \mathrm{At}_0$.
    Then $c \le b$, so $b \wedge c = c$, and also $b \wedge \lnot c \ge \bigvee \mathrm{At}_1$.
    Neither $c$ nor $\bigvee \mathrm{At}_1$ can be below a finite join of atoms (since an atom below a finite join of atoms must be one of those finitely many atoms), so by the claim both $\widehat{b \wedge c}$ and $\widehat{b \wedge \lnot c}$ are not subsets of $A_\cp$.

    \smallskip
    \noindent\emph{Case 2: $\mathrm{At}(b)$ is finite.}
    Then $j$ is a finite join of atoms, so $b \not\le j$ and hence $r := b \wedge \lnot j \neq 0$.
    By construction, no atom lies below $r$; in particular $r$ is not an atom, so pick $d$ with $0 < d < r$ and set $c := d$.
    Then $b \wedge c = d \neq 0$ and $b \wedge \lnot c \ge r \wedge \lnot d \neq 0$.
    Since both $d$ and $r \wedge \lnot d$ have no atoms below them, neither can be below a finite join of atoms, so again by the claim both $\widehat{b \wedge c}$ and $\widehat{b \wedge \lnot c}$ are not subsets of $A_\cp$.

    \medskip
    In either case, letting $Y := \widehat{c} \in \cp$, we have that both
    $X \cap Y = \widehat{b \wedge c}$ and $X \setminus Y = \widehat{b \wedge \lnot c}$ are not subsets of $A_\cp$.
    Therefore $(U,\cp)$ is virtually atomless.
\end{proof}

\subsection{Semantic equivalences between fields of sets}
\label{sec:semantic-equivalences-between-fields-of-sets}
A \emph{field of sets with parameters of type $(l, r)$} is a tuple $(U, \cp, \vec{u}, \vec{X})$ where $l, r$ are natural numbers, $\vec{u} = (u_0, \dots, u_{l-1})$ is a sequence of elements of $U$, and $\vec{X} = (X_0, \dots, X_{r - 1})$ is a sequence of subsets of $U$, not necessarily in $\cp$.
We call them \emph{fields} (of type $(l, r)$) for simplicity.
Both $l$ and $r$ can be zero, and we will not explicitly write an empty sequence of parameters.
Thus, a field of sets $(U, \cp)$ is a field of sets with parameters of type $(0, 0)$.
The notation $\vec{x}x^*$ means appending $x^*$ to the sequence $\vec{x}$, while the notation $\vec{x}\vec{x}'$ means concatenating the two sequences $\vec{x}$ and $\vec{x}'$.
The set of entries appearing in the sequence $\vec{x}$ is denoted $\set(\vec{x})$.
We also follow the set-theoretical convention that $l = \{0, 1, \dots, l-1\}$.
\begin{definition}
    Let $(U, \cp, \vec{u}, \vec{X})$ and $(V, \cq, \vec{v}, \vec{Y})$ be fields of the same type $(l, r)$.
    They are \emph{$0$-equivalent} iff
    \begin{itemize}
        \item (world-harmony) for any $i, j < l$, $u_i = u_j$ iff $v_i = v_j$, and
        \item (set-harmony) for any $i < l$ and $j < r$, $u_i \in X_j$ iff $v_i \in Y_j$.
    \end{itemize}
    They are \emph{$(m+1)$-equivalent} iff
    \begin{itemize}
        \item (world-forth) for any $u' \in U$, there is $v' \in V$ such that $(U, \cp, \vec{u}u', \vec{X})$ and $(V, \cq, \vec{v}v', \vec{Y})$ are $m$-equivalent;
        \item (world-back) for any $v' \in V$, there is $u' \in U$ such that $(U, \cp, \vec{u}u', \vec{X})$ and $(V, \cq, \vec{v}v', \vec{Y})$ are $m$-equivalent;
        \item (set-forth) for any $X' \in \cp$, there is $Y' \in \cq$ such that $(U, \cp, \vec{u}, \vec{X}X')$ and $(V, \cq, \vec{v}, \vec{Y}Y')$ are $m$-equivalent;
        \item (set-back) for any $Y' \in \cq$, there is $X' \in \cp$ such that $(U, \cp, \vec{u}, \vec{X}X')$ and $(V, \cq, \vec{v}, \vec{Y}Y')$ are $m$-equivalent.
    \end{itemize}
    We write $(U, \cp, \vec u, \vec X) \equiv_m (V, \cq, \vec v, \vec Y)$ for their $m$-equivalence.
    Fields of different types are not $m$-equivalent for any $m$.
    Two fields are \emph{$\omega$-equivalent} if they are $m$-equivalent for every $m\in\mathbb{N}$.
\end{definition}
\begin{remark}
    The above definition is essentially the EF-game for a two-sorted logic where $U$ and $\cp$ are the two sorts.
    Thus, for each back-and-forth, the first (universal) quantifier represents the move by the spoiler while the second (existential) quantifier represents the move by duplicator.
    Since there are two sorts, in each round, the spoiler can choose to pick either a world or a set from either of the two structures being compared.
    The duplicator must respond by picking an object of the same sort in the other structure.
    The parameter lists record the picked objects, which are used in the final comparison when the game ends.
\end{remark}

Our goal is to show that $m$-equivalence preserves the truth of $\lpiba$ formulas of depth at most $m$, where depth is defined recursively as follows:
     \begin{align*}
         \begin{array}{lll}
         \dep(p) = 0 & \dep(\lnot\varphi) = \dep(\varphi) & \dep(\varphi \land \psi) = \max(\dep(\varphi), \dep(\psi)) \\
         \dep(\forall p \varphi) = \dep(\varphi) + 1 & \dep(\Box\varphi) = \dep(\varphi) + 1 & \dep(\mathsf{A}\varphi) = \dep(\varphi).
         \end{array}
     \end{align*}
To do this, we go through an alternative semantics.
\begin{definition}
    A \emph{positional assignment} $\pi$ for type $(l, r)$ is a partial function from $\PROP$ to $r \times \{\cup, \setminus\} \times l$.
    Here $\cup$ and $\setminus$ are the binary set-union and set-difference operations.
    We use $\pi(p)_i$ to denote the $i$-th component of $\pi(p)$.
    The semantics for $\lpiba$ based on fields of type $(l, r)$ with $l \ge 1$ and positional assignments for type $(l, r)$ is defined as follows:
    \begin{align*}
        \begin{array}{lll}
        (U, \cp, \vec{u}, \vec{X}), \pi \vDash p &\iff& 
            p \in \Dom(\pi) \text{ and } \lst(\vec{u}) \in (X_{\pi(p)_1} \mathbin{\pi(p)_2} \{u_{\pi(p)_3}\}) \\
        (U, \cp, \vec{u}, \vec{X}), \pi \vDash \lnot\varphi &\iff& 
            (U, \cp, \vec{u}, \vec{X}), \pi \nvDash \varphi \\
        (U, \cp, \vec{u}, \vec{X}), \pi \vDash \varphi \land \psi &\iff& 
            (U, \cp, \vec{u}, \vec{X}), \pi \vDash \varphi \text{ and }
            (U, \cp, \vec{u}, \vec{X}), \pi \vDash \psi \\
        (U, \cp, \vec{u}, \vec{X}), \pi \vDash \forall p\varphi &\iff& 
            \forall X' \in \cp, O \in \{\cup, \setminus\}: 
                (U, \cp, \vec{u}, \vec{X}X'), \pi[p \mapsto (\len(\vec{X}), O, \len(\vec{u})-1)] \vDash \varphi \\
        (U, \cp, \vec{u}, \vec{X}), \pi \vDash  \Box\varphi &\iff&
            \forall u' \in U, (U, \cp, \vec{u}u', \vec{X}),\pi \vDash \varphi \\
        (U, \cp, \vec{u}, \vec{X}), \pi \vDash  \mathsf{A}\varphi &\iff&
            (U, \cp, \vec{u}\fst(\vec{u}), \vec{X}),\pi \vDash \varphi.
        \end{array}
    \end{align*}
    Here $\pi[p \mapsto x]$ means either revising the output of $p$ to $x$ or adding $(p, x)$ to $\pi$, depending on whether $p \in \Dom(\pi)$ or not.
    Note that by the first semantic clause, if $p \not\in \Dom(\pi)$, then $\pi$ essentially takes $p$ to be false everywhere, though we will only evaluate the truth of $\varphi$ using $\pi$ with $\free(\varphi) \subseteq \Dom(\pi)$.

    Given a positional assignment $\pi$ for type $(l, r)$ and field $(U, \cp, \vec{u}, \vec{X})$ of type $(l, r)$, let $\tset{\pi}$ be the induced valuation for $(U, \cp, \vec{u}, \vec{X})$ defined by
    \begin{align*}
        \tset{\pi}(p) = \begin{cases}
            \varnothing & p \not\in \Dom(\pi) \\
            (X_{\pi(p)_1} \mathbin{\pi(p)_2} \{u_{\pi(p)_3}\}) & p \in \Dom(\pi).
        \end{cases}
    \end{align*}
\end{definition}
\begin{lemma}\label{lem:alt-sem-equiv}
    For any $\varphi \in \lpiba$,
    if $(U, \cp, \vec{u}, \vec{X})$ is a field of sets with at least one world parameter and $\pi$ is a positional assignment for it,
    then
    \begin{align*}
        (U, \cp, \vec{u}, \vec{X}), \pi \vDash \varphi \iff (U, \cp), \fst(\vec{u}), \lst(\vec{u}), \tset{\pi} \vDash \varphi.
    \end{align*}
\end{lemma}
\begin{proof}
    By induction on the structure of $\varphi$.
    The interesting case is $\forall p$.
    Observe that 
    \begin{align}\label{eq:field-split}
        \cp_{+u} = \{X \cup \{u\}, X \setminus \{u\} \mid X \in \cp\}.
    \end{align}
    Then
    \begin{align*}
        &(U, \cp, \vec{u}, \vec{X}), \pi \vDash \forall p\varphi \\
            &\iff 
            \forall X' \in \cp, O \in \{\cup, \setminus\}: 
                (U, \cp, \vec{u}, \vec{X}X'), \pi[p \mapsto (\len(\vec{X}), O, \len(\vec{u})-1)] \vDash \varphi \\
            &\iff \forall X' \in \cp, O \in \{\cup, \setminus\}: 
                (U, \cp), \fst(\vec{u}), \lst(\vec{u}), \big\llbracket\pi[p \mapsto (\len(\vec{X}), O, \len(\vec{u})-1)]\big\rrbracket \vDash \varphi \\
            &\iff \forall X' \in \cp, O \in \{\cup, \setminus\}: 
                (U, \cp), \fst(\vec{u}), \lst(\vec{u}), \tset{\pi}[p \mapsto (X' \mathbin{O} \{\lst(\vec{u})\})] \vDash \varphi \\
            &\iff \forall X \in \cp_{+\lst(\vec{u})}: 
                (U, \cp), \fst(\vec{u}), \lst(\vec{u}), \tset{\pi}[p \mapsto X] \vDash \varphi \quad \text{by \eqref{eq:field-split}}\\
            &\iff (U, \cp), \fst(\vec{u}), \lst(\vec{u}), \tset{\pi} \vDash \forall p\varphi. \qedhere
    \end{align*}
\end{proof}

\begin{lemma}\label{lem:m-equiv-positional-invariance}
    For any $\varphi \in \lpiba$, any $\dep(\varphi)$-equivalent fields $(U, \cp, \vec{u}, \vec{X})$ and $(V, \cq, \vec{v}, \vec{Y})$ of type $(l, r)$ with $l \ge 1$, and any positional assignment $\pi$ for type $(l, r)$,
    \begin{align*}
        (U, \cp, \vec{u}, \vec{X}), \pi \vDash \varphi \iff (V, \cq, \vec{v}, \vec{Y}), \pi \vDash \varphi.
    \end{align*}
\end{lemma}
\begin{proof}
    Routine induction.
    The only caveat is that for the inductive case of $\mathsf{A}$, we need to use Lemma \ref{lem:parameter-management}, since the semantic clause for $\mathsf{A}$ duplicates the first world parameter, which represents the actual world.
\end{proof}
\begin{lemma}\label{lem:valuation-transfer}
    Let $\varphi$ be a formula of $\lpiba$ with $p_0, p_1, \dots, p_{r-1}$ listing its free variables,
    $(U, \cp, @u)$ and $(V, \cq, @'v)$ be two fields of sets with two world parameters,
    and $\sigma: \PROP \to \bigcup_{u \in U}\cp_{+u}$ and $\tau: \PROP \to \bigcup_{v \in V}\cq_{+v}$ be valuations for the two fields of sets.
    If 
    \[(U, \cp, @u, (\sigma(p_0), \dots, \sigma(p_{r-1}))) \equiv_{\dep(\varphi)} (V, \cq, @'v, (\tau(p_0), \dots, \tau(p_{r-1}))),\]
    then $(U, \cp), @, u, \sigma \vDash \varphi$ iff $(V, \cq), @', v, \tau \vDash \varphi$.
\end{lemma}
\begin{proof}
    Let $\pi$ be the positional assignment for type $(2,r)$ defined on free variables of $\varphi$ by
    \[
        \pi(p_i)=
        \begin{cases}
            (i,\cup,1) & \text{if }u\in \sigma(p_i),\\
            (i,\setminus,1) & \text{if }u\notin \sigma(p_i).
        \end{cases}
    \]
    Since $\dep(\varphi)$-equivalence entails $0$-equivalence, for each $i<r$ we have
    \[
        u\in \sigma(p_i)\iff v\in \tau(p_i),
    \]
    so the same $\pi$ works uniformly on both sides.
    By construction,
    \[
        \tset{\pi}(p_i)=\sigma(p_i)\ \text{on }(U,\cp,@u),
        \qquad
        \tset{\pi}(p_i)=\tau(p_i)\ \text{on }(V,\cq,@'v).
    \]
    Hence $\sigma$ and $\tset{\pi}$ agree on $\free(\varphi)$ on the left, and $\tau$ and $\tset{\pi}$ agree on $\free(\varphi)$ on the right.
    Therefore:
    \begin{align*}
        (U,\cp),@,u,\sigma \vDash \varphi
        &\iff (U,\cp),@,u,\tset{\pi}\vDash\varphi \\
        &\iff (U,\cp,@u,(\sigma(p_0),\dots,\sigma(p_{r-1}))),\pi \vDash \varphi
            &&\text{by Lemma~\ref{lem:alt-sem-equiv}}\\
        &\iff (V,\cq,@'v,(\tau(p_0),\dots,\tau(p_{r-1}))),\pi \vDash \varphi
            &&\text{by the previous lemma}\\
        &\iff (V,\cq),@',v,\tset{\pi}\vDash\varphi
            &&\text{by Lemma~\ref{lem:alt-sem-equiv}}\\
        &\iff (V,\cq),@',v,\tau \vDash \varphi. && \qedhere
    \end{align*}
\end{proof}

\subsection{Structural lemmas}
\label{sec:structural-lemmas}
This section proves several structural lemmas that are useful for showing that two fields of sets are $m$-equivalent.
Our first lemma deals with parameter management.
Intuitively, removing, permuting, and duplicating the parameters do not increase the information encoded in a field with parameters, and in particular,
if two fields with parameters are $m$-equivalent, then performing the same such operations on their parameters should preserve their $m$-equivalence.
Moreover, for set parameters, there are two further operations that intuitively do not introduce more information:
\begin{itemize}
    \item adding the empty set or the full set of worlds as a new set parameter;
    \item adding a world parameter to or removing it from a set parameter.
\end{itemize}
The following definition formally defines these operations.
\begin{definition}
    A \emph{parameter operation from type $(l, r)$ to $(l', r')$} is a pair of functions $(f, g)$ such that
    \begin{itemize}
        \item $f$ is a function from $l'$ to $l$, and 
        \item $g$ is a function from $r'$ to $r \cup \{\texttt{empty}, \texttt{full}\} \cup (r \times l)$.
    \end{itemize}
    Given a field $(U, \cp, \vec{u}, \vec{X})$ of type $(l, r)$, the result of applying $(f, g)$ to it is the field $(U, \cp, f(\vec{u}), g(\vec{X}))$ of type $(l', r')$ where the base field $(U, \cp)$ remains, and the parameters are defined by:
    \begin{itemize}
        \item $f(\vec{u})_i = u_{f(i)}$;
        \item $g(\vec{X})_i = \begin{cases}
            X_{g(i)} & {g(i) \in r} \\
            \varnothing & g(i) = \texttt{empty} \\
            U & g(i) = \texttt{full} \\
            X_j \triangle \{u_k\} & g(i) = (j, k).
        \end{cases}$
    \end{itemize} 
\end{definition}
\noindent In general, removal is represented by non-surjectivity of $f$, duplication is represented by non-injectivity, and a permutation is represented by a bijection $f:l\to l$.
For set parameters, $g(i) = \texttt{empty}$ means putting an empty set at position $i$, $g(i) = \texttt{full}$ means putting a full set at position $i$, and $g(i) = (j, k)$ means putting the symmetric difference $X_j \triangle \{u_k\}$ at position $i$.
Important special cases include:
\begin{itemize}
    \item Removing the last world parameter (when $l\ge1$): take $g$ to be the identity function and $f: l-1 \to l$ defined by $f(i) = i$ for $i < l-1$.
    \item Adding an empty set parameter: take $f$ to be the identity function and $g: r+1 \to r \cup \{\texttt{empty},\texttt{full}\} \cup (r\times l)$ defined by $g(i) = i$ for $i < r$ and $g(r) = \texttt{empty}$.
    \item Toggling the $k$-th world parameter in the $j$-th set parameter: take $f$ to be the identity function and $g: r \to r \cup \{\texttt{empty},\texttt{full}\} \cup (r\times l)$ defined by $g(i) = i$ for $i \not= j$ and $g(j) = (j, k)$.
\end{itemize}
Now we show that parameter operations preserve $m$-equivalences for all $m$.
\begin{lemma}\label{lem:parameter-management}
    If $(U, \cp, \vec{u}, \vec{X}) \equiv_m (V, \cq, \vec{v}, \vec{Y})$ are fields of type $(l, r)$ and $(f, g)$ is a parameter operation from type $(l, r)$ to $(l', r')$, then $(U, \cp, f(\vec{u}), g(\vec{X})) \equiv_m (V, \cq, f(\vec{v}), g(\vec{Y}))$.
\end{lemma}
\begin{proof}
    By induction on $m$.
    
    \medskip
    \emph{Base case}: For (world-harmony), note that, for any $i, j < l'$, $f(\vec{u})_i = f(\vec{u})_j$ iff $\vec{u}_{f(i)} = \vec{u}_{f(j)}$ iff (by the $0$-equivalence of the original fields) $\vec{v}_{f(i)} = \vec{v}_{f(j)}$ iff $f(\vec{v})_i = f(\vec{v})_j$.
    For (set-harmony), take $i_1 < l'$ and $i_2 < r'$.
    \begin{itemize}
        \item If $g(i_2) \in r$, then $f(\vec{u})_{i_1} \in g(\vec{X})_{i_2}$ iff $u_{f(i_1)} \in X_{g(i_2)}$ iff (by the $0$-equivalence of the original fields) $v_{f(i_1)} \in Y_{g(i_2)}$ iff $f(\vec{v})_{i_1} \in g(\vec{Y})_{i_2}$.
        \item If $g(i_2) = \texttt{empty}$, then $f(\vec{u})_{i_1} \not\in g(\vec{X})_{i_2}$ and $f(\vec{v})_{i_1} \not\in g(\vec{Y})_{i_2}$.
        \item If $g(i_2) = \texttt{full}$, then $f(\vec{u})_{i_1} \in g(\vec{X})_{i_2}$ and $f(\vec{v})_{i_1} \in g(\vec{Y})_{i_2}$.
        \item If $g(i_2) = (j, k)$, then we have the following chain of equivalences:
        \begin{align*}
        f(\vec{u})_{i_1} \in g(\vec{X})_{i_2} &\iff u_{f(i_1)} \in X_j \triangle \{u_k\} \\
            &\iff u_{f(i_1)} \in X_j \mathbin{\mathtt{xor}} u_{f(i_1)} = u_k  \\
            &\iff v_{f(i_1)} \in Y_j \mathbin{\mathtt{xor}} v_{f(i_1)} = v_k  \\
            &\iff v_{f(i_1)} \in Y_j \triangle \{v_k\} \iff f(\vec{v})_{i_1} \in g(\vec{Y})_{i_2}
        \end{align*}
        where $\mathtt{xor}$ means exclusive or, and the third equivalence is due to the $0$-equivalence of the original fields.
    \end{itemize}

    \medskip
    \emph{Inductive step}: 
    Suppose as the inductive hypothesis that the claim is true for $m$.
    Take $(U, \cp, \vec{u}, \vec{X}) \equiv_{m+1} (V, \cq, \vec{v}, \vec{Y})$ of type $(l, r)$ and a parameter operation $(f, g)$ from type $(l, r)$ to type $(l', r')$.
    To show that $(U, \cp, f(\vec{u}), g(\vec{X}))$ and $(V, \cq, f(\vec{v}), g(\vec{Y}))$ are $(m+1)$-equivalent, consider as an example the (set-forth) clause.
    For any $X' \in \cp$, due to the $(m+1)$-equivalence of the original fields, there is $Y' \in \cq$ such that $(U, \cp, \vec{u}, \vec{X}X') \equiv_{m} (V, \cq, \vec{v}, \vec{Y}Y')$.
    Let $g' = g \cup \{(r', r)\}$.
    Then $(f, g')$ is a parameter operation from type $(l, r+1)$ to $(l', r'+1)$,
    and also note that $g'(\vec{X}X') = g(\vec{X})X'$ and $g'(\vec{Y}Y') = g(\vec{Y})Y'$.
    Applying the inductive hypothesis to the fields $(U, \cp, \vec{u}, \vec{X}X') \equiv_{m} (V, \cq, \vec{v}, \vec{Y}Y')$ and the parameter operation $(f, g')$, we obtain the required $m$-equivalence between $(U, \cp, f(\vec{u}), g(\vec{X})X')$ and $(V, \cq, f(\vec{v}), g(\vec{Y})Y')$.
    The other three clauses (world-back), (world-forth), and (set-back) can be proved in the same way.
\end{proof}

We can also show that the $m$-equivalences are refining equivalence relations.
\begin{lemma}
    For every $m \in \mathbb{N}$, $m$-equivalence is an equivalence relation among fields, and $(m+1)$-equivalence entails $m$-equivalence.
\end{lemma}
\begin{proof}
    The proofs of reflexivity, symmetry, and transitivity are routine.
    To see that ${\equiv_{m+1}} \subseteq {\equiv_m}$,
    suppose that $(U, \cp, \vec{u}, \vec{X}) \equiv_{m+1} (V, \cq, \vec{v}, \vec{Y})$.
    Since $U$ must be non-empty, by (world-forth), there are $u^* \in U$ and $v^* \in V$ such that $(U, \cp, \vec{u}u^*, \vec{X}) \equiv_{m} (V, \cq, \vec{v}v^*, \vec{Y})$.
    By Lemma \ref{lem:parameter-management}, we can remove the last world parameter from both sides to obtain $(U, \cp, \vec{u}, \vec{X}) \equiv_{m} (V, \cq, \vec{v}, \vec{Y})$.
\end{proof}

Now we work on the second crucial lemma: disjoint unions preserve $m$-equivalence.
This allows us to show $m$-equivalences between fields of sets by decomposing them, which simplifies many arguments since we no longer need to explicitly present set parameters that are in the field of sets. We first define disjoint unions formally. Note that only fields with the same number of set parameters can form disjoint unions.
\begin{definition}
    Let $(U, \cp, \vec{u}, \vec{X})$ and $(U', \cp', \vec{u}', \vec{X}')$ be two fields of sets with parameters of type $(l, r)$ and $(l', r)$, respectively.
    Assume also that they are disjoint ($U \cap U' = \varnothing$).
    Then their disjoint union is defined as $(U \cup U', \cp \oplus \cp', \vec{u}\vec{u}', \vec{X} \cup \vec{X}')$ where
    \begin{itemize}
        \item $\cp \oplus \cp' = \{P \cup P' \mid P \in \cp, P' \in \cp'\}$,
        \item $\vec{X} \cup \vec{X}' = (X_0 \cup X'_0, X_1 \cup X'_1, \dots, X_{r-1} \cup X'_{r-1})$.
    \end{itemize}
    Since $U \cap U' = \varnothing$, $\cp \oplus \cp'$ is closed under union and complementation under $U \cup U'$.
\end{definition}
\begin{lemma}\label{lem:disjoint-union-equivalence}
    If $U \cap U' = \varnothing$, $V \cap V' = \varnothing$, $(U, \cp, \vec{u}, \vec{X})$ and $(V, \cq, \vec{v}, \vec{Y})$ are $m$-equivalent, and $(U', \cp', \vec{u}', \vec{X}')$ and $(V', \cq', \vec{v}', \vec{Y}')$ are $m$-equivalent, then the two disjoint unions $(U \cup U', \cp \oplus \cp', \vec{u}\vec{u}', \vec{X} \cup \vec{X}')$ and $(V \cup V', \cq \oplus \cq', \vec{v}\vec{v}', \vec{Y} \cup \vec{Y}')$ are also $m$-equivalent.
\end{lemma}
\begin{proof}
    By induction on $m$. This is trivial when $m = 0$. Suppose this is true for $m$, and consider the $m+1$ case.

    For any $u^* \in U \cup U'$, suppose first that it is in $U$. Then since $(U, \cp, \vec{u}, \vec{X})$ and $(V, \cq, \vec{v}, \vec{Y})$ are $m+1$-equivalent, we obtain a $v^* \in V$ such that $(U, \cp, \vec{u}u^*, \vec{X})$ and $(V, \cq, \vec{v}v^*, \vec{Y})$ are $m$-equivalent. Since $(U', \cp', \vec{u}', \vec{X}')$ and $(V', \cq', \vec{v}', \vec{Y}')$ are $m+1$-equivalent, they are also $m$-equivalent. By the inductive hypothesis, this means that $(U \cup U', \cp \oplus \cp', \vec{u}u^*\vec{u}', \vec{X} \cup \vec{X}')$ and $(V \cup V', \cq \oplus \cq', \vec{v}v^*\vec{v}', \vec{Y} \cup \vec{Y}')$ are also $m$-equivalent.
    Permuting the world parameters, we obtain the required $m$-equivalence. If $u^* \in U'$, we apply $m+1$-equivalence to $(U', \cp', \vec{u}', \vec{X}')$ and $(V', \cq', \vec{v}', \vec{Y}')$. The case with picking $v^*$ from $V \cup V'$ first is done symmetrically.

    Now for any $X^* \in \cp \oplus \cp'$, consider $(U, \cp, \vec{u}, \vec{X}(X^* \cap U))$ and $(U', \cp', \vec{u}', \vec{X}'(X^* \cap U'))$. It is important to note here that by $\oplus$, $X^*\cap U$ is in $\cp$, and $X^* \cap U'$ is in $\cp'$.
    By the $m+1$-equivalence assumptions, we get $Y^*_0 \in \cq$ and $Y^*_1 \in \cq'$ such that $(U, \cp, \vec{u}, \vec{X}(X^* \cap U))$ is $m$-equivalent to $(V, \cq, \vec{v}, \vec{Y}Y^*_0)$ and $(U', \cp', \vec{u}', \vec{X}'(X^* \cap U'))$ is $m$-equivalent to $(V', \cq', \vec{v}', \vec{Y}'Y^*_1)$.

    With $Y^* = Y^*_0 \cup Y^*_1$, which is in $\cq \oplus \cq'$ by definition, the inductive hypothesis entails that $(U \cup U', \cp \oplus \cp', \vec{u}\vec{u}', (\vec{X} \cup \vec{X}')X^*)$ and $(V \cup V', \cq \oplus \cq', \vec{v}\vec{v}', (\vec{Y} \cup \vec{Y}')Y^*)$ are $m$-equivalent. The direction from picking $Y^* \in \cq \oplus \cq'$ can be done symmetrically.
\end{proof}
Using the above lemma on disjoint unions, the following lemma provides a simpler way to show $m$-equivalences between fields of sets with only world parameters.
Instead of adding set parameters, we can consider restrictions of fields of sets.
We thus first define such restrictions.
\begin{definition}
    Let $(U, \cp, \vec{u})$ be a field of type $(l, 0)$ and $P \subseteq U$. We say that $P$ is \emph{proper} if $P \in \cp$ and is neither $\varnothing$ nor $U$. We write $I(\vec{u}, P) = \{i < l \mid u_i \in P\}$ and $\vec{u}^{+P} = (u_i \mid i < l \text{ and } i \in I(\vec{u}, P))$ while $\vec{u}^{-P} = (u_i \mid i < l \text{ and } i \notin I(\vec{u}, P))$. $\cp|_P = \{X \cap P \mid X \in \cp\}$, and $\cp|_{U \setminus P} = \{X \setminus P \mid X \in \cp\}$. Note that when $P$ is proper, both $(P, \cp|_P, \vec{u}^{+P})$ and $(U \setminus P, \cp|_{U \setminus P}, \vec{u}^{-P})$ are fields of sets with only world parameters, $\cp = \cp|_{P} \oplus \cp|_{U \setminus P}$, and $\vec{u}$ is a permutation of $\vec{u}^{+P}\vec{u}^{-P}$.
\end{definition}
\begin{lemma}\label{lem:equivalence-by-restriction}
    For any fields of sets $(U, \cp, \vec{u})$ and $(V, \cq, \vec{v})$ of type $(l, 0)$, if the following hold, then they are $(m+1)$-equivalent:
    \begin{itemize}
        \item (world-forth) For any $u' \in U$, there is $v' \in V$ such that $(U, \cp, \vec{u}u') \equiv_m (V, \cq, \vec{v}v')$.
        \item (world-back) For any $v' \in V$, there is $u' \in U$ such that $(U, \cp, \vec{u}u') \equiv_m (V, \cq, \vec{v}v')$.
        \item (set-r-forth) For any proper $P \in \cp$, there is a proper $Q \in \cq$ such that $I(\vec{u}, P) = I(\vec{v}, Q)$ and
        \begin{align*}
            (P, \cp|_P, \vec{u}^{+P}) &\equiv_m (Q, \cq|_Q, \vec{v}^{+Q}), \\
            (U \setminus P, \cp|_{U \setminus P}, \vec{u}^{-P}) &\equiv_m (V \setminus Q, \cq|_{V \setminus Q}, \vec{v}^{-Q}).
        \end{align*}
        \item (set-r-back) For any proper $Q \in \cq$, there is a proper $P \in \cp$ such that $I(\vec{u}, P) = I(\vec{v}, Q)$ and
        \begin{align*}
            (P, \cp|_P, \vec{u}^{+P}) &\equiv_m (Q, \cq|_Q, \vec{v}^{+Q}), \\
            (U \setminus P, \cp|_{U \setminus P}, \vec{u}^{-P}) &\equiv_m (V \setminus Q, \cq|_{V \setminus Q}, \vec{v}^{-Q}).
        \end{align*}
    \end{itemize}
\end{lemma}
\begin{proof}
    We verify the defining clauses of $(m+1)$-equivalence.
    The first two clauses (world-forth) and (world-back) are exactly the same.
    For (set-forth), let $P\in\cp$ be arbitrary.
    The goal is to find $Q \in \cq$ such that $(U, \cp, \vec{u}, P) \equiv_m (V, \cq, \vec{v}, Q)$.
    We consider three cases.

    \medskip
    \emph{$P = \varnothing$.} Then we pick $Q = \varnothing$.
    Since $U$ is non-empty, by (world-forth), there are $u^* \in U, v^* \in V$ such that $(U, \cp, \vec{u}u^*) \equiv_m (V, \cq, \vec{v}v^*)$.
    Removing the last world parameter in both fields, $(U, \cp, \vec{u}) \equiv_m (V, \cq, \vec{v})$.
    Then appending the empty set as a set parameter on both fields, we have $(U, \cp, \vec{u}, P) \equiv_m (V, \cq, \vec{v}, Q)$.

    \medskip
    \emph{$P = U$.} Then we pick $Q = V$ and proceed in the same way.

    \medskip
    \emph{$P$ is proper.}
    Then let $Q \in \cq$ be the witness for (set-r-forth). 
    This means that 
    \begin{align*}
    I(\vec u,P) &= I(\vec v,Q), \\
    (P, \cp|_P, \vec{u}^{+P}) &\equiv_m (Q, \cq|_Q, \vec{v}^{+Q}), \\
    (U \setminus P, \cp|_{U \setminus P}, \vec{u}^{-P}) &\equiv_m (V \setminus Q, \cq|_{V \setminus Q}, \vec{v}^{-Q}).
    \end{align*}
    By definition, $\vec u$ is a permutation of $\vec u^{+P}\vec u^{-P}$ and $\vec v$ is a permutation of $\vec v^{+Q}\vec v^{-Q}$, using the same permutation since $I(\vec u, P) = I(\vec v, Q)$.
    Thus, it suffices to show that
    \begin{align}\label{eq:goal1}
        (U,\cp,\vec u^{+P}\vec u^{-P},P) \equiv_m (V,\cq,\vec v^{+Q}\vec v^{-Q},Q).
    \end{align}
    By appending empty sets and full sets as set parameters,
    \begin{align*}
    (P, \cp|_P, \vec{u}^{+P}, P) &\equiv_m (Q, \cq|_Q, \vec{v}^{+Q}, Q), \\
    (U \setminus P, \cp|_{U \setminus P}, \vec{u}^{-P}, \varnothing) &\equiv_m (V \setminus Q, \cq|_{V \setminus Q}, \vec{v}^{-Q}, \varnothing).
    \end{align*}
    Note that $\cp=\cp|_P\oplus \cp|_{U\setminus P}$ and $\cq=\cq|_Q\oplus \cq|_{V\setminus Q}$, and $U=P\cup (U\setminus P)$ and $V=Q\cup (V\setminus Q)$ are disjoint unions.
    Thus, by Lemma \ref{lem:disjoint-union-equivalence}, equivalence \eqref{eq:goal1} is shown.

    Then (set-back) can be derived from (set-r-back) in exactly the same way.
\end{proof}

\subsection{Equivalences between differentiated, semi-separable, and virtually atomless fields of sets}
\label{sec:equivalences-between-special-fields}
Now we gradually build up to the final characterization of equivalences between differentiated, semi-separable, and virtually atomless fields of sets.
We first observe that all properties listed in Definition \ref{def:properties-of-fields} are preserved under restriction.
\begin{lemma}\label{lem:preservation-under-restriction}
    Let $(U, \cp)$ be a field of sets and $P$ be a non-empty element of $\cp$.
    Then $(P, \cp|_P)$ is differentiated (resp.\ separable, semi-separable, atomic, atomless, virtually atomless) if $(U, \cp)$ is.
\end{lemma}
\begin{proof}
    Since $P \in \cp$, $\cp|_P$ is in fact $\{X \in \cp \mid X \subseteq P\}$.
    Then the atoms of $\cp|_P$ are precisely the atoms of $\cp$ that are subsets of $P$.
    First, if $a$ is an atom of $\cp$ with $a \subseteq P$, then $a$ is certainly an atom of $\cp|_P$ since every $X\in\cp|_P$ with $X\subseteq a$ is also in $\cp$ and hence is either $\varnothing$ or $a$.
    Conversely, suppose $a$ is an atom of $\cp|_P$, meaning that $a \subseteq P$, $a \not= \varnothing$, and for any $X \in \cp|_P$, if $X \subsetneq a$ then $X = \varnothing$.
    To see that $a$ is an atom of $\cp$, take any $Y \in \cp$ such that $Y \subsetneq a$.
    Then $Y \in \cp|_P$ as $Y \subseteq a \subseteq P$.
    Then $Y = \varnothing$, showing that $a$ is an atom of $\cp$.
    It follows that $A_{\cp|_P}=A_\cp \cap P$.

    \smallskip
    \noindent\emph{Differentiated.}
    If $u \neq v\in P$, pick $X \in \cp$ separating them.
    Then $(X \cap P) \in \cp|_P$ still separates $u$ and $v$.

    \smallskip
    \noindent\emph{Separable.}
    If $A_\cp\in\cp$, then $A_{\cp|_P}=(A_\cp\cap P)\in\cp|_P$.

    \smallskip
    \noindent\emph{Semi-separable.}
    Suppose $\overline{A}_\cp$ exists.
    Then $\overline{A}_\cp\cap P\in\cp|_P$ is an upper bound for all atoms of $\cp|_P$ (each such atom is an atom of $\cp$ inside $P$ and hence inside $\overline{A}_\cp$).
    For minimality, suppose $X \in \cp|_P$ is a superset of every atom of $\cp|_P$.
    Then $X \cup (U \setminus P) \in \cp$ is a superset of every atom of $\cp$: atoms inside $P$ are included in $X$, and atoms outside $P$ are included in $U\setminus P$ (recall that $P \in \cp$).
    By minimality of $\overline{A}_\cp$, $\overline{A}_\cp\subseteq X\cup(U\setminus P)$, so $\overline{A}_\cp \cap P \subseteq (X \cup (U \setminus P)) \cap P = X$.
    Hence $\overline{A}_{\cp|_P} = \overline{A}_\cp \cap P$ exists in $\cp|_P$.

    \smallskip
    \noindent\emph{Atomic.}
    If $A_\cp=U$, then $A_{\cp|_P} = U \cap P = P$.

    \smallskip
    \noindent\emph{Atomless.}
    If $A_\cp=\varnothing$, then $\cp$ has no atoms. Since all atoms of $\cp|_P$ are atoms of $\cp$, $\cp|_P$ has no atoms either.

    \smallskip
    \noindent\emph{Virtually atomless.}
    Take $Z\in\cp|_P$ with $Z\not\subseteq A_{\cp|_P}=A_\cp\cap P$.
    Since $Z\subseteq P$, this means $Z\not\subseteq A_\cp$.
    $Z \in \cp$ since $\cp|_P \subseteq \cp$.
    So, by virtual atomlessness of $(U,\cp)$, pick $Y\in\cp$ such that both $Z\cap Y$ and $Z\setminus Y$ are not subsets of $A_\cp$.
    Set $X = Y \cap P\in\cp|_P$.
    Then $Z \cap X = Z \cap Y$ (since $Z\subseteq P$), which is not a subset of $A_\cp$, hence not a subset of $A_\cp\cap P=A_{\cp|_P}$.
    Similarly, $Z\setminus X = Z\setminus Y$ is not a subset of $A_{\cp|_P}$.
\end{proof}
\begin{lemma}\label{lem:atomless-equivalence}
    For any $m \ge 0$ and any atomless differentiated fields of sets $(U, \cp, \vec{u})$ and $(V, \cq, \vec{v})$ of type $(l, 0)$, if they are $0$-equivalent, they are also $m$-equivalent.
\end{lemma}
\begin{proof}
    By induction on $m$.
    The case with $m = 0$ is trivial.
    Suppose this is true for $m$.
    Now take $(U, \cp, \vec{u})$ and $(V, \cq, \vec{v})$ satisfying the assumptions.
    We use Lemma \ref{lem:equivalence-by-restriction} to show their $(m+1)$-equivalence.

    For (world-forth), take any $u' \in U$.
    If $u' = u_i$ for some $i < l$, take $v' = v_i$ for the first $i$ such that $u' = u_i$.
    Otherwise, take $v'$ arbitrarily from $V \setminus \set(\vec{v})$.
    This is possible since $V$ must be infinite due to the atomlessness of $(V, \cq)$.
    Then $(U, \cp, \vec{u}u') \equiv_0 (V, \cq, \vec{v}v')$, and by the inductive hypothesis, they are also $m$-equivalent.
    This proves (world-forth).
    The other direction (world-back) is shown in exactly the same way, using the atomlessness of $(U, \cp)$.
    
    For (set-r-forth), take any proper $P \in \cp$.
    Let $I = \{i < l \mid u_i \in P\}$, $\vec{u}^+$ be the subsequence of $\vec{u}$ restricted to positions in $I$, and let $\vec{u}^-$ be the subsequence of $\vec{u}$ restricted to positions in $l \setminus I$.
    Define $\vec{v}^+$ and $\vec{v}^-$ in the same way using $I$.
    By differentiation, there is $Q_0 \in \cq$ such that $\{i < l \mid v_i \in Q_0\} = I$.
    If $Q_0$ is proper, let $Q=Q_0$.
    Otherwise, since $V$ is infinite, choose distinct $v^*,v^{**}\in V\setminus\set(\vec v)$.
    By differentiation, there is $Q_1\in\cq$ containing $v^*$ but containing neither $v^{**}$ nor any $v_i$ for $i<l$, so $Q_1$ is proper even when $l=0$.
    If $Q_0 = \varnothing$, let $Q = Q_0 \cup Q_1$.
    If $Q_0 = V$, let $Q = Q_0 \setminus Q_1$.
    In all cases, $Q$ is proper, and $\{i < l \mid v_i \in Q\} = \{i < l \mid v_i \in Q_0\} = I$.
    Then, $(Q, \cq|_Q, \vec{v}^+)$ is the restriction of $(V, \cq, \vec{v})$ to $Q$ and is $0$-equivalent to $(P, \cp|_P, \vec{u}^+)$, while
    $(V \setminus Q, \cq|_{V \setminus Q}, \vec{v}^-)$ is the restriction of $(V, \cq, \vec{v})$ to $V \setminus Q$ and is $0$-equivalent to $(U \setminus P, \cp|_{U \setminus P}, \vec{u}^-)$.
    By Lemma~\ref{lem:preservation-under-restriction}, all four restrictions are atomless and differentiated, so the inductive hypothesis upgrades both $0$-equivalences to $m$-equivalences.
    This verifies (set-r-forth).
    The verification of (set-r-back) is done in the same way using the atomlessness and differentiation of $(U, \cp)$.
\end{proof}

\begin{lemma}\label{lem:atomic-setless-equivalence}
    For any $m \ge 0$ and any atomic differentiated fields of sets $(U, \cp)$ and $(V, \cq)$ without parameters, if either $|U| = |V|$ or $|U|, |V| \ge 2^m$, then they are also $m$-equivalent.
\end{lemma}
\begin{proof}
    This is a standard result in the literature; we prove it here to be self-contained.
    Induct on $m$.
    The case when $m = 0$ is trivial since fields of sets without parameters are trivially $0$-equivalent.
    Assume as the inductive hypothesis that the claim holds for $m$ and take $(U, \cp)$ and $(V, \cq)$ satisfying the assumptions:
    \begin{itemize}
        \item both are atomic and differentiated;
        \item $|U| = |V|$ or $|U|, |V| \ge 2^{m+1}$.
    \end{itemize}
    We use Lemma \ref{lem:equivalence-by-restriction} to show that they are $(m+1)$-equivalent.
    Note that by atomicity and differentiation, $\cp$ (resp. $\cq$) contains all finite and cofinite subsets of $U$ (resp. $V$).

    For (world-forth), given any $u \in U$, take an arbitrary $v \in V$ and consider $(U, \cp, u)$ and $(V, \cq, v)$.
    If $|U| = |V| = 1$, then they are isomorphic and hence $m$-equivalent.
    Otherwise, $\{u\}$ and $\{v\}$ are proper in $U$ and $V$, respectively.
    Then consider the decompositions:
    \begin{align*}
        (U, \cp, u) &= (\{u\}, \cp|_{\{u\}}, u) \oplus (U \setminus \{u\}, \cp|_{U \setminus \{u\}}), \\
        (V, \cq, v) &= (\{v\}, \cq|_{\{v\}}, v) \oplus (V \setminus \{v\}, \cq|_{V \setminus \{v\}}).
    \end{align*}
    Again, by isomorphism, $(\{u\}, \cp|_{\{u\}}, u) \equiv_m (\{v\}, \cq|_{\{v\}}, v)$.
    Also, if $|U| = |V|$, then $|U \setminus \{u\}| = |V \setminus \{v\}|$, while if $|U|, |V| \ge 2^{m+1}$, then $|U \setminus \{u\}|, |V \setminus \{v\}| \ge 2^m$.
    Thus, by the inductive hypothesis, $(U \setminus \{u\}, \cp|_{U \setminus \{u\}}) \equiv_m (V \setminus \{v\}, \cq|_{V \setminus \{v\}})$.
    By Lemma \ref{lem:disjoint-union-equivalence}, $(U, \cp, u) \equiv_m (V, \cq, v)$, as required by (world-forth).
    (World-back) can be dealt with in exactly the same way.

    For (set-r-forth), pick any proper $P \in \cp$.
    If $|P| < 2^m$, take $Q \in \cq$ with $|Q| = |P|$.
    If $|U \setminus P| < 2^m$, take $Q \in \cq$ with $|V \setminus Q| = |U \setminus P|$.
    Otherwise, $|U| \ge 2^{m+1}$, and hence $|V| \ge 2^{m+1}$.
    In this case, take $Q \in \cq$ with $|Q| = 2^m$.
    It is easy to verify that in all cases, we have both
    \begin{itemize}
        \item $|P| = |Q|$ or $|P|, |Q| \ge 2^m$, which by the inductive hypothesis means that $(P, \cp|_P) \equiv_m (Q, \cq|_Q)$, and
        \item $|U \setminus P| = |V \setminus Q|$ or $|U \setminus P|, |V \setminus Q| \ge 2^m$, which by the inductive hypothesis means that $(U \setminus P, \cp|_{U\setminus P}) \equiv_m (V \setminus Q, \cq|_{V \setminus Q})$.
    \end{itemize}
    This verifies (set-r-forth), and (set-r-back) can be proved in exactly the same way.
\end{proof}

\begin{lemma}\label{lem:atomic-equivalence}
    For any $m \ge 0$ and any atomic differentiated fields of sets $(U, \cp, \vec{u})$ and $(V, \cq, \vec{v})$ with only world parameters of length $l$, if they are $0$-equivalent and either $|U| = |V|$ or $|U|, |V| \ge 2^m + l$, then they are also $m$-equivalent.
\end{lemma}
\begin{proof}
    If $l=0$, the result is Lemma~\ref{lem:atomic-setless-equivalence}, so suppose $l>0$.
    Note that since both $(U, \cp, \vec{u})$ and $(V, \cq, \vec{v})$ are atomic and differentiated, all finite and cofinite subsets of $U$ (resp. $V$) are in $\cp$ (resp. $\cq$).
    This means that $\set(\vec{u}) \in \cp$ and $\cp|_{\set(\vec{u})} = \wp(\set(\vec{u}))$, and the same goes for $\set(\vec{v})$ and $\cq$.
    If $U=\set(\vec u)$ or $V=\set(\vec v)$, the size hypothesis and $0$-equivalence imply both equalities, and the two fields with parameters are isomorphic.
    Otherwise, all components in the following decompositions are nonempty:
    \begin{align*}
        (U, \cp, \vec{u}) &= (\set(\vec{u}), \cp|_{\set(\vec{u})}, \vec{u}) \oplus (U \setminus \set(\vec{u}), \cp|_{U \setminus \set(\vec{u})}), \\
        (V, \cq, \vec{v}) &= (\set(\vec{v}), \cq|_{\set(\vec{v})}, \vec{v}) \oplus (V \setminus \set(\vec{v}), \cq|_{V \setminus \set(\vec{v})}).
    \end{align*}
    Note that $(\set(\vec{u}), \cp|_{\set(\vec{u})}, \vec{u})$ and $(\set(\vec{v}), \cq|_{\set(\vec{v})}, \vec{v})$ are now isomorphic since $(U, \cp, \vec{u})$ and $(V, \cq, \vec{v})$ are $0$-equivalent, so they are certainly $m$-equivalent.
    On the other hand, we have $|U \setminus \set(\vec{u})| = |V \setminus \set(\vec{v})|$ or $|U \setminus \set(\vec{u})|, |V \setminus \set(\vec{v})| \ge 2^m$, depending on whether $|U| = |V|$ or $|U|, |V| \ge 2^m + l$.
    By Lemma \ref{lem:atomic-setless-equivalence}, $(U \setminus \set(\vec{u}), \cp|_{U \setminus \set(\vec{u})}) \equiv_m (V \setminus \set(\vec{v}), \cq|_{V \setminus \set(\vec{v})})$.
    Then by Lemma \ref{lem:disjoint-union-equivalence}, $(U, \cp, \vec{u}) \equiv_m (V, \cq, \vec{v})$.
\end{proof}

\begin{lemma}
    Let $(U, \cp)$, $(V, \cq)$ be separable differentiated fields of sets, with $A_\cp$ the union of all atoms of $\cp$ and $A_\cq$ the union of all atoms of $\cq$. They are $m$-equivalent if
    \begin{itemize}
        \item $|A_\cp| = |A_\cq|$ or $|A_\cp|, |A_\cq| \ge 2^m$, and
        \item $U \setminus A_\cp = \varnothing$ iff $V \setminus A_\cq = \varnothing$.
    \end{itemize}
\end{lemma}
\begin{proof}
    If either $A_\cp$ or $A_\cq$ is empty, the size condition forces both to be empty. The fields are then atomless and are $m$-equivalent by Lemma~\ref{lem:atomless-equivalence}.
    If $U \setminus A_\cp$ and $V \setminus A_\cq$ are both empty, then $(U, \cp)$ and $(V, \cq)$ are atomic, and they are $m$-equivalent by Lemma \ref{lem:atomic-setless-equivalence}.
    So we are left with the case where all four parts are nonempty.
    Since the fields are differentiated, every atom is a singleton, so $(A_\cp,\cp|_{A_\cp})$ and $(A_\cq,\cq|_{A_\cq})$ are atomic differentiated fields of sets. Also, $(U\setminus A_\cp,\cp|_{U\setminus A_\cp})$ and $(V\setminus A_\cq,\cq|_{V\setminus A_\cq})$ are atomless (they contain no atoms by definition) and differentiated (differentiation is inherited by restriction).

    By Lemma \ref{lem:atomless-equivalence}, the complements are $\omega$-equivalent and hence $m$-equivalent. By Lemma \ref{lem:atomic-setless-equivalence} on atomic differentiated fields (applied to the atomic parts, with no parameters), the size condition on $A_\cp$ and $A_\cq$ implies that $(A_\cp,\cp|_{A_\cp})$ and $(A_\cq,\cq|_{A_\cq})$ are $m$-equivalent. Finally, applying Lemma \ref{lem:disjoint-union-equivalence} on disjoint unions to the disjoint decompositions
    \[
        (U,\cp) = (A_\cp,\cp|_{A_\cp}) \oplus (U\setminus A_\cp,\cp|_{U\setminus A_\cp})
    \]
    and similarly for $(V,\cq)$, we conclude that $(U,\cp)$ and $(V,\cq)$ are $m$-equivalent.
\end{proof}

Before turning to fields that are only semi-separable, we apply the preceding analysis to the full-closure principle stated in Theorem~\ref{thm:actual-full-closure}.
\begin{proof}[Proof of Theorem~\ref{thm:actual-full-closure}]
    Suppose first that $(U,\cp)$ is separable.
    Fix $a\in U$, an outer-domain valuation $\sigma$, and an instance of (FuC) such that
    \[
        (U,\cp),a,a,\sigma\vDash\bigwedge_{i<n}\mathsf{E}p_i,
        \qquad
        \free(\varphi)=\{p_i\mid i<n\}.
    \]
    Let $X_i=\sigma(p_i)$ for $i<n$ and $\vec X=(X_i\mid i<n)$.
    So by assumption, $X_i\in\cp_{+a}$ for every $i<n$.
    By Lemma~\ref{lem:+u-char}, for each $i<n$ there are $Y_i\in\cp$ and $\delta_i\in\{0,1\}$ such that
    \[
        X_i=
        \begin{cases}
            Y_i & \text{if }\delta_i=0,\\
            Y_i\mathbin{\triangle}\{a\} & \text{if }\delta_i=1.
        \end{cases}
    \]
    Write $\vec Y=(Y_i\mid i<n)$.

    Now we partition $(U, \cp)$ with $A_\cp$ and $\vec{Y}$.
    Let $D_0=A_\cp$ and $D_{i+1}=Y_i$ for $i<n$.
    For any $D\subseteq U$, write
    \[
        D^1=D,
        \qquad
        D^0=U\setminus D.
    \]
    For $\eta\in\{0,1\}^{n+1}$, define
    \[
        C_\eta =\bigcap_{j\leq n}D_j^{\eta(j)},
        \qquad
        \Lambda =\{\eta\in\{0,1\}^{n+1}\mid C_\eta\ne\varnothing\}.
    \]
    Since $(U,\cp)$ is separable, $D_0=A_\cp\in\cp$; hence $(C_\eta)_{\eta\in\Lambda}$ is a finite partition of $U$ by nonempty elements of $\cp$.
    Let $\cp_\eta=\cp|_{C_\eta}$.
    By Lemma~\ref{lem:preservation-under-restriction}, $(C_\eta,\cp_\eta)$ is differentiated.
    Moreover, an atom of $\cp_\eta$ is exactly an atom of $\cp$ contained in $C_\eta$, so
    \[
        A_{\cp_\eta}=A_\cp\cap C_\eta.
    \]
    It follows that $(C_\eta,\cp_\eta)$ is atomic when $\eta(0)=1$ and atomless when $\eta(0)=0$.
    Now let $m=\dep(\varphi)$.

    \smallskip
    \noindent\emph{Claim.}
    If $u,v\in U\setminus\{a\}$ lie in the same cell, then
    \[
        (U,\cp,au,\vec X)\equiv_m(U,\cp,av,\vec X).
    \]

    \noindent\emph{Proof of claim.}
    For every $\eta\in\Lambda$, let
    \[
        \vec u_\eta=(au)^{+C_\eta},
        \qquad
        \vec v_\eta=(av)^{+C_\eta},
    \]
    where the restriction retains the original order of the world parameters.
    Since $u$ and $v$ lie in the same cell,
    \[
        I(au,C_\eta)=I(av,C_\eta)
        \qquad(\eta\in\Lambda).
    \]
    Thus the two restricted tuples are both empty, both $(a)$, of the form $(u)$ and $(v)$, or of the form $(a,u)$ and $(a,v)$.
    Since $u,v\ne a$, they have the same equality pattern, and therefore
    \[
        (C_\eta,\cp_\eta,\vec u_\eta)
        \equiv_0
        (C_\eta,\cp_\eta,\vec v_\eta).
    \]
    If $\eta(0)=0$, Lemma~\ref{lem:atomless-equivalence} upgrades this to $m$-equivalence.
    If $\eta(0)=1$, Lemma~\ref{lem:atomic-equivalence} does so; its cardinality condition holds trivially because the two carrier sets are both $C_\eta$.

    For $i<n$, let
    \[
        Y_i^\eta =Y_i\cap C_\eta,
        \qquad
        \vec Y^\eta=(Y_i^\eta\mid i<n).
    \]
    By the definition of $C_\eta$,
    \[
        Y_i^\eta=
        \begin{cases}
            C_\eta & \text{if }\eta(i+1)=1,\\
            \varnothing & \text{if }\eta(i+1)=0.
        \end{cases}
    \]
    Lemma~\ref{lem:parameter-management}, applied by adding full or empty set parameters, gives
    \begin{equation}\label{eq:fuc-cell-equivalence}
        (C_\eta,\cp_\eta,\vec u_\eta,\vec Y^\eta)
        \equiv_m
        (C_\eta,\cp_\eta,\vec v_\eta,\vec Y^\eta)
        \qquad(\eta\in\Lambda).
    \end{equation}
    Enumerate $\Lambda$ as $\eta_1,\dots,\eta_k$, and define the cellwise concatenations
    \[
        \vec u^* =\vec u_{\eta_1}\cdots\vec u_{\eta_k},
        \qquad
        \vec v^* =\vec v_{\eta_1}\cdots\vec v_{\eta_k}.
    \]
    Since the cells form a finite $\cp$-partition, we have
    \[
        \cp=\cp_{\eta_1}\oplus\cdots\oplus\cp_{\eta_k},
        \qquad
        Y_i=\bigcup_{j=1}^kY_i^{\eta_j}\quad(i<n).
    \]
    Therefore, iterating Lemma~\ref{lem:disjoint-union-equivalence} on the equivalences in~\eqref{eq:fuc-cell-equivalence} yields
    \[
        (U,\cp,\vec u^*,\vec Y)
        \equiv_m
        (U,\cp,\vec v^*,\vec Y).
    \]
    The equalities $I(au,C_\eta)=I(av,C_\eta)$ show that the same permutation takes $\vec u^*$ to $au$ and $\vec v^*$ to $av$.
    By Lemma~\ref{lem:parameter-management},
    \[
        (U,\cp,au,\vec Y)\equiv_m(U,\cp,av,\vec Y).
    \]
    Apply that lemma once more, now with the identity operation on the two world parameters and with the set-parameter operation
    \[
        g_\delta(i)=
        \begin{cases}
            i & \text{if }\delta_i=0,\\
            (i,0) & \text{if }\delta_i=1
        \end{cases}
        \qquad(i<n).
    \]
    The first world parameter (coordinate $0$) is $a$ on both sides, so $g_\delta(\vec Y)=\vec X$ on both sides.
    Hence
    \[
        (U,\cp,au,\vec X)\equiv_m(U,\cp,av,\vec X),
    \]
    which proves the claim.

    Now let
    \[
        T=\{w\in U\mid (U,\cp),a,w,\sigma\vDash\varphi\}.
    \]
    By the claim and Lemma~\ref{lem:valuation-transfer}, for every $\eta\in\Lambda$ and $u,v\in C_\eta\setminus\{a\}$,
    \[
        u\in T\quad\Longleftrightarrow\quad v\in T.
    \]
    Consequently, if
    \[
        \Lambda^+:=\{\eta\in\Lambda\mid C_\eta\setminus\{a\}\ne\varnothing
        \text{ and }C_\eta\setminus\{a\}\subseteq T\},
        \qquad
        Z:=\bigcup_{\eta\in\Lambda^+}C_\eta,
    \]
    then $Z\in\cp$ and
    \[
        T\mathbin{\triangle}Z\subseteq\{a\}.
    \]
    Thus $T=Z$ or $T=Z\mathbin{\triangle}\{a\}$.
    Lemma~\ref{lem:+u-char} gives $T\in\cp_{+a}$, which is precisely the truth of $\mathsf{E}\varphi$ at $a$.
    Since $a$, $\sigma$, and the instance were arbitrary, (FuC) is valid at the actual world.

    Conversely, suppose that (FuC) is valid at the actual world.
    Take the instance with $n=0$ and $\varphi=\mathsf{UAT}$, namely the closed formula $\mathsf{E}\mathsf{UAT}$.
    It is true at every actual world $a$.
    Since $\tset{\mathsf{UAT}}=A_\cp$, we have $A_\cp\in\cp_{+a}$ for every $a\in U$.
    Lemma~\ref{lem:common-local-domain} then yields
    \[
        A_\cp\in\bigcap_{a\in U}\cp_{+a}=\cp,
    \]
    so $(U,\cp)$ is separable.
\end{proof}

For the next lemma, we require a preliminary definition.

\begin{definition}
    A field of sets $(U, \cp)$ is \emph{limit atomic} if it is differentiated and $\overline{A}_\cp = U$, but $A_\cp \subsetneq U$.
\end{definition}

\begin{lemma}\label{lem:limit-atomic-structure}
    Let $(U, \cp)$ be a limit atomic and virtually atomless field of sets.
    Then $A_\cp$ and $U \setminus A_\cp$ are both infinite.
    Also, for any proper $P \in \cp$, if $P \subseteq A_\cp$, then $(P, \cp|_P)$ is atomic, and otherwise $(P, \cp|_P)$ is limit atomic and virtually atomless.
\end{lemma}
\begin{proof}
    Since $(U,\cp)$ is differentiated, every atom of $\cp$ is a singleton. Hence $A_\cp$ is literally the set of points $u\in U$ with $\{u\}\in\cp$.

    Now we claim that $A_\cp$ is infinite. If $A_\cp$ were finite, then $A_\cp\in\cp$ as a finite union of singleton atoms. This would make $(U,\cp)$ separable, and in particular the least upper bound of all atoms would be $A_\cp\neq U$, contradicting $\overline{A}_\cp=U$.

    Next, we claim that $U\setminus A_\cp$ is infinite. Suppose toward contradiction that $U\setminus A_\cp$ is finite, say
    \[
        U\setminus A_\cp=\{u_1,\dots,u_n\}.
    \]
    By differentiation, for each $k=2,\dots,n$ choose $Y_k\in\cp$ with $u_1\in Y_k$ and $u_k\notin Y_k$.
    Let
    \[
        P:=\bigcap_{k=2}^n Y_k
    \]
    (for $n=1$, read this as $P=U$). Then $P\in\cp$, $u_1\in P$, and $u_k\notin P$ for all $k\ge2$.
    Hence
    \[
        P\setminus A_\cp=\{u_1\},
    \]
    so in particular $P\not\subseteq A_\cp$.
    By virtual atomlessness, there must be $Z\in\cp$ such that both
    $P\cap Z\not\subseteq A_\cp$ and $P\setminus Z\not\subseteq A_\cp$.
    But every point of $P\setminus A_\cp$ is $u_1$, so at most one of
    $P\cap Z$ and $P\setminus Z$ can contain a point outside $A_\cp$.
    From this contradiction, we conclude that $U\setminus A_\cp$ is infinite.

    \smallskip
    Now fix a proper $P\in\cp$.

    \smallskip
    \noindent\emph{Case 1: $P\subseteq A_\cp$.}
    Then the singleton of every point of $P$ is already an atom of $\cp$, so $(P,\cp|_P)$ is atomic: the atoms of $\cp|_P$ are exactly the singletons $\{u\}$ with $u\in P$, and their union is $P$.

    \smallskip
    \noindent\emph{Case 2: $P\not\subseteq A_\cp$.}
    Differentiation is inherited by restriction, so $(P,\cp|_P)$ is differentiated.
    The atoms of $\cp|_P$ are exactly the atoms of $\cp$ that lie inside $P$, so
    \[
        A_{\cp|_P}=A_\cp\cap P\ \subsetneq\ P
    \]
    since $P$ contains some point outside $A_\cp$.
    Moreover, $\overline{A}_{\cp|_P}$ exists and equals $P$: indeed $P\in\cp|_P$ is an upper bound for all atoms of $\cp|_P$, and if $X\in\cp|_P$ is any upper bound for all those atoms, then $X$ contains $A_\cp\cap P$. Since $\overline{A}_\cp=U$, the least upper bound of all atoms of $\cp$ is $U$, and intersecting with $P$ yields that the least upper bound of the atoms lying in $P$ is $P$ itself. Hence $(P,\cp|_P)$ is limit atomic.

    Finally, virtual atomlessness is inherited by restriction: if $X\in\cp|_P$ satisfies $X\not\subseteq A_{\cp|_P}$, then viewing $X$ as an element of $\cp$ we have $X\not\subseteq A_\cp$. By virtual atomlessness of $(U,\cp)$, pick $Y\in\cp$ such that both $X\cap Y$ and $X\setminus Y$ are not subsets of $A_\cp$. Then $Y\cap P\in\cp|_P$, and both
    \[
        X\cap (Y\cap P)=X\cap Y,\qquad X\setminus (Y\cap P)=X\setminus Y
    \]
    are still not subsets of $A_\cp$ and hence not subsets of $A_{\cp|_P}=A_\cp\cap P$. So $(P,\cp|_P)$ is virtually atomless.
\end{proof}

\begin{lemma}\label{lem:limit-atomic-equivalence}
    For any $m$ and any limit atomic and virtually atomless fields of sets $(U, \cp, \vec{u})$ and $(V, \cq, \vec{v})$ of type $(l, 0)$, if they are $0$-equivalent, $\set(\vec{u}) \subseteq U \setminus A_\cp$, and $\set(\vec{v}) \subseteq V \setminus A_\cq$, then they are $m$-equivalent.
\end{lemma}
\begin{proof}
    We prove by induction on $m$ that under the stated hypotheses, $(U,\cp,\vec u)$ and $(V,\cq,\vec v)$ are $m$-equivalent.
    The case $m=0$ is trivial.
    Now assume as the inductive hypothesis that the claim holds for $m$.
    We use Lemma \ref{lem:equivalence-by-restriction} to prove the $m+1$ case.
    Let $(U, \cp, \vec{u})$ and $(V, \cq, \vec{v})$ satisfying the requirements be given.
    For (world-forth), consider any $u'\in U$.
    If $u' \in \set(\vec{u})$, take $v' = v_i$ for the first $i$ such that $u' = u_i$.
    Otherwise, if $u' \not\in A_\cp$, pick $v' \in (V \setminus A_\cq) \setminus \set(\vec{v})$; this is possible since $V\setminus A_\cq$ is infinite by Lemma \ref{lem:limit-atomic-structure}.
    In these two cases, the extended tuples $(U,\cp,\vec u u')$ and $(V,\cq,\vec v v')$ are $0$-equivalent and have all world parameters outside the atomic parts, so they are $m$-equivalent by the inductive hypothesis.
    There is also the case where $u'\in A_\cp$.
    For this, pick $v'\in A_\cq$; this is possible since $A_\cq$ is infinite, again by Lemma \ref{lem:limit-atomic-structure}.
    Now we have the following decompositions since $\{u'\} \in \cp$ and $\{v'\} \in \cq$:
    \begin{align*}
        (U, \cp, \vec{u}u') &= (U \setminus \{u'\}, \cp|_{U \setminus \{u'\}}, \vec{u}) \oplus (\{u'\}, \cp|_{\{u'\}}, u'), \\
        (V, \cq, \vec{v}v') &= (V \setminus \{v'\}, \cq|_{V \setminus \{v'\}}, \vec{v}) \oplus (\{v'\}, \cq|_{\{v'\}}, v').
    \end{align*}
    The inductive hypothesis can be applied to the first components of the two decompositions since they are still limit atomic and virtually atomless.
    The second components are isomorphic.
    Hence, by Lemma \ref{lem:disjoint-union-equivalence}, $(U,\cp,\vec u u')$ and $(V,\cq,\vec v v')$ are $m$-equivalent.
    The (world-back) clause is symmetric.

    For (set-r-forth), take any proper $P \in \cp$.
    We discuss three cases.

    \medskip \emph{Case 1}: $P \subseteq A_\cp$.
    Then we take some finite $Q \subseteq A_\cq$ such that either $|P| = |Q|$ or both $|P|, |Q| \ge 2^{m}$.
    Since $A_\cq$ is infinite, such a $Q$ must exist.
    Moreover, since $Q$ is finite, and $(V, \cq)$ is differentiated, every finite subset of $A_\cq$ including $Q$ is in $\cq$.
    Since $\set(\vec{u}) \subseteq U \setminus A_\cp$ and similarly for $\vec{v}$, the decompositions by $P$ and by $Q$ are
    \begin{align*}
        (P, \cp|_P) &\text{ and } (Q, \cq|_Q), \\
        (U \setminus P, \cp|_{U \setminus P}, \vec{u}) &\text{ and } (V \setminus Q, \cq|_{V \setminus Q}, \vec{v}).
    \end{align*}
    The first pair are atomic and hence are $m$-equivalent by Lemma \ref{lem:atomic-setless-equivalence}.
    The inductive hypothesis can be applied to the second pair by Lemma \ref{lem:limit-atomic-structure}, so they are also $m$-equivalent.
    
    \medskip \emph{Case 2}: $U \setminus P \subseteq A_\cp$.
    This is completely symmetric to the above case, switching the roles of $P$ and $U \setminus P$.

    \medskip \emph{Case 3}: Neither $P$ nor $U \setminus P$ is a subset of $A_\cp$.
    We then want a set $Q \in \cq$ such that $I(\vec{v}, Q) = I(\vec{u}, P)$ and also $Q, V \setminus Q \not\subseteq A_\cq$.
    By differentiation, there exists $Q_0 \in \cq$ such that $I(\vec{v}, Q_0) = I(\vec{u}, P)$.
    Since $V \setminus A_\cq$ is infinite, choose distinct $v', v'' \in (V \setminus A_\cq) \setminus \set(\vec{v})$. By differentiation, choose a set $Q_1 \in \cq$ such that $v' \in Q_1$, $v'' \not\in Q_1$, while $\set(\vec{v}) \cap Q_1 = \varnothing$.
    If $Q_0 \subseteq A_\cq$, let $Q = Q_0 \cup Q_1$.
    If $V \setminus Q_0 \subseteq A_\cq$, let $Q = Q_0 \setminus Q_1$.
    Otherwise, let $Q = Q_0$.
    This $Q$ then satisfies our requirement that $Q \in \cq$, $I(\vec{v}, Q) = I(\vec{u}, P)$, and both $Q, V \setminus Q \not\subseteq A_\cq$.
    Then for both of the pairs
    \begin{align*}
        (P, \cp|_P, \vec{u}^{+P}) &\text{ and } (Q, \cq|_Q, \vec{v}^{+Q}), \\
        (U \setminus P, \cp|_{U \setminus P}, \vec{u}^{-P}) &\text{ and } (V \setminus Q, \cq|_{V \setminus Q}, \vec{v}^{-Q}),
    \end{align*}
    the inductive hypothesis can be applied.
    This finishes the proof of (set-r-forth), and 
    (set-r-back) can be proved in the same way with the two fields switched.
\end{proof}

\begin{lemma}
    Let $(U, \cp)$ and $(V, \cq)$ be limit atomic and virtually atomless fields of sets.
    Then they are $\omega$-equivalent.
\end{lemma}
\begin{proof}
    Apply the previous lemma with $l=0$ (no world parameters).
\end{proof}

\begin{theorem}\label{thm:main-equiv-characterization}
    Let $(U, \cp)$ and $(V, \cq)$ be differentiated, semi-separable, and virtually atomless fields of sets.
    They are $m$-equivalent if the following hold:
    \begin{itemize}
        \item $\overline{A}_\cp = U$ iff $\overline{A}_\cq = V$;
        \item $A_\cp = \overline{A}_\cp$ iff $A_\cq = \overline{A}_\cq$;
        \item $|A_\cp| = |A_\cq|$ or $|A_\cp|, |A_\cq| \ge 2^m$.
    \end{itemize}
\end{theorem}
\begin{proof}
    If either field is atomless, the cardinality condition forces both to be atomless, and Lemma~\ref{lem:atomless-equivalence} finishes the proof.
    Hence suppose that both atomic parts are nonempty.
    If $\overline{A}_\cp \not= U$ and $\overline{A}_\cq \not= V$, then we first use the decompositions
    \begin{align*}
        (U, \cp) &= (\overline{A}_\cp, \cp|_{\overline{A}_\cp}) \oplus (U \setminus \overline{A}_\cp, \cp|_{U \setminus \overline{A}_\cp}), \\
        (V, \cq) &= (\overline{A}_\cq, \cq|_{\overline{A}_\cq}) \oplus (V \setminus \overline{A}_\cq, \cq|_{V \setminus \overline{A}_\cq}).
    \end{align*}
    $(U \setminus \overline{A}_\cp, \cp|_{U \setminus \overline{A}_\cp})$ and $(V \setminus \overline{A}_\cq, \cq|_{V \setminus \overline{A}_\cq})$ are atomless, so by Lemma \ref{lem:atomless-equivalence}, they are $m$-equivalent.
    If $\overline{A}_\cp = A_\cp$ and $\overline{A}_\cq = A_\cq$, then $(\overline{A}_\cp, \cp|_{\overline{A}_\cp})$ and $(\overline{A}_\cq, \cq|_{\overline{A}_\cq})$ are atomic and hence $m$-equivalent by Lemma \ref{lem:atomic-setless-equivalence} and the assumed cardinality constraints.
    If $\overline{A}_\cp \not= A_\cp$ and $\overline{A}_\cq \not= A_\cq$, then $(\overline{A}_\cp, \cp|_{\overline{A}_\cp})$ and $(\overline{A}_\cq, \cq|_{\overline{A}_\cq})$ are both limit atomic. Virtual atomlessness is also preserved, so by Lemma \ref{lem:limit-atomic-equivalence}, they are $m$-equivalent.
    By Lemma~\ref{lem:disjoint-union-equivalence} on disjoint unions, $(U, \cp) \equiv_m (V, \cq)$.

    If $\overline{A}_\cp = U$ and $\overline{A}_\cq = V$, repeat the above argument without the decomposition.
\end{proof}

\begin{lemma}\label{lem:generated-representative-fixed-depth}
    For every differentiated, semi-separable, virtually atomless field of sets $(U,\cp)$, there is a field $(V,\cq)$ such that:
    \begin{itemize}
        \item $(V,\cq)=\VW(S,\le)$ for some possibility frame $(S,\le)$;
        \item $(U,\cp) \equiv_m (V,\cq)$ for all $m$.
    \end{itemize}
\end{lemma}
\begin{proof}
    By Theorem \ref{thm:main-equiv-characterization}, it is enough to produce a generated field matching the first two invariants, with $|A_\cp| = |A_\cq|$ or both atomic parts infinite.

    Use the following possibility frame blocks (recall Examples~\ref{ex:kappa-antichain}, \ref{ex:beth-comb}, and \ref{ex:tree}):
    \begin{itemize}
        \item $\mathbf{D}_\kappa:=(\kappa,\mathrm{Id})$ (discrete antichain);
        \item $\mathbf{B}$ = the Beth comb;
        \item $\mathbf{T}$ = the full infinite binary tree.
    \end{itemize}
    Their generated fields are, respectively, atomic with $|A| = \kappa$, limit atomic with $|A| =\aleph_0$, and atomless.
    Also, disjoint unions of possibility frames are possibility frames; using maximal chains componentwise, their $\VW$-fields are disjoint unions of the corresponding generated fields.

    Let $\kappa = |A_\cp|$.
    Now choose $(V,\cq)$ by cases on the first two invariants:
    \begin{enumerate}
        \item If $\overline{A}_\cp=U$ and $A_\cp=\overline{A}_\cp$, use $\VW(\mathbf{D}_{\kappa})$.
        \item If $\overline{A}_\cp=U$ and $A_\cp\subsetneq \overline{A}_\cp$, use $\VW(\mathbf{B})$.
        \item If $\overline{A}_\cp\subsetneq U$ and $A_\cp=\overline{A}_\cp$, use $\VW(\mathbf{D}_{\kappa}\sqcup \mathbf{T})$ if $\kappa>0$, and $\VW(\mathbf{T})$ if $\kappa=0$.
        \item If $\overline{A}_\cp\subsetneq U$ and $A_\cp\subsetneq \overline{A}_\cp$, use $\VW(\mathbf{B} \sqcup \mathbf{T})$.
    \end{enumerate}
    In each case the first two invariants match by construction.
    In cases (2) and (4), $A_\cp$ cannot be finite: in a differentiated field, atoms are singletons, so finite $A_\cp$ would be in $\cp$ as a finite union of atoms and would already be an upper bound of all atoms, forcing $A_\cp=\overline{A}_\cp$, a contradiction.
    Hence $|A_\cp|$ and $|A_\cq|$ are both infinite there.
    In cases (1) and (3), $|A_\cp| = |A_\cq|$ since we chose $\kappa = |A_\cp|$.
    By Theorem \ref{thm:main-equiv-characterization}, $(U,\cp)\equiv_m(V,\cq)$ for every $m$.
\end{proof}

\begin{lemma}\label{lem:parameters-generated-representative}
    Let $m \in \mathbb{N}$.
    If $(U, \cp, \vec{u}, \vec{X})$ is a field of type $(l, r)$ such that
    \begin{itemize}
        \item $(U, \cp)$ is differentiated, semi-separable, and virtually atomless, and
        \item each $X_i$ is in the outer domain $\bigcup_{u \in U} \cp_{+u}$,
    \end{itemize}
    then there is a field $(V, \cq, \vec{v}, \vec{Y})$ such that
    \begin{itemize}
        \item $(V, \cq, \vec{v}, \vec{Y}) \equiv_m (U, \cp, \vec{u}, \vec{X})$,
        \item each $Y_i$ is in the outer domain $\bigcup_{v \in V} \cq_{+v}$, and
        \item $(V, \cq) = \mathsf{VW}(\mathcal{F})$ for some possibility frame $\mathcal{F}$.
    \end{itemize}
\end{lemma}
\begin{proof}
    For each $i<r$, since $X_i$ is in the outer domain, choose $B_i\in\cp$, $w_i\in U$, and $\epsilon_i\in\{0,1\}$ such that
    \[
        X_i=
        \begin{cases}
            B_i & \epsilon_i=0,\\
            B_i\triangle \{w_i\} & \epsilon_i=1.
        \end{cases}
    \]
    This follows from Lemma~\ref{lem:+u-char}.

    Let
    \[
        N:=m+l+2r.
    \]
    By Lemma~\ref{lem:generated-representative-fixed-depth}, pick $(V,\cq)=\VW(\mathbf S)$ such that
    \[
        (U,\cp)\equiv_N (V,\cq).
    \]

    \smallskip
    \noindent\emph{Step 1} (add world parameters).
    Iterating the (world-forth) clause $l+r$ times, first along $\vec u$ and then along $(w_0,\dots,w_{r-1})$, we obtain worlds
    \[
        \vec v=(v_0,\dots,v_{l-1})\in V^l,\qquad \vec z=(z_0,\dots,z_{r-1})\in V^r
    \]
    such that
    \[
        (U,\cp,\vec u\vec w)\equiv_{m+r}(V,\cq,\vec v\vec z),
    \]
    where $\vec w:=(w_0,\dots,w_{r-1})$.

    \smallskip
    \noindent\emph{Step 2} (add $\cp$-set parameters).
    Iterating (set-forth) $r$ times with $B_0,\dots,B_{r-1}\in\cp$, we obtain $C_0,\dots,C_{r-1}\in\cq$ such that
    \[
        (U,\cp,\vec u\vec w,\vec B)\equiv_m (V,\cq,\vec v\vec z,\vec C),
    \]
    with $\vec B:=(B_0,\dots,B_{r-1})$ and $\vec C:=(C_0,\dots,C_{r-1})$.

    \smallskip
    \noindent\emph{Step 3} (recover the original outer-domain parameters).
    Define a parameter operation $(f,g)$ from type $(l+r,r)$ to $(l,r)$ by
    \[
        f(i)=i,\qquad
        g(i)=
        \begin{cases}
            i & \epsilon_i=0,\\
            (i,l+i) & \epsilon_i=1.
        \end{cases}
    \]
    Then, by construction,
    \[
        (U,\cp,f(\vec u\vec w),g(\vec B))=(U,\cp,\vec u,\vec X).
    \]
    Put
    \[
        (V,\cq,\vec v,\vec Y):=(V,\cq,f(\vec v\vec z),g(\vec C)).
    \]
    By Lemma~\ref{lem:parameter-management},
    \[
        (V,\cq,\vec v,\vec Y)\equiv_m (U,\cp,\vec u,\vec X).
    \]
    Also, each $Y_i$ is in the outer domain:
    if $\epsilon_i=0$, then $Y_i=C_i\in\cq\subseteq \bigcup_{v\in V}\cq_{+v}$;
    if $\epsilon_i=1$, then $Y_i=C_i\triangle\{z_i\}$ is either $C_i\cup\{z_i\}$ or $C_i\setminus\{z_i\}$, hence $Y_i\in \cq_{+z_i}$.
\end{proof}

\begin{lemma}\label{lem:sat-transfer-generated}
    If $\varphi \in \lpiba$ is satisfiable on a differentiated, semi-separable, and virtually atomless field of sets, it is also satisfiable on $\mathsf{VW}(\mathcal{F})$ for some possibility frame $\mathcal{F}$.
\end{lemma}
\begin{proof}
    Assume $(U,\cp),@,u,\sigma \vDash \varphi$ on a differentiated, semi-separable, virtually atomless field $(U,\cp)$.
    Let $p_0,\dots,p_{r-1}$ list $\free(\varphi)$, and consider the field with parameters
    \[
        (U,\cp,@u,(\sigma(p_0),\dots,\sigma(p_{r-1}))).
    \]
    Apply the previous lemma with $m=\dep(\varphi)$ to obtain
    \[
        (V,\cq,@'v,\vec Y)\equiv_{\dep(\varphi)} (U,\cp,@u,(\sigma(p_0),\dots,\sigma(p_{r-1}))),
    \]
    where $(V,\cq)=\VW(\mathbf S)$ for some possibility frame $\mathbf S$, and each coordinate of $\vec Y$ lies in the outer domain of $(V,\cq)$.

    Define $\tau$ by $\tau(p_i)=Y_i$ for $i<r$, and $\tau(p)=\varnothing$ for other $p$.
    (This is still an outer-domain valuation, since $\varnothing\in\cq\subseteq\bigcup_{v\in V}\cq_{+v}$.)
    Then Lemma~\ref{lem:valuation-transfer} yields
    \[
        (U,\cp),@,u,\sigma \vDash \varphi
        \iff
        (V,\cq),@',v,\tau \vDash \varphi.
    \]
    So $\varphi$ is satisfiable on $\VW(\mathbf S)$.
\end{proof}

\subsection{Completeness proof}\label{sec:completeness-proof}

Finally, we are prepared to give the completeness proof for $\LOGCONT$.

\begin{lemma}\label{lem:quantifier-logic}
    The following standard reasoning principles for quantifiers hold in $\LOGCONT$:
    \begin{itemize}
        \item $\forall p(\varphi \to \psi) \to (\forall p \varphi \to \forall p \psi)$ and $\forall p(\varphi \to \psi) \to (\exists p \varphi \to \exists p \psi)$ are theorems.
        Also, if $\varphi$ is a theorem, so is $\forall p \varphi$.
        \item If $\varphi, \psi$ differ only by renaming bound variables, then $\varphi \leftrightarrow \psi$ is a theorem.
        \item If $q \not\in \free(\psi)$, then $(\psi \land \exists q \varphi) \leftrightarrow \exists q (\psi \land \varphi)$ is a theorem.
    \end{itemize}
\end{lemma}
\begin{proof} For the first item, we have the following proof:
    \begin{center}
    \begin{tabular}{ll}
        $\forall p (\varphi \to \psi)  \to (\mathsf{E}p \to (\varphi \to \psi))$ & (FINS) \\
        $\forall p \varphi  \to (\mathsf{E}p \to \varphi)$ & (FINS) \\
        $(\forall p (\varphi \to \psi) \land \forall p \varphi)  \to (\mathsf{E}p \to \psi)$ & propositional reasoning \\
        $(\forall p (\varphi \to \psi) \land \forall p \varphi)  \to \forall p \psi$ & (FUG) \\
        $\forall p (\varphi \to \psi) \to (\forall p \varphi  \to \forall p \psi)$ & propositional reasoning.
    \end{tabular}
    \end{center}
    A variant of the above proof using $\lnot\varphi$ and $\lnot\psi$ at various places proves $\forall p (\varphi \to \psi) \to (\exists p \varphi \to \exists p \psi)$.
    If $\varphi$ is a theorem, then $\forall p \varphi$ is also a theorem, due to the following proof where $\top$ is a tautology in which $p$ does not occur:
    \begin{center}
    \begin{tabular}{ll}
        $\varphi$ & assumed theorem \\
        $\top \to (\mathsf{E}p \to \varphi)$ & propositional reasoning \\
        $\top \to \forall p \varphi$ & (FUG) \\
        $\top$ & tautology \\
        $\forall p \varphi$ & (MP).
    \end{tabular}
    \end{center}

    For the second item, recall that when $q$ is not free in $\varphi$ but is substitutable for $p$ in $\varphi$, $\varphi[q/p][p/q]$ is just $\varphi$.
    Then by applying (FINS) followed by (FUG), $\LOGCONT$ proves both $\forall p \varphi \to \forall q \varphi[q/p]$ and $\forall q \varphi[q/p] \to \forall p \varphi$.
    We can then run an induction using the fact that all the operators are congruential (that universal quantifiers are congruential follows from the first item).

    For the third item, it is equivalent to prove $\forall q (\psi \to \varphi) \leftrightarrow (\psi \to \forall q \varphi)$, which can be done by using (FINS) and (FUG) while moving $\mathsf{E}q$ around.
\end{proof}

We will also use the usual (UG) rule as a derived rule: if $\varphi\to\psi$ is a theorem and $p\notin\free(\varphi)$, then so is $\varphi\to\forall p\psi$.
Indeed, propositional reasoning gives $\varphi\to(\mathsf Ep\to\psi)$, and (FUG) applies.

\begin{lemma}\label{lem:possible-worlds}
    $\LOGCONT$ proves $\Diamond\mathsf{W}i \to \mathsf{W}i$.
\end{lemma}
\begin{proof}
    For the nontrivial part, we show that
    \begin{align*}
        \Diamond\forall p (\Box\mathsf{E}p \to (\Box(i \to p) \lor \Box(i \to \lnot p))) \vdash \forall p (\Box\mathsf{E}p \to (\Box(i \to p) \lor \Box(i \to \lnot p))).
    \end{align*}
    By (FUG) and omitting an unnecessary $\mathsf{E}p$, it is enough to prove
    \begin{align*}
        \Box\mathsf{E}p, \Diamond\forall p (\Box\mathsf{E}p \to (\Box(i \to p) \lor \Box(i \to \lnot p))) \vdash \Box(i \to p) \lor \Box(i \to \lnot p).
    \end{align*}
    From $\Box\mathsf{E}p$ we get $\Box\Box\mathsf{E}p$.
    Thus, within $\Diamond$, we have both $\Box\mathsf{E}p$ and $\forall p (\Box\mathsf{E}p \to (\Box(i \to p) \lor \Box(i \to \lnot p)))$.
    Since $\mathsf{E}p$ follows from $\Box\mathsf{E}p$, by (FINS), we have $\Box(i \to p) \lor \Box(i \to \lnot p)$ within $\Diamond$.
    But by $\mathsf{S5}$ reasoning, the $\Diamond$ can be eliminated.
\end{proof}

\begin{lemma}\label{lem:contingentist-quant-reduce}
    For any formula of the form $\forall p \varphi$ and any propositional variable $i\ne p$, the following is a theorem of $\LOGCONT$:
    \begin{align}\label{eq:quantifier-reduction}
        (i \land \mathsf{W}i) \to (\forall p \varphi \leftrightarrow \forall p (\Box\mathsf{E}p \to (\iota[p \mapsto p \lor i](\varphi) \land \iota[p \mapsto p \setminus i](\varphi)))).
    \end{align}
\end{lemma}
\begin{proof}
    First, observe that $(i \land \mathsf{W}i) \to \mathsf{E}i$ is a theorem by the following proof:
    \begin{center}
    \begin{tabular}{ll}
        $\exists j (j \land \mathsf{W}j)$ & (VW) \\
        $(i \land \mathsf{W}i) \to (i \land \mathsf{W}i \land \exists j(j \land \mathsf{W}j))$ & propositional reasoning \\
        $(i \land \mathsf{W}i) \to \exists j(i \land \mathsf{W}i \land j \land \mathsf{W}j)$ & quantifier reasoning \\
        $(i \land j) \to \Diamond(i \land j)$ & modal reasoning \\
        $(\mathsf{W}i \land \mathsf{W}j) \to (\Diamond(i \land j) \to (i \approx j))$ & by (ATOM) twice \\
        $ (i \land \mathsf{W}i \land j \land \mathsf{W}j) \to (i \approx j)$ & propositional reasoning \\
        $(i \land \mathsf{W}i) \to \exists j(i \approx j)$ & quantifier reasoning.
    \end{tabular}
    \end{center}
    By (DOMC), $\mathsf Ei$ and $\Box\mathsf Ep$ imply $\mathsf E(p\lor i)$ and $\mathsf E(p\setminus i)$. The left-to-right direction of the consequent of \eqref{eq:quantifier-reduction} then follows from (FINS) and (FUG).

    For the other direction, use the theorem $(\varphi \approx \psi) \to (\chi[\varphi/p] \leftrightarrow \chi[\psi/p])$, which can be shown by induction on $\chi$. (Recall that, by $\mathsf{S5}$, if $\Box\varphi \to \psi$ is a theorem, then so is $\Box\varphi \to \Box\psi$.)
    Under $i\land\mathsf Wi$, (PDOM) represents each existing $p$ as $q\lor i$ or $q\setminus i$ for some necessarily existing $q$.
    The right-hand side of \eqref{eq:quantifier-reduction}, instantiated at such a $q$, yields both $\varphi[q\lor i/p]$ and $\varphi[q\setminus i/p]$, and replacement gives $\varphi$ in either case.
\end{proof}

From now on, fix an arbitrary \emph{formula} $\theta$ consistent in $\LOGCONT$.
We aim to build a differentiated, semi-separable, and virtually atomless field of sets $(U, \cp)$ in which $\theta$ is satisfiable.

\begin{definition}
    A set $\Delta \subseteq \lpiba$ is a \emph{maximally consistent set} (MCS) iff it is consistent ($\Delta \nvdash \bot$), and maximally so within $\wp(\lpiba)$.

    $\Delta$ is \emph{e-witnessed} if for any $\exists p \varphi \in \Delta$ there exists $q$ such that $\mathsf{E}q, \varphi[q/p] \in \Delta$.

    $\Delta$ is \emph{pe-witnessed} if for any $\Diamond\exists p \varphi \in \Delta$ there exists $q$ such that $\Diamond\varphi[q/p] \in \Delta$.
\end{definition}

\begin{definition}
    We extend $\{\theta\}$ to an e- and pe-witnessed MCS $\Gamma$ as follows.
    Enumerate formulas in $\lpiba$ as $\chi_1, \chi_2, \dots$. 
    Let $\Delta_0 = \{\theta\}$ and then inductively define $\Delta_i$ for all $i > 0$ as follows:
    \begin{enumerate}[label=(\roman*)]
        \item if $\Delta_{i-1} \vdash \lnot\chi_i$, let $\Delta_i = \Delta_{i-1} \cup \{\lnot\chi_i\}$;
        \item if $\Delta_{i-1} \nvdash \lnot\chi_i$ and $\chi_i$ is of the form $\exists p \varphi$, let $q$ be the first propositional variable that does not occur in $\Delta_{i-1}$ and $\exists p \varphi$ (there must be one since $\Delta_{i-1}$ is finite), and then let $\Delta_i = \Delta_{i-1} \cup \{\mathsf{E}q, \varphi[q/p], \exists p \varphi\}$; 
        \item if $\Delta_{i-1} \nvdash \lnot\chi_i$ and $\chi_i$ is of the form $\Diamond\exists p\varphi$, let $q$ be the first propositional variable that does not occur in $\Delta_{i-1}$ and $\Diamond\exists p\varphi$, and then let $\Delta_i = \Delta_{i-1} \cup \{\Diamond\varphi[q/p], \Diamond\exists p \varphi\}$;
        \item if $\Delta_{i-1} \nvdash \lnot\chi_i$ but $\chi_i$ is not of the forms above, let $\Delta_i = \Delta_{i-1} \cup \{\chi_i\}$.
    \end{enumerate}
    Finally, set $\Gamma = \bigcup_i \Delta_i$.
\end{definition}

\begin{lemma}
    $\Gamma$ is an e- and pe-witnessed MCS.
\end{lemma}
\begin{proof}
    First, all four cases in the definition of $\Delta_i$ preserve consistency.
    Cases (i) and (iv) follow from standard propositional reasoning.
    For case (ii), if $\Delta_{i-1} \cup \{\mathsf{E}q, \varphi[q/p], \exists p \varphi\}$ is inconsistent, then $\Delta_{i-1} \cup \{\exists p \varphi\} \vdash \mathsf{E}q \to \neg\varphi[q/p]$.
    By (FUG), $\Delta_{i-1} \cup \{\exists p \varphi\} \vdash \forall q \lnot\varphi[q/p]$ and hence $\Delta_{i-1} \vdash \lnot\exists p \varphi$, contradicting the assumption for case (ii).
    For case (iii), the strategy is the same.
    If $\Delta_{i-1} \cup \{\Diamond\varphi[q/p], \Diamond \exists p\varphi\}$ is inconsistent, then $\Delta_{i-1} \cup \{\Diamond \exists p \varphi\} \vdash \Box\lnot\varphi[q/p]$, and by (NUG), $\Delta_{i-1} \cup \{\Diamond\exists p \varphi\} \vdash \Box\forall q \lnot\varphi[q/p]$.
    By renaming bound variables and moving the negation sign, $\Delta_{i-1} \cup \{\Diamond \exists p \varphi\}\vdash \lnot\Diamond\exists p \varphi$.
    This means $\Delta_{i-1} \vdash \lnot\Diamond\exists p \varphi$, contradicting the assumption for case (iii).
    Thus, all $\Delta_i$'s are consistent and hence so is $\Gamma$.
    The maximality of $\Gamma$ and its witnessing properties hold by construction.
\end{proof}
Our task now is to extract a field of sets from $\Gamma$.
Due to the witnessing properties, the worlds and propositions of this field of sets are already encoded by suitable propositional variables in $\Gamma$.
\begin{definition}
    First, define $\worldvar\subseteq\PROP$ and $\neform\subseteq\lpiba$ as follows:
    \begin{align*}
    \worldvar = \{i \in \PROP \mid \mathsf{W}i \in \Gamma\} \qquad
    \neform = \{\varphi \in \lpiba \mid \Box\mathsf{E}\varphi \in \Gamma\}.
    \end{align*}
Then let $\Gamma_i = \{\varphi \in \lpiba \mid \Diamond(i \land \varphi) \in \Gamma\}$ for each $i \in \worldvar$, and set $U = \{\Gamma_i \mid i \in \worldvar\}$.
Also, let $\widehat{\varphi} = \{\Gamma_i \mid i \in \worldvar, \varphi \in \Gamma_i\}$ for each $\varphi \in \lpiba$, and set $\cp = \{\widehat{\varphi} \mid \varphi \in \neform\}$.
\end{definition}

\begin{lemma}
    $\Gamma \in U$.
\end{lemma}
\begin{proof}
    By (VW) and the e-witnessing property, there is $i \in \worldvar$ such that $i \in \Gamma$.
    Then $\Gamma = \Gamma_i$: if $\varphi \in \Gamma$, then $i \land \varphi \in \Gamma$ and hence $\Diamond(i \land \varphi) \in \Gamma$; if $\varphi \in \Gamma_i$, then $\Diamond(i \land \varphi) \in \Gamma$, and then $\Box(i \to \varphi) \in \Gamma$ by (ATOM), forcing $\varphi \in \Gamma$.
\end{proof}

\begin{lemma}
    For every $i \in \worldvar$, $\Gamma_i$ is an MCS.
\end{lemma}
\begin{proof}
    By (ATOM), $\Gamma_i$ is also $\{\varphi \in \lpiba \mid \Box(i \to \varphi) \in \Gamma\}$.
    Since $\Gamma$ is an MCS, $\Gamma_i$ is closed under logical consequence.
    Then $\Gamma_i$ is consistent, since otherwise $\bot\in\Gamma_i$ and hence $\Diamond(i \land \bot) \in \Gamma$, contradicting the consistency of $\Gamma$.
    Finally, for any formula $\varphi$, $\Box(\varphi \lor \lnot\varphi)$ is a theorem, so $\Diamond(i \land \varphi) \lor \Diamond(i \land \lnot\varphi) \in \Gamma$ given that $\mathsf{W}i$, and hence $\Diamond i$, is in $\Gamma$.
    Since $\Gamma$ is an MCS, this means that either $\varphi$ or $\lnot\varphi$ is in $\Gamma_i$.
\end{proof}

\begin{lemma}
    $(U, \cp)$ is a field of sets.    
\end{lemma}
\begin{proof}
    We have $U\ne\varnothing$ since $\Gamma\in U$.
    By (SSEP) and the e-witnessing property, there is a variable $q$ such that $\Box\mathsf Eq\in\Gamma$, so $q\in\neform$ and $\widehat q\in\cp$.
    Thus $\cp\ne\varnothing$, and it remains to verify closure under intersection and complementation.
    This follows from (DOMC).
    We use intersection as an example, leaving complementation to the reader. Let $X, Y \in \cp$.
    By definition, we have $\varphi, \psi \in \neform$ such that $X = \widehat{\varphi}$ and $Y = \widehat{\psi}$.
    By (DOMC) and modal reasoning, $ (\Box\mathsf{E}\varphi \land \Box\mathsf{E}\psi) \to \Box\mathsf{E}(\varphi \land \psi)$ is provable.
    But $\Box\mathsf{E}\varphi$ and $\Box\mathsf{E}\psi$ are in $\Gamma$ since $\varphi, \psi \in \neform$.
    This immediately means that $\Box\mathsf{E}(\varphi \land \psi) \in \Gamma$, $\varphi \land \psi \in \neform$, and $\widehat{\varphi \land \psi} \in \cp$. Moreover, $\widehat{\varphi \land \psi} = \widehat{\varphi} \cap \widehat{\psi}$ due to every $\Delta \in U$ being an MCS.
    This means $X \cap Y \in \cp$.
\end{proof}

\begin{lemma}\label{lem:diamond-world-witness}
    For any $\Diamond\varphi \in \Gamma$, there is $i \in \worldvar$ such that $\Diamond(i \land \varphi) \in \Gamma$.
\end{lemma}
\begin{proof}
    Suppose $\Diamond\varphi \in \Gamma$.
    Choose $j$ not free in $\varphi$. Then (VW), quantifier reasoning, and (NEC) give $\Diamond \exists j (j \land \mathsf{W}j \land \varphi) \in \Gamma$.
    Since $\Gamma$ is pe-witnessed, we have $i \in \PROP$ such that $\Diamond (i \land \mathsf{W}i \land \varphi) \in \Gamma$.
    Then $\Diamond \mathsf{W}i, \Diamond(i \land \varphi) \in \Gamma$.
    By Lemma \ref{lem:possible-worlds}, $\Diamond \mathsf{W}i \to \mathsf{W}i$ is provable.
    So $\mathsf{W}i \in \Gamma$ too.
\end{proof}

\begin{lemma}\label{lem:ne-witness}
    For every $i \in \worldvar$, if $\exists p (\Box\mathsf{E}p \land \varphi) \in \Gamma_i$, then there is a witnessing variable $x \in \neform$ such that $\varphi[x/p]$ is in $\Gamma_i$.
\end{lemma}
\begin{proof}
    Suppose $\exists p (\Box\mathsf{E}p \land \varphi) \in \Gamma_i$.
    Then $\mathsf{W}i, \Diamond(i \land \exists p (\Box\mathsf{E}p \land \varphi)) \in \Gamma$.
    By renaming bound variables, we can assume without loss of generality that $p$ is not $i$.
    Then $\Diamond \exists p (i \land \Box\mathsf{E}p \land \varphi) \in \Gamma$.
    Since $\Gamma$ is pe-witnessed, there exists $x$ such that $\Diamond (i \land \Box\mathsf{E}x \land \varphi[x/p]) \in \Gamma$.
    Then both $\Diamond\Box\mathsf{E}x$ and $\Diamond(i \land \varphi[x/p])$ are in $\Gamma$.
    The former means that $\Box\mathsf{E}x \in \Gamma$, so $x \in \neform$.
    The latter means that $\varphi[x/p] \in \Gamma_i$.
\end{proof}

\begin{lemma}\label{lem:canonical-domains}
    For any $i \in \worldvar$, $\cp_{+\Gamma_i} = \{\widehat{\varphi \lor i}, \widehat{\varphi \setminus i} \mid \varphi \in \neform\}$.
\end{lemma}
\begin{proof}
    Note first that $\widehat{i} = \{\Gamma_i\}$.
    It is clear that $\Gamma_i \in \widehat{i}$ since $i \in \Gamma_i$, which is because $\Diamond i$ follows from $\mathsf{W}i$, and $\Diamond(i \land i)$ clearly follows from $\Diamond i$.
    Conversely, take any $j \in \worldvar$ and suppose $\Gamma_j \in \widehat{i}$.
    Then $\mathsf{W}i, \mathsf{W}j, \Diamond(j \land i)$ are in $\Gamma$.
    By (ATOM), we first have $\Box(i \to j)$ and $\Box(j \to i)$ in $\Gamma$, which means that $\Box(i \to \varphi) \in \Gamma$ iff $\Box(j \to \varphi) \in \Gamma$ for any formula $\varphi$.
    This means, by (ATOM), that $\Gamma_j = \Gamma_i$.
    The $\widehat{\cdot}$ operator turns Boolean connectives into the corresponding set-theoretic operations since every $\Gamma_j \in U$ is an MCS.
    Then $\cp_{+\Gamma_i} = \{X \cup \{\Gamma_i\}, X \setminus \{\Gamma_i\} \mid X \in \cp\} = \{\widehat{\varphi} \cup \widehat{i}, \widehat{\varphi} \setminus \widehat{i} \mid \varphi \in \neform\} = \{\widehat{\varphi \lor i}, \widehat{\varphi \setminus i} \mid \varphi \in \neform\}$.
\end{proof}

\begin{lemma}
    There is an $@ \in \worldvar$ such that $\mathsf{A}@ \in \Gamma$.
\end{lemma}
\begin{proof}
    Let $\tau:=\forall p (\mathsf{A}p \to p)$.
    We first show that $\mathsf{W}\tau$ is a theorem.
    Contraposing (BA) and using (NA), we have the schema $\mathsf{A}\varphi \to \Diamond\varphi$.
    So by (SR$\forall$), we have $\Diamond\tau$.
    Then, with $q$ fresh, we have:
    \begin{center}
    \begin{tabular}{ll}
        $\tau \to (\mathsf{E}\varphi \to (\mathsf{A}\varphi \to \varphi))$ & (FINS) \\
        $\mathsf{A}\varphi \to (\mathsf{E}\varphi \to (\tau \to \varphi))$ & propositional reasoning \\
        $\Box\mathsf{A}\varphi \to (\Box\mathsf{E}\varphi \to \Box(\tau \to \varphi))$ & (NEC) and modal reasoning \\
        $\mathsf{A}\varphi \to (\Box\mathsf{E}\varphi \to \Box(\tau \to \varphi))$ & (AB) \\
        $\mathsf{A}q \to (\Box\mathsf{E}q \to \Box(\tau \to q))$ & let $\varphi = q$ \\
        $\mathsf{A}\lnot q \to (\Box\mathsf{E}\lnot q \to \Box(\tau \to \lnot q))$ & let $\varphi = \lnot q$ \\
        $\mathsf{A}q \lor \mathsf{A}\lnot q$ & from (NA) \\
        $\Box\mathsf{E}q \to \Box\mathsf{E}\lnot q$ & (DOMC) and modal reasoning \\
        $\Box\mathsf{E}q \to (\Box(\tau \to q) \lor \Box(\tau \to \lnot q))$ & propositional reasoning.
    \end{tabular}
    \end{center}
    The last line can be universally generalized following Lemma \ref{lem:quantifier-logic}.
    Together with $\Diamond\tau$, this proves $\mathsf{W}\tau$.

    Axiom (SR$\forall$) says that $\mathsf{A}\tau$.
    We need a propositional variable $@$ naming this proposition.
    To obtain it, consider the following proof:
    \begin{center}
    \begin{tabular}{ll}
        $\tau \to (i \to \Diamond(\tau \land i))$ & modal reasoning \\
        $\mathsf{W}\tau \to (\Diamond(\tau \land i) \to \Box(\tau \to i))$ & (ATOM) \\
        $\Diamond(\tau \land i) \to \Box(\tau \to i)$ & $\vdash \mathsf{W}\tau$ \\
        $\mathsf{W}i \to (\Diamond(\tau \land i) \to \Box(i \to \tau))$ & (ATOM) \\
        $\tau \to ((i \land \mathsf{W}i) \to (\mathsf{W}i \land (i \approx \tau)))$ & modal/propositional reasoning \\
        $\tau \to \forall i((i \land \mathsf{W}i) \to (\mathsf{W}i \land (i \approx \tau)))$ & derived (UG) \\
        $\tau \to (\exists i(i \land \mathsf{W}i) \to \exists i(\mathsf{W}i \land (i \approx \tau)))$ & Lemma \ref{lem:quantifier-logic} \\
        $\mathsf{A}\tau \to (\mathsf{A}\exists i(i \land \mathsf{W}i) \to \mathsf{A}\exists i(\mathsf{W}i \land (i \approx \tau)))$ & modal reasoning \\
        $\Diamond\exists i(\mathsf{W}i \land (i \approx \tau))$ & (SR$\forall$), (VW), modal reasoning.
    \end{tabular}
    \end{center}
    Since $\Gamma$ is pe-witnessed, there is $@ \in \PROP$ such that $\Diamond(\mathsf{W}@\land(@\approx\tau))\in\Gamma$.
    Lemma~\ref{lem:possible-worlds} gives $\mathsf{W}@\in\Gamma$, and $\mathsf{S5}$ reasoning gives $@\approx\tau\in\Gamma$.
    The former shows that $@ \in \worldvar$, and the latter, together with $\mathsf A\tau$ and (BA), shows that $\mathsf{A}@ \in \Gamma$.
\end{proof}

To state the Truth Lemma, we need the following preliminary definition.

\begin{definition}
    A \textit{substitution} is a function $\rho: \PROP \to \lpiba$.
    Given a formula $\varphi$, let $\rho(\varphi)$ be the result of applying the substitution to $\varphi$, renaming bound variables as necessary.
    Formally, $\rho$ commutes with all modal and propositional operators, while $\rho(\forall p \varphi) = \forall q \rho[p \mapsto q](\varphi)$, where $q$ is any propositional variable not occurring in $\rho(x)$ for any $x \in \free(\forall p\varphi)$. This defines substitution up to renaming bound variables; by Lemma~\ref{lem:quantifier-logic}, the resulting formulas are provably equivalent.
    For each substitution $\rho$, we define its induced valuation $\widehat{\rho}$ by $\widehat{\rho}(p) = \widehat{\rho(p)}$.
\end{definition}

\begin{lemma}[Truth Lemma]
    For every $\varphi \in \lpiba$, every $i \in \worldvar$, and every substitution $\rho$, we have $\rho(\varphi) \in \Gamma_i$ iff $(U, \cp), \Gamma_@, \Gamma_i, \widehat{\rho} \vDash \varphi$.
\end{lemma}
\begin{proof}
    By induction on $\varphi$.
    To shorten notation, we omit references to $(U, \cp), \Gamma_@$ and write only $\Gamma_i, \widehat{\rho} \vDash \varphi$.

    \medskip
    \emph{Base case}\hspace{1em}
    $\Gamma_i, \widehat{\rho} \vDash p$ iff $\Gamma_i \in \widehat{\rho}(p) = \widehat{\rho(p)}$ iff $\rho(p) \in \Gamma_i$.

    \medskip
    \emph{Inductive case for $\lnot$}\hspace{1em}
    $\Gamma_i, \widehat{\rho} \vDash \lnot\varphi$ iff $\Gamma_i, \widehat{\rho} \nvDash \varphi$ iff (by the inductive hypothesis) $\rho(\varphi) \not\in \Gamma_i$ iff (since $\Gamma_i$ is an MCS) $\lnot\rho(\varphi) = \rho(\lnot\varphi) \in \Gamma_i$.

    \medskip
    \emph{Inductive case for $\land$}\hspace{1em}
    Similar to the case for $\lnot$.

    \medskip
    \emph{Inductive case for $\Box$}\hspace{1em}
    Suppose $\rho(\Box\varphi) \in \Gamma_i$.
    Then $\Box\rho(\varphi) \in \Gamma_i$, meaning that $\Diamond(i \land \Box\rho(\varphi)) \in \Gamma$.
    By $\mathsf{S5}$ reasoning, $\Box\rho(\varphi) \in \Gamma$.
    For any $j \in \worldvar$, since $\Diamond j$ is part of $\mathsf{W}j$, $\Diamond j \in \Gamma$, and thus by normal modal reasoning, $\Diamond(j \land \rho(\varphi)) \in \Gamma$, so $\rho(\varphi) \in \Gamma_j$.
    By the inductive hypothesis, for any $j \in \worldvar$, $\Gamma_j, \widehat{\rho} \vDash \varphi$.
    So $\Gamma_i, \widehat{\rho} \vDash \Box\varphi$.

    Conversely, suppose $\rho(\Box\varphi) \not\in \Gamma_i$.
    Then $\Diamond\lnot\rho(\varphi) \in \Gamma_i$.
    By $\mathsf{S5}$ reasoning, $\Diamond\lnot\rho(\varphi) \in \Gamma$.
    By Lemma~\ref{lem:possible-worlds} and Lemma~\ref{lem:diamond-world-witness}, from $\Diamond\lnot\rho(\varphi)\in\Gamma$ we obtain some $j\in\worldvar$ such that $\Diamond(j \land \lnot\rho(\varphi)) \in \Gamma$, meaning that $\lnot\rho(\varphi) \in \Gamma_j$ and hence $\rho(\varphi) \not\in \Gamma_j$.
    By the inductive hypothesis, $\Gamma_j, \widehat{\rho} \nvDash \varphi$.
    So $\Gamma_i, \widehat{\rho} \nvDash \Box\varphi$.

    \medskip
    \emph{Inductive case for $\mathsf{A}$}\hspace{1em}
    Suppose $\rho(\mathsf{A}\varphi) \in \Gamma_i$.
    Then $\mathsf{A}\rho(\varphi) \in \Gamma_i$ and thus $\Diamond(i \land \mathsf{A}\rho(\varphi)) \in \Gamma$.
    By modal reasoning with $\Box$ and $\mathsf{A}$, $\Diamond\mathsf{A}\rho(\varphi) \in \Gamma$, and then $\mathsf{A}\rho(\varphi) \in \Gamma$.
    Since $\mathsf{A}@ \in \Gamma$, we have $\mathsf{A}(@ \land \rho(\varphi)) \in \Gamma$ and hence $\Diamond(@ \land \rho(\varphi)) \in \Gamma$.
    So $\rho(\varphi) \in \Gamma_@$, and $\Gamma_@, \widehat{\rho} \vDash \varphi$ by the inductive hypothesis.
    This means $\Gamma_i, \widehat{\rho} \vDash \mathsf{A}\varphi$.

    If instead $\rho(\mathsf{A}\varphi) \not\in \Gamma_i$, then $\rho(\mathsf{A}\lnot\varphi) \in \Gamma_i$.
    Repeating the above argument, we obtain $\rho(\lnot\varphi) \in \Gamma_@$, and thus $\rho(\varphi) \not\in \Gamma_@$, so $\Gamma_@, \widehat{\rho} \nvDash \varphi$ by the inductive hypothesis and hence $\Gamma_i, \widehat{\rho} \nvDash \mathsf{A}\varphi$.

    \medskip
    \emph{Inductive case for $\forall$}\hspace{1em}
    Consider the formula $\forall p \varphi$.
    By the definition of substitution and Lemma~\ref{lem:quantifier-logic}, we may take $\rho(\forall p \varphi) = \forall q \rho[p \mapsto q](\varphi)$, where $q\ne i$ and $q$ does not occur in any $\rho(x)$ with $x \in \free(\forall p \varphi)$.
    By Lemma \ref{lem:contingentist-quant-reduce}, under the assumption of $i \land \mathsf{W}i$, $\forall q \rho[p \mapsto q](\varphi)$ is logically equivalent to the following formula:
    \begin{align}\label{eq:unsimplified-domain-formula}
    \forall r (\Box\mathsf{E} r \to (\iota[q \mapsto r \lor i](\rho[p \mapsto q](\varphi)) \land \iota[q \mapsto r \setminus i](\rho[p\mapsto q](\varphi))))
    \end{align}
    where $r$ is distinct from $i,q$ and does not occur in $\varphi$ or in any $\rho(x)$ with $x\in\free(\varphi)$.
    The formula \eqref{eq:unsimplified-domain-formula} is further logically equivalent to
    \begin{align}\label{eq:domain-formula}
        \forall r (\Box\mathsf{E} r \to (\rho[p \mapsto r \lor i](\varphi) \land \rho[p\mapsto r\setminus i](\varphi)))      
    \end{align}
    since they differ only by renaming bound variables.
    Since $i \land \mathsf{W}i$ is in $\Gamma_i$, $\rho(\forall p \varphi) \in \Gamma_i$ iff $\eqref{eq:domain-formula}$ is in $\Gamma_i$.

    Now, for the left-to-right direction, suppose $\eqref{eq:domain-formula}$ is in $\Gamma_i$.
    Take any $X \in \cp_{+\Gamma_i}$.
    By Lemma \ref{lem:canonical-domains}, there is $\psi \in \neform$ such that $X = \widehat{\psi \lor i}$ or $X = \widehat{\psi \setminus i}$.
    Since $\psi \in \neform$, $\Box\mathsf{E}\psi\in\Gamma$, so $\Box\mathsf{E}\psi \in \Gamma_i$ by $\mathsf{S5}$ reasoning, and hence $\mathsf{E}\psi \in \Gamma_i$ too.
    By \eqref{eq:domain-formula} and (FINS), after renaming bound variables as necessary, $\iota[r \mapsto \psi](\rho[p \mapsto r \lor i](\varphi) \land \rho[p\mapsto r\setminus i](\varphi)) \in \Gamma_i$.
    Then $\rho[p \mapsto \psi \lor i](\varphi) \in \Gamma_i$ and $\rho[p\mapsto \psi \setminus i](\varphi) \in \Gamma_i$, using the freshness of $r$ and Lemma~\ref{lem:quantifier-logic} for bound-variable renaming.
    By the inductive hypothesis, $\Gamma_i, \widehat{\rho}[p \mapsto X] \models \varphi$.
    Since $X$ was arbitrary, $\Gamma_i,\widehat{\rho}\vDash\forall p\varphi$.

    For the right-to-left direction, suppose $\eqref{eq:domain-formula}$ is not in $\Gamma_i$.
    Then \[\exists r (\Box\mathsf{E} r \land \lnot (\rho[p \mapsto r \lor i](\varphi) \land \rho[p\mapsto r\setminus i](\varphi))) \in \Gamma_i.\]
    By Lemma \ref{lem:ne-witness}, there is a witnessing variable $x \in \neform$ such that \[\iota[r \mapsto x](\lnot (\rho[p \mapsto r \lor i](\varphi) \land \rho[p\mapsto r\setminus i](\varphi))) \in \Gamma_i.\]
    This means either $\rho[p \mapsto x \lor i](\varphi) \not\in \Gamma_i$ or $\rho[p \mapsto x \setminus i](\varphi) \not\in \Gamma_i$.
    By the inductive hypothesis, we have $\Gamma_i, \widehat{\rho}[p \mapsto \widehat{x \lor i}] \nvDash \varphi$ or $\Gamma_i, \widehat{\rho}[p \mapsto \widehat{x \setminus i}] \nvDash \varphi$.
    Since both $\widehat{x \lor i}, \widehat{x \setminus i} \in \cp_{+\Gamma_i}$, $\Gamma_i, \widehat{\rho} \nvDash \forall p \varphi$.
\end{proof}

Thus, since $\theta \in \Gamma \in U$, using the identity substitution, $(U, \cp), \Gamma_@, \Gamma, \widehat{\iota} \vDash \theta$.
In the following, when a valuation is unspecified, truth is always relative to the valuation $\widehat{\iota}$.

\begin{lemma}
    $(U, \cp)$ is differentiated, semi-separable, and virtually atomless.
\end{lemma}
\begin{proof}
    Given the Truth Lemma, we can use the semantics of (DIFF), (SSEP), and (VATL), and in particular the semantics of $\exists^{\Box\mathsf{E}}$ and $\forall^{\Box\mathsf{E}}$.
    Taken literally, they quantify over $\bigcap_{i \in \worldvar}\cp_{+\Gamma_i}$.
    But this is in fact $\cp$, since if $X$ is in every $\cp_{+\Gamma_i}$, it is first of all in some $\cp_{+\Gamma_k}$ so that there is a formula $\psi = \varphi \lor k$ or $\varphi \setminus k$ such that $\varphi \in \neform$ and $X = \widehat{\psi}$.
    And since $X$ is in every $\cp_{+\Gamma_i}$, by the Truth Lemma, $X$ is the set of worlds where $\psi$ is true, $\mathsf{E}\psi$ is true everywhere, and $\Box\mathsf{E}\psi$ is true at $\Gamma$ and hence is in $\Gamma$.
    Then $\psi \in \neform$, and $X \in \cp$.
    Now we can compute the semantics of the three axioms and see that they define the three properties we want to prove.

    \smallskip
    \noindent\emph{Differentiated.}
    Take distinct worlds $\Gamma_i,\Gamma_j\in U$.
    By Lemma~\ref{lem:canonical-domains}, $\widehat{i}=\{\Gamma_i\}$, so $\Gamma_j \vDash \lnot i$.
    In addition, $\mathsf{W}i$ is true at every world (from Lemma~\ref{lem:possible-worlds} together with $\mathsf{S5}$), so $\Gamma_j\models \mathsf{W}i$.
    Since (DIFF) is a theorem, at $\Gamma_j$,
    \[
        \exists^{\Box\mathsf{E}} p(p \land \Diamond(i\land \lnot p))
    \]
    is true. Unpacking the existential semantics gives some $X\in\cp$ with $\Gamma_j\in X$ and $\Gamma_i\notin X$.
    So $(U,\cp)$ is differentiated.

    \smallskip
    \noindent\emph{Semi-separable.}
    By unpacking $\mathsf{UAT} = \exists^{\Box\mathsf E}i(i\land \mathsf Wi)$, the set $\tset{\mathsf{UAT}} := \{\Delta \in U \mid \Delta \vDash \mathsf{UAT}\}$ of worlds where it is true is just $A_\cp$, the union of the atoms of $\cp$.
    Since (SSEP) is a theorem, it is true everywhere; and by the semantics of $\mathsf{LUB}$, $A_\cp$ has a least upper bound in $\cp$.
    Hence $(U,\cp)$ is semi-separable.

    \smallskip
    \noindent\emph{Virtually atomless.}
    By the same identification $\tset{\mathsf{UAT}} = A_\cp$, axiom (VATL) says:
    for every $P\in\cp$, if $P\not\subseteq A_\cp$, then there is $Q\in\cp$ such that both
    $P\cap Q\not\subseteq A_\cp$ and $P\setminus Q\not\subseteq A_\cp$.
    This is exactly virtual atomlessness.
\end{proof}

\begin{lemma}
    For every $p \in \PROP$, $\widehat{\iota}(p) = \widehat{p}$ belongs to $\bigcup_{u \in U} \cp_{+u}$.
\end{lemma}
\begin{proof}
    This is immediate from the axiom (VPE) $\Diamond\mathsf{E}p$ and the Truth Lemma.
\end{proof}

Thus, $\theta$ is satisfiable on a differentiated, semi-separable, and virtually atomless field of sets, namely $(U, \cp)$.
By Lemma \ref{lem:sat-transfer-generated}, $\theta$ is satisfiable on $\VW(\mathcal{F})$ for some possibility frame $\mathcal{F}$. At last this completes the proof of Theorem~\ref{thm:main-sound-complete}.

\end{appendices}

\bibliographystyle{plainnat}
\bibliography{Actuality-and-possibility}

\end{document}